\documentclass[11pt, leqno]{amsart} 
\usepackage{amssymb, amscd, amsfonts, amsbsy, amsmath, stmaryrd}
\usepackage{latexsym, exscale, mathrsfs, xcolor, esint, pifont, tikz}
\usepackage[colorlinks=true,linkcolor=blue,citecolor=red,urlcolor=red, 
]{hyperref}
\usetikzlibrary{arrows.meta, positioning, calc}

\usepackage[utf8]{inputenc}

\calclayout

\usepackage{autobreak}
\allowdisplaybreaks

\makeatletter
\@namedef{subjclassname@2020}{%
  \textup{2020} Mathematics Subject Classification}
\makeatother

\theoremstyle{plain}
\newtheorem{theorem}[equation]{Theorem}
\newtheorem{lemma}[equation]{Lemma}

\newtheorem{proposition}[equation]{Proposition}

\theoremstyle{definition}
\newtheorem{definition}[equation]{Definition}
\newtheorem{remark}[equation]{Remark}

\numberwithin{equation}{section} 

\def\A{\mathcal{A}}

\def\cD{\mathcal{D}}

\def\cH{\mathcal{H}}
\def\Hn{\mathbb{H}^n}

\def\Q{\mathcal{Q}}

\def\I{\mathbb{I}}
\def\R{\mathbb{R}}
\def\Rn{\mathbb{R}^n}

\def\W{\mathcal{W}}
\def\w{\omega}
\def\b{\mathbf{b}}
\def\pom{\partial \Omega}
\def\div{\mathrm{div}}

\newcommand{\supp}{\operatorname{supp}}
\newcommand{\dist}{\operatorname{dist}}
\newcommand{\diam}{\operatorname{diam}}

\newcommand{\UR}{\mathrm{UR}}
\newcommand{\CAD}{\mathrm{CAD}}
\newcommand{\CME}{\mathrm{CME}}

\newcommand{\BWGL}{\operatorname{BWGL}}
\newcommand{\Lip}{\operatorname{Lip}}
\newcommand{\loc}{\operatorname{loc}}

\DeclareMathOperator{\capacity}{Cap}
\DeclareMathOperator{\divH}{div_H}

\newcommand{\eps}{\varepsilon}

\newcommand{\nH}{\nabla_H}
\newcommand{\BP}{\operatorname{BP}}
\newcommand{\iLG}{\mathrm{iLG}}

\providecommand{\ip}[2]{\langle #1,#2\rangle}

\begin{document}

\author{Mingming Cao}
\address{Mingming Cao\\
Institute for Advanced Study in Mathematics\\ 
Harbin Institute of Technology\\ 
Harbin 150001\\
People's Republic of China}
\email{mingming.cao@hit.edu.cn}

\thanks{The author was supported by the National Natural Science Foundation of China (No. 12571101, 12526417, and 12671117).}

\year=2026 \month=12 \day=28

\date{\today}




\title{The Heisenberg analogue of Dahlberg's conjecture}

\begin{abstract}
We establish an analogue of Dahlberg's conjecture in the Heisenberg group $\Hn$ ($n \ge 2$). Let $\Omega \subset \Hn$ be a $1$-sided chord-arc domain, and let $L = -\mathrm{div}_H(A \nabla_H)$ be a real uniformly elliptic operator satisfying the Dahlberg--Kenig--Pipher (DKP) condition. We prove that the following are equivalent: (1) $\omega_L \in A_{\infty}(\sigma)$, (2) $\partial\Omega$ is uniformly rectifiable, (3) $\Omega$ is a chord-arc domain. Here, $\omega_L$ is the $L$-harmonic measure, $\sigma = \cH^{2n+1}|_{\partial \Omega}$ is the surface measure, and uniform rectifiability is understood in the sense of big pieces of big pieces of intrinsic Lipschitz graphs. Neither symmetry of the coefficients nor smallness of the Carleson norm in the DKP condition is assumed. We also characterize uniform rectifiability by the bilateral weak geometric lemma. Besides, under uniform ellipticity alone, we obtain the equivalence between $\omega_L \in A_{\infty}(\sigma)$ and Carleson measure estimates for all bounded weak solutions of $L$. The proofs include a blow-up argument yielding exterior corkscrews, Carleson measure estimates based on corona decompositions, and an intrinsic height--flux decomposition whose antisymmetric correction cancels the central commutator.
\end{abstract}

\maketitle

\section{Introduction}\label{sec:main}

\subsection{Historical background}
The relationship between the boundary behavior of solutions to partial differential equations and the geometry of rough domains has been a central theme at the intersection of harmonic analysis, geometric measure theory, and PDEs for more than a century. In 1924, Wiener established his celebrated criterion \cite{Wie}, which characterizes the continuity of harmonic functions at the boundary. By contrast, when continuous boundary data are replaced by $L^p$ data for elliptic operators with variable coefficients---or when one asks whether elliptic measure is mutually absolutely continuous with respect to surface measure---the problem becomes sensitive to both the oscillation of the coefficient matrix and the rectifiability of the boundary.

For the Laplacian $-\Delta$, F. and M. Riesz \cite{RR} proved in 1916 that on any simply connected planar domain with a rectifiable boundary, harmonic measure and arclength are mutually absolutely continuous. Following planar quantitative refinements \cite{Lav}, Dahlberg \cite{Dah} showed on Lipschitz domains in $\Rn$ that harmonic measure $\w_{-\Delta}$ satisfies a scale-invariant $L^2$ reverse H\"{o}lder inequality with respect to surface measure $\sigma$, and hence belongs to $A_\infty(\sigma)$. Based on potential-theoretic methods on Lipschitz \cite{CFMS} and nontangentially accessible domains \cite{JK}, David and Jerison \cite{DJ} and, independently, Semmes \cite{Sem} extended this $A_{\infty}(\sigma)$ property to chord-arc domains. These results  motivated the theory of uniform rectifiability \cite{DS91, DS93}.  More generally, on 1-sided chord-arc domains, Hofmann and Martell \cite{HM} proved that uniform rectifiability of $\pom$ implies $\omega_{-\Delta} \in A_\infty(\sigma)$, and together with Uriarte-Tuero \cite{HMU} established the converse; in turn, uniform rectifiability of $\pom$ forces the exterior corkscrew condition \cite{AHMNT}. Subsequent work established the general qualitative converse to the F. and M. Riesz theorem \cite{AHMMMTV}, the geometric characterization of $L^p$ solvability without doubling assumptions on $\omega_{-\Delta}$ \cite{AHMMT}, and characterizations of uniform rectifiability via Carleson measure estimates for bounded harmonic functions \cite{GMT, HMM16}.

For divergence form elliptic operators $L = -\div(A \nabla)$ with real variable coefficients, the situation is quite different from that of Wiener's criterion: even on the unit ball with continuous coefficients, $L$-harmonic measure $\w_L$ can be completely singular with respect to surface  measure $\sigma$ \cite{CFK}. In 1984, Dahlberg conjectured the optimal regularity condition on $A$ guaranteeing quantitative absolute continuity: if $A$ is locally Lipschitz with $|\nabla A(X)|\delta(X) \in L^{\infty}(\Omega)$ and $|\nabla A(X)|^2 \delta(X) \, dX$ is a Carleson measure---now known as the Dahlberg--Kenig--Pipher (DKP) condition---then $\w_L \in A_{\infty}(\sigma)$ on Lipschitz domains. This conjecture led to major advances in area integral estimates and perturbation theory \cite{Dah86, DJK}, while Fefferman, Kenig, and Pipher \cite{FKP} demonstrated the sharpness of the quadratic Carleson condition. In 2001, Kenig and Pipher \cite{KP} settled Dahlberg's conjecture affirmatively on Lipschitz domains. These  developments naturally suggested the equivalence of $\omega_L \in A_\infty(\sigma)$, uniform rectifiability of $\pom$, and the chord-arc property of $\Omega$ for DKP operators on $1$-sided chord-arc domains. After partial results under a stronger $W^{1,1}$-type Carleson condition \cite{HMT, TZ}, together with the equivalence between $\w_L \in A_{\infty}(\sigma)$ and Carleson measure estimates, as well as perturbation theory \cite{CHMT}, Hofmann, Martell, Mayboroda, Toro, and Zhao \cite{HMMTZ} fully established this equivalence on $1$-sided chord-arc domains. Their proof first treated small Carleson constants via blow-up compactness to the constant-coefficient Euclidean theorem, and then bootstrapped to arbitrary finite Carleson norms on sawtooth subdomains by Carleson measure extrapolation \cite{HMM16, LM}.

\subsection{Motivation}
The Euclidean theory relies on three basic features of $\Rn$: dilations are isotropic, the elliptic operator differentiates in all directions, and tangent hyperplanes are flat affine subspaces under commutative translations. In sub-Riemannian geometry, PDEs on CR manifolds, and several complex variables, the Heisenberg group $\Hn$ serves as the prototypical noncommutative Carnot group model \cite{FS}. Here, differential operators of the form $L = -\div_H(A \nabla_H)$ act solely along the $2n$-dimensional bracket-generating horizontal distribution $\operatorname{span}\{X_1, \dots, X_{2n}\}$, whose nontrivial commutation relations $[X_i, X_j] = -J_{ij}T$ span the vertical center $T = \partial_t$, while group dilations $\delta_r(z, t) = (rz, r^2 t)$ scale anisotropically with homogeneous dimension $\Q = 2n + 2$.

In view of the Euclidean theory, it is natural to ask whether a complete Dahlberg theory can be developed for horizontal DKP operators on $\Hn$. This necessarily requires genuinely new ideas beyond a routine adaptation of Euclidean arguments. For the Kohn sub-Laplacian, Jerison \cite{Jer811, Jer812} showed that even on Euclidean $\mathscr{C}^{\infty}$ domains in $\Hn$, characteristic points---boundary points where the horizontal distribution is tangent to $\pom$---can cause a marked loss of boundary regularity. Subsequent work on subelliptic boundary behavior in NTA \cite{CG, CGN} and smooth domains \cite{GP} made clear that Euclidean smooth or Lipschitz graphs are not the natural local models for sub-Riemannian boundaries. Instead, in the sub-Riemannian geometric measure theory developed by Franchi, Serapioni, and Serra Cassano \cite{FSS01, FSS06}, the canonical codimension-$1$ rectifiable models in $\Hn$ are intrinsic Lipschitz graphs over vertical subgroups. Building on this framework, F\"{a}ssler, Orponen, and Rigot \cite{FOR} proved that Semmes surfaces in $\Hn$ (whose boundaries are $2$-sided chord-arc domains) contain big pieces of intrinsic Lipschitz graphs, while Chousionis, Li, and Young \cite{CLY22} established the sub-Riemannian strong geometric lemma for intrinsic Lipschitz graphs when $n \ge 2$.

These geometric breakthroughs bring a central analytic and free boundary question to the forefront: \emph{Does the $L$-harmonic measure $\w_L$ generated by degenerate horizontal diffusion on $\Hn$ distinguish intrinsically uniformly rectifiable boundaries from purely unrectifiable ones? Conversely, does the DKP condition on the horizontal gradient $\nabla_H A$ suffice to guarantee $\w_L \in A_{\infty}(\sigma)$ on chord-arc domains in $\Hn$?}

The purpose of this paper is to answer these questions in full generality on 1-sided chord-arc domains $\Omega \subset \Hn$ ($n \ge 2$).

\subsection{Main result}
To state the main result, let us recall some definitions. We refer to Section \ref{sec:pre} for more details about the Heisenberg group $\Hn$, which agrees with $\R^{2n} \times \R$ as a set and which can be viewed as a metric space of Hausdoff dimension $2n+2$ when equipped with the Kor\'{a}nyi metric $d$. 

Let $\Omega \subset \Hn$ be an open set, and denote $\sigma=\cH^{2n+1}|_{\pom}$ and $\delta(X) = \dist(X, \pom)$. Let $A = (a_{ij})_{1 \le i, j \le 2n} : \Omega \to \R^{2n \times 2n}$ be a real (not necessarily symmetric) measurable matrix-valued function, and consider the operator $L = -\div_H(A \nabla_H)$, where $\nabla_H$ and $\div_H$ denote the horizontal gradient and horizontal divergence. We say that $L$ is a {\tt uniformly elliptic operator} if $A$ satisfies the {\tt uniform ellipticity condition}: for some constant $\Lambda \ge 1$, 
\begin{equation*}
\langle A(X) \xi, \xi \rangle \ge \Lambda^{-1} |\xi|^2 
\quad \text{ and } \quad 
|\langle A(X) \xi, \eta \rangle| \le \Lambda |\xi| |\eta|, 
\end{equation*}
for all $\xi, \eta \in \R^{2n}$ and a.e. $X \in \Omega$. We say that $L$ satisfies the {\tt Dahlberg-Kenig-Pipher (DKP) condition} if $A \in \Lip_{\loc}(\Omega)$, $|\nabla_H A| \delta(\cdot) \in L^{\infty}(\Omega)$, and 
\begin{equation*}
\sup_{\substack{q \in \pom \\ 0 < r < \diam(\pom)}}
\frac{1}{r^{2n+1}} \iint_{B(q, r) \cap \Omega} |\nabla_H A(X)|^2 \delta(X) \, dX < \infty.
\end{equation*}

Our main result relates the analytic information of $L$-harmonic measure to the geometry of the domain and its boundary.

\begin{theorem}\label{thm:main}
Let $\Omega \subset \Hn$, $n \ge 2$, be a 1-sided chord-arc domain (cf. Definition~\ref{def:CAD}), and let $L = -\div_H(A \nabla_H)$ be a real uniformly elliptic operator satisfying the DKP condition. Then the following are equivalent:
\begin{list}{\rm (\theenumi)}{\usecounter{enumi}\leftmargin=1cm \labelwidth=1cm \itemsep=0.1cm \topsep=0.2cm \renewcommand{\theenumi}{\arabic{enumi}}}
 
\item\label{list-Ai} $\w_L \in A_{\infty}(\sigma)$ (cf. Definition~\ref{def:Ainfty}).

\item\label{list-UR} $\pom$ is uniformly rectifiable (cf. Definition~\ref{def:UR}).

\item\label{list-CAD} $\Omega$ is a chord-arc domain (cf. Definition~\ref{def:CAD}).
\end{list}
\end{theorem}

Let us discuss the proof of Theorem \ref{thm:main}. To show it, we will follow the scheme below
\begin{align*}
\UR \Longrightarrow \CAD \Longrightarrow \UR
\quad \text{ and } \quad
\w_L \in A_{\infty}(\sigma) \Longrightarrow \CAD \Longrightarrow \w_L \in A_{\infty}(\sigma).
\end{align*}
Our proof is different from the Euclidean argument \cite{HMMTZ},  where the authors completed the cycle of implications $\w_L \in A_{\infty}(\sigma) \Longrightarrow \UR \Longrightarrow \CAD \Longrightarrow \w_L \in A_{\infty}(\sigma)$. In Euclidean spaces, the implication $\w_L \in A_{\infty}(\sigma) \Longrightarrow \UR$ is the main objective of \cite{HMMTZ}, while $\UR \Longrightarrow \CAD$ and $\CAD \Longrightarrow \w_L \in A_{\infty}(\sigma)$ are respectively contained in \cite{AHMNT} and \cite{DJ, KP}.

In the current situation, to show the equivalence $\UR \iff \CAD$, we give a geometric characterization of $\UR$ via the bilateral weak geometric lemma.

\begin{theorem}\label{thm:URBWGL}
Let $E \subset \Hn$ be a $(2n+1)$-ADR set. Then $E$ is uniformly rectifiable if and only if $E$ satisfies the bilateral weak geometric lemma for vertical hyperplanes (or $\BWGL_v$ for short), i.e., for every $\varepsilon > 0$ there exists $C_{\varepsilon} \in (0, \infty)$ such that
\[
\sup_{\substack{x \in E \\ 0 < R < \diam E}} 
\frac{1}{R^{2n+1}} \int_0^R \int_{E \cap B(x,R)} 
\mathbf{1}_{\{b\beta_{v, E}(y, r) > \varepsilon\}} \, d\cH^{2n+1}(y) \,\frac{dr}{r}
\le C_{\varepsilon},
\]
where
\[
b\beta_{v, E}(x, r)
:= \inf_P \bigg[\sup_{y \in E \cap B(x, r)} \frac{d(y,P)}{r}
+ \sup_{y \in P \cap B(x, r)} \frac{d(y, E)}{r} \bigg].
\]
Here, the infimum runs over all vertical hyperplanes $P \subset \Hn$. 
\end{theorem}

The equivalence $\UR \iff \CAD$ follows from $\UR \Longrightarrow \BWGL_v \Longrightarrow \CAD \Longrightarrow \BP(\iLG) \Longrightarrow \UR$, which will be justified in Section \ref{sec:BWGL}.

To justify $\w_L \in A_{\infty}(\sigma) \Longrightarrow \CAD$, we use stopping-time and compactness argument. Using only finiteness of the DKP norm, we select arbitrarily long complete dyadic blocks with controlled harmonic measure densities and arbitrarily small coefficient estimates. Then failure of a uniform exterior corkscrew condition would yield a constant-coefficient operator on the entire complement of a globally ADR set and a positive adjoint-harmonic function comparable to the distance to that set, see Lemmas \ref{cmp:domain-limit} and \ref{cmp:analytic-limit}. A multiscale comparison near a noncharacteristic contact point of an interior tangent ball contradicts the linear upper bound for this function, see Proposition \ref{prop:pcu}. Thus, compactness argument reduces the quantitative geometric conclusion to the qualitative exclusion of a global limiting configuration, which yields an exterior corkscrew constant depending only on the prescribed data. Our proof mechanism is markedly different from that of \cite{HMT} and \cite{HMMTZ}. The former mainly relies on integration by parts and Green-function energy estimates to establish a Carleson packing condition for the bad dyadic cubes failing the exterior corkscrew condition. To show $\w_L \in A_{\infty}(\sigma) \Longrightarrow \UR$, the latter first handled the small constant case, that is, when the DKP condition holds with a suﬃciently small constant, then utilized a bootstrapping argument to pass from the case of small Carleson norm to the large constant case.

In order to prove $\CAD \Longrightarrow \w_L \in A_{\infty}(\sigma)$, we establish the analytic equivalence between $\w_L \in A_{\infty}(\sigma)$ and Carleson measure estimates for uniformly elliptic operators.

\begin{theorem}\label{thm:CME}
Let $\Omega \subset \Hn$, $n \ge 2$, be a 1-sided chord-arc domain, and let $L = -\div_H(A \nabla_H)$ be a real uniformly elliptic operator. Then the following are equivalent:
\begin{list}{\rm (\theenumi)}{\usecounter{enumi}\leftmargin=1cm \labelwidth=1cm \itemsep=0.1cm \topsep=0.2cm \renewcommand{\theenumi}{\alph{enumi}}}

\item\label{list-cme-a} $\w_L \in A_{\infty}(\sigma)$ (cf. Definition \ref{def:Ainfty}).

\item\label{list-cme-b} Every bounded $L$-harmonic function satisfies Carleson measure estimates; that is, there exists a constant  $C \in (0, \infty)$ such that every bounded weak solution $u$ of $Lu=0$ satisfies
\begin{equation*}
\sup_{\substack{q \in \pom \\ r>0}} \frac{1}{r^{2n+1}} 
\iint_{B(q, r) \cap \Omega} |\nabla_H u(X)|^2 \delta(X) \, dX
\le C \|u\|_{L^{\infty}}^2.
\end{equation*}
\end{list}
\end{theorem}

Simply write $\CME$ for the estimate in \eqref{list-cme-b}. Theorem \ref{thm:CME} is the Heisenberg analogue of \cite[Theorem 1.1]{CHMT}, and enables us to reduce $\CAD \Longrightarrow \w_L \in A_{\infty}(\sigma)$ to $\CAD \Longrightarrow \CME$. The proof of the latter relies on corona decomposition of Naor and Young \cite{NY}, and is novel even in the Euclidean setting. 

The rest of the paper is organized as follows. Section \ref{sec:pre} contains some preliminaries, definitions and tools that will be used throughout. In Section~\ref{sec:BWGL}, we first prove the equivalence between uniform rectifiability and the bilateral weak geometric lemma for vertical hyperplanes, then uniform rectifiability is equivalent to the exterior corkscrew condition on a 1-sided chord-arc domain. After that, Sections \ref{sec:AiCAD} and \ref{sec:CADCME} are devoted to showing $\w_L \in A_{\infty}(\sigma)$ implies the exterior corkscrew condition, and CAD implies Carleson measure estimates, respectively. Finally, the proof of Theorem \ref{thm:CME} is presented in Section \ref{sec:AiCME}.

\section{Preliminaries}\label{sec:pre}

\subsection{Geometry and horizontal operators}

Identify $\Hn$ with $\R^{2n}\times\R$. Fix an orthogonal skew-symmetric matrix
$J$ with $J^2=-I$ and use the convention
\[
 (z,t)\cdot(w,s)=\bigl(z+w,t+s+\tfrac12\langle Jz,w\rangle\bigr),
 \qquad
 X_j=\partial_{z_j}+\tfrac12(Jz)_j\partial_t.
\]
Writing $T=\partial_t$, this convention gives
$[X_i,X_j]=-J_{ij}T$. The horizontal fields have zero divergence with
respect to Haar measure.
The dilations and gauge are
\[
 \delta_r(z,t)=(rz,r^2t),\qquad
 N(z,t)=(|z|^4+16t^2)^{1/4},\qquad
 d_K(P,Q)=N(P^{-1}Q).
\]
We also write $\|P\|_K=N(P)$. The norms of horizontal vectors in
these formulas are Euclidean norms. Left translations and dilations
satisfy
\[
 d_K(q\delta_rP,q\delta_rQ)=r\,d_K(P,Q),\qquad
 d_{CC}(q\delta_rP,q\delta_rQ)=r\,d_{CC}(P,Q).
\]
The second identity follows from the horizontal-length definition
of $d_{CC}$ below. Thus each metric retains its own radius and
distance convention under the rescalings used in the proofs.
Haar measure scales by $r^{\Q}$ and horizontal derivatives by $r^{-1}$.
Thus $|B(q,r)|\asymp r^{\Q}$. The notation $U\Subset V$ means that the closure
of $U$ is a compact subset of $V$.

\begin{definition}\label{def:CAD}
Let $\Omega\subsetneq\Hn$ be a nonempty connected open set.
Consider the following conditions.
\begin{enumerate}
\item \emph{Interior corkscrews.} There is $c \in(0, 1)$ such that, for every $q\in\partial\Omega$ and
$0<r<\diam(\Omega)$, there is $A_{q, r} \in\Omega$ with $B(A_{q,r},c r) \subset B(q,r)\cap\Omega$.

\item \emph{Harnack chains.} There is $C \ge 1$ such that
every pair of distinct points $X,Y\in\Omega$ can be joined by a finite
sequence $B_j=B(Z_j,r_j)\subset\Omega$, $1\le j\le N$, satisfying $X \in B_1$, $Y \in B_N$, $B_j \cap B_{j+1} \ne \varnothing$, $1 \le j < N$, $C^{-1} r_j \le \dist(B_j,\partial\Omega)\le C r_j$, and
\begin{equation*}
 N\le C \left(2+\log_2^+
        \frac{d_K(X,Y)}{\min\{\delta(X), \delta(Y)\}}\right).
\end{equation*}
Here $\log_2^+t=\max\{0,\log_2t\}$. 

\item \emph{ADR boundary.} There is $C \ge1$ such that
\begin{equation*}
C^{-1} r^{2n+1} \le \cH^{2n+1}(\pom \cap B(q,r)) \le C r^{2n+1} , \quad\forall 
q \in \pom, \, 0 < r < \diam(\pom).
\end{equation*}
\end{enumerate}
A \emph{1-sided chord-arc domain} satisfies (1)--(3).
We call a domain satisfying (1) and (2) a \emph{uniform domain}. A \emph{chord-arc domain} is a 1-sided
chord-arc domain that also satisfies the exterior corkscrew condition:
for some $c_{\mathrm{ext}}>0$, every $q\in\partial\Omega$ and
$0<r<\diam(\partial\Omega)$ admit
$Y_{q,r}\in\Hn\setminus\overline\Omega$ such that $B(Y_{q,r},c_{\mathrm{ext}}r) \subset B(q,r)\setminus\overline\Omega$.
\end{definition}

\subsection{Uniform-curve characterization}

For an absolutely continuous horizontal curve $\gamma=(z,t)$,
\[
 \dot t=\tfrac12\langle Jz,\dot z\rangle,
 \qquad \ell_{CC}(\gamma)=\int|\dot z(s)|\,ds.
\]
The CC distance is the infimum of these lengths. This horizontal
length equals its $d_{CC}$-metric arclength, and every CC-rectifiable curve
has a horizontal arclength parametrization
\cite[Proposition~1.1]{HZ15}. Whenever a horizontal curve is used
below, its length and arclength parameter are measured in $d_{CC}$;
in particular, $\ell(\gamma)$ abbreviates $\ell_{CC}(\gamma)$.
Its displacement in $d_K$ is controlled by this length through
\eqref{geo:metric-comparison}.

\begin{lemma}\label{geo:koranyi-paths}
For every $p,q\in\Hn$, there is a horizontal curve $\gamma$ joining $p$
to $q$ such that
\begin{equation}\label{geo:koranyi-radial-path}
 \ell_{CC}(\gamma)\le\sqrt\pi\,d_K(p,q),\qquad
 d_K(p,\gamma(s))\le d_K(p,q)\quad\text{at every point of the curve}.
\end{equation}
Consequently
\begin{equation}\label{geo:metric-comparison}
 d_K(p,q)\le d_{CC}(p,q)\le\sqrt\pi\,d_K(p,q).
\end{equation}
In particular, any two points of $B_K(p,r)$ can be joined inside that
ball by a horizontal curve of length at most $2\sqrt\pi\,r$.
\end{lemma}
\begin{proof}
By left invariance it suffices to join the origin to $q=(z,t)$.
We use the circular-arc parametrization of
\cite[Theorem~2.1 and Corollary~2.7]{HZ15}, written in the
normalization of our group law. We need only its length and radial
bounds, which we verify directly.
If $t=0$, the horizontal segment from $0$ to $(z,0)$ has the required
properties. Suppose $t\ne0$, and write $\varepsilon=\operatorname{sgn}t$.
For a unit horizontal vector $v$, a number $\omega>0$, and
$0<\theta\le2\pi$, put $L=\theta/\omega$ and define, for $0\le s\le L$,
\begin{equation}\label{geo:circular-arc}
 \gamma(s)=\left(
 \frac{\sin(\omega s)v+\varepsilon(1-\cos(\omega s))Jv}{\omega},
 \frac{\varepsilon(\omega s-\sin(\omega s))}{2\omega^2}
 \right)=:(z_s,t_s).
\end{equation}
Since $J$ is orthogonal and skew-symmetric,
\[
 |\dot z_s|=1,\qquad
 \dot t_s=\frac{\varepsilon(1-\cos(\omega s))}{2\omega}
          =\tfrac12\langle Jz_s,\dot z_s\rangle.
\]
Thus $\gamma$ is horizontal and its horizontal length is $L$.

If $z\ne0$, continuity and the endpoint limits of
\[
 f(\theta)=\frac{\theta-\sin\theta}{4(1-\cos\theta)},\qquad
 \lim_{\theta\downarrow0}f(\theta)=0,
 \qquad\lim_{\theta\uparrow2\pi}f(\theta)=+\infty,
\]
give a $\theta\in(0,2\pi)$ such that
$f(\theta)=|t|/|z|^2$. Set
\[
 \omega=\frac{2\sin(\theta/2)}{|z|},\qquad
 v=\left(\cos(\theta/2)I-\varepsilon\sin(\theta/2)J\right)\frac{z}{|z|}.
\]
Then $|v|=1$, and substitution in \eqref{geo:circular-arc} gives
$\gamma(L)=(z,t)$. If $z=0$, choose any unit $v$ and take
$\theta=2\pi$ and $\omega=\sqrt{\pi/|t|}$; these choices again give
$\gamma(L)=(0,t)$.

Write $u=\omega s$. Direct calculation gives
\[
 N(\gamma(s))^4
 =\frac4{\omega^4}\left((1-\cos u)^2+(u-\sin u)^2\right),
\]
and
\[
 \frac{d}{du}\left((1-\cos u)^2+(u-\sin u)^2\right)
 =2u(1-\cos u)\ge0\qquad(0\le u\le2\pi).
\]
Hence $N(\gamma(s))\le N(q)$ along the entire curve. To bound its length,
if $0<\theta\le\pi$, then
\[
 L=\frac{\theta}{2\sin(\theta/2)}|z|
 \le\frac\pi2|z|\le\sqrt\pi\,N(q).
\]
If $\pi\le\theta\le2\pi$, then $\theta-\sin\theta\ge\theta$ and
\[
 N(q)\ge\frac{\sqrt{2\theta}}{\omega},\qquad
 \frac{L}{N(q)}\le\sqrt{\theta/2}\le\sqrt\pi.
\]
This proves \eqref{geo:koranyi-radial-path} and the upper estimate in
\eqref{geo:metric-comparison}. For the lower estimate, direct differentiation
of the regularized gauge $N_\epsilon=(|z|^4+16t^2+\epsilon^4)^{1/4}$ gives
\[
 |\nabla_HN_\epsilon(z,t)|
 =\frac{|z|(|z|^4+16t^2)^{1/2}}
        {( |z|^4+16t^2+\epsilon^4)^{3/4}}\le1.
\]
Integrating along any horizontal curve $\gamma=(z_s,t_s)$ from $0$ to
$q$ and letting $\epsilon\downarrow0$ yields
$N(q)\le\int|\dot z_s|\,ds$. Taking the infimum of these horizontal
lengths gives $d_K\le d_{CC}$.
Finally, join two points in $B_K(p,r)$ by their respective curves to
$p$; both curves stay in $B_K(p,r)$ and their lengths sum to at most
$2\sqrt\pi\,r$.
\end{proof}

Set $C_{\mathrm{met}}=\sqrt\pi$. We record the consequences of
\eqref{geo:metric-comparison} that will be used to change metrics.
For every nonempty $F\subset\Hn$, $p\in\Hn$ and $r>0$, we have
\begin{equation}\label{geo:metric-translations}
 \begin{gathered}
 d_K(p,F)\le d_{CC}(p,F)\le C_{\mathrm{met}}d_K(p,F),\\
 B_{CC}(p,r)\subset B_K(p,r)\subset B_{CC}(p,C_{\mathrm{met}}r),\\
 \diam_{d_K}F\le\diam_{d_{CC}}F
                    \le C_{\mathrm{met}}\diam_{d_K}F.
 \end{gathered}
\end{equation}
Taking infima over $F$ proves the first comparison, and taking suprema
of pairwise distances proves the last one. For $a>0$, Hausdorff measures
with the same normalization satisfy
\begin{equation}\label{geo:hausdorff-translations}
 \mathcal H^a_{d_K}(F)\le\mathcal H^a_{d_{CC}}(F)
             \le C_{\mathrm{met}}^a\mathcal H^a_{d_K}(F).
\end{equation}
Indeed, every covering set $U$ satisfies
$\diam_{d_K}U\le\diam_{d_{CC}}U\le C_{\mathrm{met}}\diam_{d_K}U$;
apply these bounds in the Hausdorff contents, with the covering cutoff
multiplied by $C_{\mathrm{met}}$ for the second inequality, and let that
cutoff decrease to zero. The same inequalities hold for integrals of
nonnegative Borel functions against the corresponding restricted measures.

For a nonempty closed set $F$, write
$\delta_F=d_K(\cdot,F)$ and $\delta_{F,CC}=d_{CC}(\cdot,F)$.
Thus $\delta_F\le\delta_{F,CC}\le C_{\mathrm{met}}\delta_F$.
For a domain $\Omega$, the domain subscript denotes distance to its
boundary: $\delta_{\Omega,CC}=d_{CC}(\cdot,\partial\Omega)$,
just as $\delta_\Omega=d_K(\cdot,\partial\Omega)$.
In particular, $\delta_F$ satisfies
\begin{equation}\label{geo:distance-horizontal-lipschitz}
 |\delta_F(p)-\delta_F(q)|\le d_K(p,q)\le d_{CC}(p,q),
 \qquad |\nabla_H\delta_F|\le1\quad\text{a.e.}
\end{equation}
For the derivative statement, the restriction of $\delta_F$ to each
unit-speed horizontal line is 1-Lipschitz. Differentiation along these
lines gives $|v\cdot\nabla_H\delta_F|\le1$ almost everywhere for each
unit horizontal vector $v$. Applying this to a countable dense set of
such vectors gives the displayed norm bound; the derivatives are also
weak derivatives, by integration along the measure-preserving horizontal
flows.
The same comparisons apply to the weights in the DKP and Carleson
estimates. For every nonnegative Borel function $g$ on $\Omega$,
\[
 \begin{aligned}
 \int_{\Omega\cap B_{CC}(q,r)}\delta_{\Omega,CC}g\,dX
 &\le C_{\mathrm{met}}
       \int_{\Omega\cap B_K(q,r)}\delta_\Omega g\,dX,\\
 \int_{\Omega\cap B_K(q,r)}\delta_\Omega g\,dX
 &\le\int_{\Omega\cap B_{CC}(q,C_{\mathrm{met}}r)}
                   \delta_{\Omega,CC}g\,dX.
 \end{aligned}
\]
Taking $g=|\nabla_HA|^2$ or $g=|\nabla_Hu|^2$ gives the
corresponding conversion of the weighted estimates. The DKP and
CME conditions stated in this paper use $\delta_\Omega$ and $B_K$.
When an estimate is stated for CC radii below $R_0$, its application
to $B_K(p,r)$ uses CC radius $C_{\mathrm{met}}r<R_0$.
If the hypotheses are required up to the enlarged CC radius $aR$,
we impose $aC_{\mathrm{met}}r<R_0$ instead. These fixed factors
are included in the upper-scale restrictions below.

Smooth cutoffs on Kor\'anyi balls can also be constructed directly.
Choose $\psi\in C^\infty([0,\infty))$ with $0\le\psi\le1$,
$\psi=1$ on $[0,1]$, and $\operatorname{supp}\psi\subset[0,2)$.
For $q\in\Hn$ and $r>0$, put
\begin{equation}\label{geo:koranyi-cutoff}
 \begin{gathered}
 \zeta_{q,r}(X)=\psi\!\left(\frac{N(q^{-1}X)}r\right),\qquad
 \zeta_{q,r}=1\ \text{on }B_K(q,r),\\
 \operatorname{supp}\zeta_{q,r}\Subset B_K(q,2r),\qquad
 |\nabla_H\zeta_{q,r}|\le C/r.
 \end{gathered}
\end{equation}
The gradient bound follows from $|\nabla_HN|\le1$, proved by the
regularized-gauge calculation above. Constancy of $\psi$ near zero
makes the cutoff smooth at $q$. Other fixed inner and outer radius
ratios give the same estimate, with the constant depending on the gap
between them.

\begin{proposition}
\label{prop:geometry-equivalence}
Let $\Omega\subsetneq\Hn$ be a nonempty domain with nonempty boundary.
The interior corkscrew and Harnack chain conditions
\textup{(i)}--\textup{(ii)} of Definition~\ref{def:CAD} are
quantitatively equivalent to the following curve condition:
there is $C_U\ge1$ such that every pair $X,Y\in\Omega$ can be joined
by a CC-rectifiable curve $\gamma:[0,\ell]\to\Omega$, parameterized
by CC arclength, with
\begin{equation}\label{eq:cc-uniform-curves}
 \ell\le C_Ud_{CC}(X,Y),\qquad
 d_{CC}(\gamma(t),\partial\Omega)
 \ge C_U^{-1}\min\{t,\ell-t\}\quad(0\le t\le\ell).
\end{equation}
\end{proposition}

\begin{proof}
The corresponding Euclidean characterization is discussed in
\cite[Theorem~2.15 and Appendix]{AHMNT}. We give the proof here
because the chain balls are measured with $d_K$, whereas the curves
are parametrized by CC arclength. Set $E=\partial\Omega$ and
$\delta=d_K(\cdot,E)$, and use
\eqref{geo:metric-comparison} with $C_{\mathrm{met}}=\sqrt\pi$.

Kor\'anyi balls are connected: the curve
$t\mapsto Z\delta_t(Z^{-1}W)$ joins $Z$ to each
$W\in B_K(Z,R)$ while remaining in that ball. Consequently
\[
 d_K(Z,\Hn\setminus\Omega)=d_K(Z,\partial\Omega)=\delta(Z)
 \quad(Z\in\Omega),
\]
and $B_K(Z,\delta(Z))\subset\Omega$.

\emph{CC-uniform curves imply interior corkscrews.}
Fix $q\in\partial\Omega$ and $0<r<\diam(\Omega)$. Since $r<\diam(\Omega)$,
there are $P,Q\in\Omega$ with $d_K(P,Q)>r$. The triangle inequality
implies that one of them, denoted by $Y$, satisfies
$d_K(q,Y)>r/2$. This choice is valid also when $r$ is close to the
finite diameter of $\Omega$. Choose $X\in\Omega$ with
$d_K(q,X)<r/16$, and let $\gamma:[0,\ell]\to\Omega$ be a CC-uniform
curve from $X$ to $Y$, parameterized by CC arclength. By continuity,
there is $t_0\in(0,\ell)$ such that
$d_K(q,\gamma(t_0))=r/4$. Put $A_{q,r}=\gamma(t_0)$. Then
\[
 t_0\ge C_{\mathrm{met}}^{-1}d_K(X,A_{q,r})>\frac{3r}{16C_{\mathrm{met}}},
 \qquad
 \ell-t_0\ge C_{\mathrm{met}}^{-1}d_K(A_{q,r},Y)>\frac r{4C_{\mathrm{met}}}.
\]
The cigar condition and the comparison of boundary distances give
\[
 \delta(A_{q,r})
 \ge C_{\mathrm{met}}^{-1}d_{CC}(A_{q,r},\partial\Omega)
 \ge\frac{3r}{16C_{\mathrm{met}}^2C_U}.
\]
Thus $c_{\mathrm{in}}=(16C_{\mathrm{met}}^2C_U)^{-1}$ works, because
$d_K(q,A_{q,r})+c_{\mathrm{in}}r<r$.
This proves the corkscrew condition over its full prescribed range.

\emph{CC-uniform curves imply Harnack chains.}
Suppose first that $X\ne Y$. Set
$h=\min\{\delta(X),\delta(Y)\}>0$, and choose a CC-uniform curve
$\gamma:[0,\ell]\to\Omega$ joining these two points. For
$a(t)=\min\{t,\ell-t\}$, the endpoint depths and the cigar condition
give
\[
 \delta(\gamma(t))\ge h-C_{\mathrm{met}} a(t),
 \qquad
 \delta(\gamma(t))\ge\frac{a(t)}{C_{\mathrm{met}} C_U}.
\]
If $a(t)\le h/(2C_{\mathrm{met}})$, use the first bound; otherwise use the
second one. In both cases,
\begin{equation}\label{eq:uniform-curve-depth-profile}
 \delta(\gamma(t))\ge c_0\bigl(h+a(t)\bigr),
 \qquad c_0=(4C_{\mathrm{met}}^2C_U)^{-1},
 \qquad \ell\le C_{\mathrm{met}} C_Ud_K(X,Y).
\end{equation}
Also $t\mapsto\delta(\gamma(t))$ is $C_{\mathrm{met}}$-Lipschitz.

Set $\vartheta=(16C_{\mathrm{met}}^2)^{-1}$ and
$b=\vartheta/(4C_{\mathrm{met}})$. Start with $t_1=0$. Given $t_i<\ell$,
set
\[
 d_i=\delta(\gamma(t_i)),\qquad
 t_{i+1}=\min\{\ell,t_i+bd_i\}.
\]
Stop when $t_N=\ell$, and set, for $1\le i\le N$,
\[
 Z_i=\gamma(t_i),\qquad d_i=\delta(Z_i),\qquad
 r_i=\vartheta d_i,\qquad B_i=B_K(Z_i,r_i).
\]
Since \eqref{eq:uniform-curve-depth-profile} bounds every $d_i$ from
below by $c_0h$, the construction terminates after finitely many
steps. For successive centers,
\[
 d_K(Z_i,Z_{i+1})\le C_{\mathrm{met}}(t_{i+1}-t_i)
      \le\frac{r_i}{4},\qquad
 (1-\vartheta/4)d_i\le d_{i+1}\le(1+\vartheta/4)d_i.
\]
In particular, the balls overlap and adjacent radii are comparable.
Moreover,
\[
 (1-\vartheta)d_i
 \le\operatorname{dist}_{d_K}(B_i,\partial\Omega)
 \le d_i,
 \qquad 4C_{\mathrm{met}}^2r_i=d_i/4,
\]
which proves the Harnack chain condition. 
For every full step, that is, $t_{i+1}-t_i=bd_i$,
\[
 \int_{t_i}^{t_{i+1}}\frac{dt}{\delta(\gamma(t))}
 \ge\frac{b}{1+C_{\mathrm{met}} b}.
\]
There are at least $N-2$ full steps. Therefore
\[
 \begin{aligned}
 N-2
 &\le\frac{1+C_{\mathrm{met}} b}{b}
       \int_0^\ell\frac{dt}{\delta(\gamma(t))}\\
 &\le\frac{2(1+C_{\mathrm{met}} b)}{bc_0}
       \log\left(1+\frac{\ell}{2h}\right)\\
 &\le C\left(1+\log^+\frac{d_K(X,Y)}h\right).
 \end{aligned}
\]
If $X=Y$, take the
single ball $B_K(X,\vartheta\delta(X))$.

\emph{A bounded-chain connection.}
We now assume the corkscrew and Harnack-chain conditions. Fix
$0<\kappa\le K<\infty$. We claim that points $P,Q\in\Omega$
satisfying
\begin{equation}\label{eq:comparable-endpoints}
 \kappa r\le\delta(P),\delta(Q)\le Kr,
 \qquad d_K(P,Q)\le Kr
\end{equation}
can be joined by a horizontal curve of CC length at most $C_0r$
whose distance to $E$ is at least $c_0r$ throughout. Here
$c_0,C_0$ depend only on $\kappa,K,C_{\mathrm{hc}},n$.

If $P=Q$, take the constant curve. Otherwise use the chain in
Definition~\ref{def:CAD}. For a chain ball $B_j=B_K(p_j,r_j)$, the boundary-distance bounds
and the triangle inequality give, for every $Z\in B_j$,
\[
 C_{\mathrm{hc}}^{-1}r_j\le\delta(Z)\le(C_{\mathrm{hc}}+2)r_j.
\]
In particular, intersecting consecutive balls have comparable radii:
\[
 J^{-1}r_j\le r_{j+1}\le Jr_j,
 \qquad J=C_{\mathrm{hc}}(C_{\mathrm{hc}}+2).
\]
The chain joining the points in \eqref{eq:comparable-endpoints}
has at most
\[
 N_0=\left\lceil C_{\mathrm{hc}}(2+\log_2^+(K/\kappa))\right\rceil
\]
balls, and consequently
\[
 \frac{\kappa J^{-N_0}}{C_{\mathrm{hc}}+2}\,r
 \le r_j\le C_{\mathrm{hc}}KJ^{N_0}\,r.
\]
Choose $Z_j\in B_j\cap B_{j+1}$, put $Z_0=P$ and $Z_N=Q$,
and join $Z_{j-1}$ to $Z_j$ through $p_j$ inside $B_j$.
Lemma~\ref{geo:koranyi-paths} supplies these paths with combined length at most
$2\sqrt\pi\,r_j$. Concatenation therefore has length at most
\[
 2\sqrt\pi\sum_{j=1}^N r_j
 \le2\sqrt\pi\,C_{\mathrm{hc}}N_0KJ^{N_0}\,r,
\]
and all its points have distance at least
$\kappa J^{-N_0}r/[C_{\mathrm{hc}}(C_{\mathrm{hc}}+2)]$ from $E$. This proves the claim.

\emph{Construction of a uniform curve.}
Let $X\ne Y$, put $R=d_K(X,Y)$ and
$h=\min\{\delta(X),\delta(Y)\}$. If $R\le h/2$, Lemma~\ref{geo:koranyi-paths} joins $X$ to $Y$
by a horizontal curve of length at most $C_{\mathrm{met}}R$
contained in $\overline{B_K(X,R)}$.
It lies in $\Omega$ and has boundary distance at least $h/2$.
It therefore satisfies both uniform-curve estimates, with constants
depending only on $C_{\mathrm{met}}$.

Suppose now that $R>h/2$. Since $\delta$ is
1-Lipschitz for $d_K$,
\[
 \max\{\delta(X),\delta(Y)\}
 \le h+R\le K_0R,
 \qquad K_0=3.
\]
Set $r_*=R/8$. Since $R\le\diam(\Omega)$, this scale is admissible
for interior corkscrews also in the bounded case.

For each endpoint $Z\in\{X,Y\}$ we construct a curve $\Gamma_Z$
from $Z$ to a point $Z_*$. If $\delta(Z)\ge r_*$, set $Z_*=Z$
and take the constant curve. Otherwise write $h_Z=\delta(Z)$,
choose a nearest point $\xi_Z\in E$, and let $J_Z$ be the largest
integer $j\ge0$ for which $2^jh_Z<r_*$. Set
\[
 \rho_j=2^jh_Z\quad(0\le j\le J_Z),\qquad
 r_*/2\le\rho_{J_Z}<r_*.
\]
Use the corkscrew condition at $\xi_Z$ and radius $\rho_j$ to
choose $A_j\in\Omega$ with
\[
 d_K(A_j,\xi_Z)<\rho_j,\qquad
 c_{\mathrm{in}}\rho_j\le\delta(A_j)\le\rho_j.
\]
Every scale is strictly below $\diam(\Omega)$. We may assume
$0<c_{\mathrm{in}}\le1$. The pairs $(Z,A_0)$ and
$(A_j,A_{j+1})$ satisfy \eqref{eq:comparable-endpoints} with
$\kappa=c_{\mathrm{in}}$, $K=3$, and respectively
$r=h_Z$ and $r=\rho_j$. Indeed,
\[
 d_K(Z,A_0)\le2h_Z,\qquad
 d_K(A_j,A_{j+1})\le\rho_j+\rho_{j+1}=3\rho_j.
\]
The bounded-chain claim joins these pairs by curves of length at
most $C_Lh_Z$, respectively $C_L\rho_j$, and with boundary
distance at least $c_Lh_Z$, respectively $c_L\rho_j$.
Concatenate them and put $Z_*=A_{J_Z}$. The resulting curve satisfies
\[
 \ell(\Gamma_Z)
 \le C_L \bigg(h_Z+\sum_{j=0}^{J_Z-1}\rho_j \bigg)
 =C_L\rho_{J_Z}<C_Lr_*.
\]
Here an empty sum is zero. At a point $W$ on the initial connection,
$\ell(\Gamma_Z[Z,W])\le C_Lh_Z$; at a point on the connection
from $A_j$ to $A_{j+1}$,
\[
 \ell(\Gamma_Z[Z,W])
 \le C_L \bigg(h_Z+\sum_{i=0}^j\rho_i \bigg)
 =2C_L\rho_j.
\]
Thus every point of the ladder satisfies
\begin{equation}\label{eq:ladder-cigar}
 \delta(W)\ge\frac{c_L}{2C_L}
                    \ell(\Gamma_Z[Z,W]).
\end{equation}

In both the constant-curve and ladder cases,
\[
 \frac{c_{\mathrm{in}}}{16}R\le\delta(Z_*)\le K_0R,
 \qquad d_K(Z,Z_*)\le R/4.
\]
The last inequality follows in the nonconstant case from
$d_K(Z,Z_*)\le h_Z+\rho_{J_Z}<2r_*$. Consequently
$d_K(X_*,Y_*)\le3R/2$. Applying the bounded-chain claim once
more, with $\kappa=c_{\mathrm{in}}/16$ and $K=\max\{K_0,2\}$,
gives a central curve from $X_*$ to $Y_*$ of length at most $C_TR$
and boundary distance at least $c_TR$.

Concatenate $\Gamma_X$, the central curve, and the reversal of
$\Gamma_Y$, and parameterize the resulting curve $\Gamma$ by CC arclength.
Subarcs below are taken in this parametrization. Its length satisfies
\[
 \ell(\Gamma)\le(C_L/4+C_T)R
 \le C_{\mathrm{met}}(C_L/4+C_T)d_{CC}(X,Y).
\]
On either ladder, \eqref{eq:ladder-cigar} controls boundary
distance by the arclength from the corresponding endpoint, and hence
by the smaller of the two endpoint arclengths along $\Gamma$. On the
central curve, for every $W$,
\[
 \delta(W)\ge c_TR
 \ge\frac{2c_T}{C_L/4+C_T}
       \min\{\ell(\Gamma[X,W]),\ell(\Gamma[W,Y])\}.
\]
Finally, $d_{CC}(W,E)\ge\delta(W)$ converts
these estimates into the required CC cigar condition. The case
$X=Y$ is given by the constant curve. This proves the equivalence.
\end{proof}

\begin{lemma}\label{lem:localized-chains}
Suppose $\Omega$ satisfies the interior corkscrew and Harnack chain
conditions, and let $C_U$ be the
CC-uniform curve constant given by Proposition~\ref{prop:geometry-equivalence}.
If $\delta_\Omega(X),\delta_\Omega(Y)\ge h>0$, there is a CC-uniform
curve $\gamma$ from $X$ to $Y$ such that
\begin{equation}\label{eq:uniform-curve-depth}
 \ell_{CC}(\gamma)\le C_UC_{\mathrm{met}}d_K(X,Y),\qquad
 \inf_{Z\in\gamma}\delta_\Omega(Z)
 \ge\frac{h}{2C_{\mathrm{met}}^2C_U},
 \qquad C_{\mathrm{met}}=\sqrt\pi.
\end{equation}
More precisely, fix $M\ge1$, $0<\eta\le1$, and $\tau\ge2$.
If $q\in\partial\Omega$ and
\[
 X,Y\in\Omega\cap B_K(q,Mr),\qquad
 \delta_\Omega(X),\delta_\Omega(Y)\ge\eta r,
\]
then there are CC balls $B_j^{CC}=B_{CC}(Z_j,\rho)$,
$1\le j\le N$, joining $X$ to $Y$, with
\begin{equation}\label{eq:localized-chain-properties}
 \begin{gathered}
 X\in B_1^{CC},\quad Y\in B_N^{CC},\quad
 N\le C_{M,\eta,\tau},\quad \rho=c_{\eta,\tau}r, \quad 
 |B_j^{CC}\cap B_{j+1}^{CC}|\ge c\rho^{\Q}
\\
 V:=\bigcup_{j=1}^N\tau B_j^{CC}\Subset\Omega\cap B_K(q,C_Mr),
 \qquad c_\eta r\le\delta_\Omega\le C_Mr\quad\hbox{on }V.
 \end{gathered}
\end{equation}
The overlap constant $c>0$ depends only on the ambient group. The constant $C_M$ can be chosen
independently of $\eta$ and $\tau$.
\end{lemma}

\begin{proof}
Choose the curve supplied by Proposition~\ref{prop:geometry-equivalence}
and parameterize it by CC arclength on $[0,\ell]$.
Put $a(t)=\min\{t,\ell-t\}$. Endpoint depth, the metric comparison
\eqref{geo:metric-comparison}, and the cigar condition give
\[
 \delta_\Omega(\gamma(t))\ge h-C_{\mathrm{met}}a(t),\qquad
 \delta_\Omega(\gamma(t))\ge
       (C_{\mathrm{met}}C_U)^{-1}a(t).
\]
Use the first estimate when $a(t)\le h/(2C_{\mathrm{met}})$
and the second otherwise. This proves the depth bound in
\eqref{eq:uniform-curve-depth}; its length bound follows from
$d_{CC}\le C_{\mathrm{met}}d_K$.
For $X=Y$ the singleton curve has the same properties.

Under the additional assumptions, $d_K(X,Y)\le2Mr$, so
$\ell\le2C_UC_{\mathrm{met}}Mr$ and
$\gamma\subset B_K(q,C_Mr)$, with $C_M$ independent of $\eta$.
Set $h_0=\eta r/(2C_{\mathrm{met}}^2C_U)$ and
$\rho=h_0/(4\tau)$. Sample the curve at successive CC arclength
intervals equal to $\rho/2$, except possibly the last interval,
and include both endpoints.
Then
\[
 N\le2+2\ell/\rho\le C_{M,\eta,\tau},\qquad
 d_{CC}(Z_j,Z_{j+1})\le\rho/2,
\]
and $B_{CC}(Z_j,\rho/2)$ lies in both adjacent balls.
CC volume growth gives the overlap bound in
\eqref{eq:localized-chain-properties}. For
$W\in\tau B_j^{CC}$, the inequality $d_K\le d_{CC}$ gives
\[
 \delta_\Omega(W)\ge h_0-\tau\rho\ge3h_0/4,
 \qquad d_K(W,q)\le C_Mr+\tau\rho\le(C_M+1)r.
\]
The same positive lower bound holds on each
$\overline{\tau B_j^{CC}}$. These finitely many closed balls are
compact, so $V\Subset\Omega$.
Since $q\in\partial\Omega$, the last distance bound also gives
$\delta_\Omega(W)\le(C_M+1)r$. Enlarging $C_M$ proves the claim.
\end{proof}

The inner CC length distance is
\[
 d_{\Omega,CC}(X,Y)
 :=\inf\{\ell_{CC}(\gamma):\gamma\subset\Omega
             \text{ joins }X\text{ to }Y\}.
\]
Proposition~\ref{prop:geometry-equivalence} gives
\begin{equation}\label{eq:inner-cc-comparison}
 d_{CC}(X,Y)\le d_{\Omega,CC}(X,Y)\le C_Ud_{CC}(X,Y).
\end{equation}
Thus the identity map extends to a bi-Lipschitz identification of
the completion of $(\Omega,d_{\Omega,CC})$ with the ordinary closure
of $\Omega$. In particular, its completion boundary is
$\partial\Omega$.

We will also use the Kor\'anyi-ball form of the horizontal Poincar\'e
inequality. If $B=B_K(x,r)$ and $f$ is horizontal Sobolev on
$B_K(x,C_{\mathrm{PI}}r)$, then
\begin{equation}\label{eq:koranyi-poincare}
 \int_B|f-f_B|^2\,dX
 \le Cr^2\int_{B_K(x,C_{\mathrm{PI}}r)}|\nabla_Hf|^2\,dX,
 \qquad f_B=\frac1{|B|}\int_Bf\,dX.
\end{equation}
Indeed, put $B^{CC}=B_{CC}(x,C_{\mathrm{met}}r)$. The mean minimizes
the squared error on $B$, and \cite{Jer86} gives
\[
 \int_B|f-f_B|^2
 \le\int_{B^{CC}}|f-f_{B^{CC}}|^2
 \le Cr^2\int_{B_{CC}(x,c_{\mathrm{PI}}C_{\mathrm{met}}r)}
                       |\nabla_Hf|^2
 \le Cr^2\int_{B_K(x,C_{\mathrm{PI}}r)}|\nabla_Hf|^2.
\]
Here $C_{\mathrm{PI}}=c_{\mathrm{PI}}C_{\mathrm{met}}$, and both
ball inclusions follow from \eqref{geo:metric-comparison}.

For $\Delta(q,r)=\partial\Omega\cap B(q,r)$ with
$0<r<\diam(\partial\Omega)$, choose an interior corkscrew
$P_\Delta$. In particular,
$d_K(P_\Delta,q)\le r$ and $\delta_\Omega(P_\Delta)\ge c_{\mathrm{in}}r$.
The estimates for this pole transfer to any $P$ satisfying
$d_K(P,q)\le Cr$ and $\delta_\Omega(P)\ge cr$: use the localized
CC chains of Lemma~\ref{lem:localized-chains} and the interior
Harnack inequality proved in Proposition~\ref{prop:boundary-package}.

\begin{definition}\label{def:Ainfty}
We say that $\omega_L \in A_\infty(\sigma)$ if there exist
$C \ge1$ and $\theta\in(0,1)$ such that for every surface ball $\Delta = \Delta(x, r)$ with $x \in \pom$ and $0 < r< \diam(\pom)$,
and every Borel set $E\subset\Delta$,
\begin{equation}\label{eq:ainfty-definition}
 \frac{\omega_{L_A}^{P_\Delta}(E)}
      {\omega_{L_A}^{P_\Delta}(\Delta)}
 \le C
 \left(\frac{\sigma(E)}{\sigma(\Delta)}\right)^\theta.
\end{equation}
\end{definition}

The horizontal Sobolev space is defined using weak derivatives $X_j$.
Weak $L_A$-harmonicity means
\[
 \int_\Omega\langle A\nabla_Hu,\nabla_H\varphi\rangle\,dX=0,
 \qquad \varphi\in C_c^\infty(\Omega).
\]
We write $W^{1,2}_{H,0}(\Omega)$ for the closure of
$C_c^\infty(\Omega)$ in $W_H^{1,2}(\Omega)$. If $U$ is open and
$u$ is defined on $U\cap\Omega$, weak zero Dirichlet data on
$U\cap\partial\Omega$ means
\[
 \chi u\in W^{1,2}_{H,0}(\Omega)
 \qquad\text{for every }\chi\in C_c^\infty(U),
\]
where $\chi u$ is extended by zero outside $U$ within $\Omega$.
This is the local Dirichlet condition used in
\cite[Definitions~1.2 and~2.5]{LSC14}. The completion boundary
for $d_{\Omega,CC}$ agrees with $\partial\Omega$ by
\eqref{eq:inner-cc-comparison}.

The quantity $|\nabla_HA|^2$ is the sum of squares of the horizontal
derivatives of all matrix entries. The formal adjoint is
$L_A^*=L_{A^{\mathsf T}}$. We use the Green-kernel convention
\begin{equation}\label{eq:green-convention}
 L_{A,X}G_A(X,Y)=\delta_Y,\qquad
 L_{A^{\mathsf T},Y}G_A(X,Y)=\delta_X,\qquad
 G_A(X,Y)=G_{A^{\mathsf T}}(Y,X).
\end{equation}
In particular, $G_A(P,\cdot)$ is $L_{A^{\mathsf T}}$-harmonic away from
$P$. Green functions are the minimal positive Dirichlet kernels. In an
unbounded domain, elliptic measure is defined by the corresponding minimal
Dirichlet extension of compactly supported boundary data.
For a constant symmetric matrix $S$, put $\Delta_S=\divH(S\nabla_H)$.

\subsection{Intrinsic Lipschitz graphs}\label{fw:sec:geometry}

For a closed set $E$, write $\delta_E=d_K(\cdot,E)$ and
$\sigma_E=\mathcal H^s_{d_K}\lfloor E$, in accordance with the
global convention $d=d_K$.
Take the standard symplectic ordering
$z=(x_1,y_1,\ldots,x_n,y_n)$, so that $[X_{2j-1},X_{2j}]=T$.
This fixes the matrix $J$ in the group-law convention above and
requires no general linear change of horizontal coordinates.
To specify the graph convention, put $x=x_1$, $y=y_1$,
$v=(x_2,y_2,\ldots,x_n,y_n)$ and $\vartheta=t+xy/2$.
This is a change of coordinates for the same Kor\'anyi metric; its
gauge in these coordinates is
\[
 N(x,y,v,\vartheta)
 =\bigl(|(x,y,v)|^4+16(\vartheta-xy/2)^2\bigr)^{1/4}.
\]
In these coordinates,
\begin{align}
 (x,y,v,\vartheta)(x',y',v',\vartheta')
 &=\bigl(x+x',y+y',v+v',
 \vartheta+\vartheta'+xy'+\tfrac12\omega(v,v')\bigr),\label{fw:eq:adaptedlaw}\\
 X_1&=\partial_x,\qquad X_2=\partial_y+x\partial_\vartheta.\label{fw:eq:adaptedfields}
\end{align}
Let $W=\{x=0\}$ and write $p=\pi_W(p)\exp(x(p)X_1)$.

\begin{definition}\label{fw:def:ilg}
For $L>0$, a global intrinsic $L$-Lipschitz graph in this direction is
\[
 \Gamma=\{w\exp(\varphi(w)X_1):w\in W\}
\]
with the cone condition
\begin{equation}\label{fw:eq:cone}
 |x(q^{-1}p)|\leq L\|\pi_W(q^{-1}p)\|_K\qquad(p,q\in\Gamma).
\end{equation}
The class $\iLG(L)$ also includes left translates and images under unitary
rotations of the horizontal variables of these graphs.
\end{definition}

Here $\omega(v,v')$ is the standard symplectic form on the remaining horizontal pairs.
This is the quantitative intrinsic graph condition in
\cite[Definition~3.1 and Proposition~3.6]{FSS06}. We use graphs
over the entire vertical subgroup; the extension theorem for graph
subsets is recalled in Subsection~\ref{geo:sec:prelim}.
Reference~\cite[Section~2.1 and Definition~2.3]{FOR} uses the same
Kor\'anyi gauge and the closed-cone exclusion
$\|\pi_W(q^{-1}p)\|_K>L^{-1}|x(q^{-1}p)|$ for distinct graph points.
This exclusion implies \eqref{fw:eq:cone}; conversely,
\eqref{fw:eq:cone} implies that exclusion with any $L'>L$, for example
$L'=2L+1$. The graph classes therefore agree quantitatively.
Since \cite{FOR} uses closed balls, we apply its big-pieces
conclusion at radius $r/2$ to obtain a patch in our open ball of
radius $r$.

\begin{definition}\label{def:UR}
Let $\mathcal A$ be a class of ADR sets with a common ADR bound.
An ADR set $E$ belongs to $\BP(\mathcal A;\theta)$ if, for every
$q\in E$ and $0<r<\diam E$, some $A \in\mathcal A$ satisfies
\begin{equation}\label{fw:eq:bp}
 \cH^s(E\cap A \cap B(q,r))\geq\theta r^s.
\end{equation}
$E\in\BP^2(\iLG)$ means that there are
$C_0, C_1,L<\infty$ and $\theta_1,\theta_2>0$ such that $E$ is
$C_0$-ADR and
\[
 E\in\BP(\mathcal A_1;\theta_2),\qquad
 \mathcal{A}_1=\{A: A\text{ is } C_1\text{-ADR and }
 A \in\BP(\iLG(L);\theta_1)\}.
\]
We say that $E$ is \emph{uniformly rectifiable} if $E \in \BP^2(\iLG)$.
\end{definition}

For a vertical affine plane $P=\{(z,t):\nu\cdot z=c\}$, $|\nu|=1$,
\begin{equation}\label{fw:eq:planedistance}
 d_K((z,t),P)=d_{CC}((z,t),P)=|\nu\cdot z-c|.
\end{equation}
Indeed, the Kor\'anyi gauge dominates the Euclidean norm of the
horizontal displacement, so the first distance is at least the
right-hand side. For $p=(z,t)$, the horizontal segment ending at
$p\exp(- (\nu\cdot z-c)\nu)\in P$ has CC length
$|\nu\cdot z-c|$. Since $d_K\le d_{CC}$, both equalities follow.
Define
\begin{equation}\label{fw:eq:beta}
 \beta_E(q,r)^2=\inf_P r^{-s-2}
 \int_{E\cap B(q,r)}d(p,P)^2 \, d\sigma_E(p),
\end{equation}
where $P$ ranges over all vertical affine planes.

\begin{lemma}\label{fw:lem:inputs}
For $\Gamma\in\iLG(L)$ the following constants depend only on $n,L$.
The graph is $s$-ADR. In coordinates adapted to its graph direction,
the graph map $\Phi(w)=w\exp(\varphi(w)X_1)$ satisfies
\begin{equation}\label{fw:eq:projectionmeasure}
 C^{-1}|A|_W\leq\sigma_\Gamma(\Phi(A))\leq C|A|_W
 \quad\text{for every Borel }A\subset W,
\end{equation}
where $dw$ is Haar measure on $W$, of homogeneous dimension $s$.
If $n\geq2$, then
\begin{equation}\label{fw:eq:sgl}
 \int_{\Gamma\cap B(q,R)}\int_0^R\beta_\Gamma(p,r)^2
 \frac{d r}{r} \, d\sigma_\Gamma(p)\leq C R^s
 \qquad(q\in\Gamma,\ R>0).
\end{equation}
\end{lemma}

\begin{proof}
The projection estimate and strong geometric lemma are given in
\cite[Lemma~3.2(3) and Theorem~1.2]{CLY22}; graph ADR is also
recalled there. To use these results, we compare the CC metric and
cone condition of that paper with our conventions; see also
\cite[Remark~2.5]{FOR}.

For the cone condition, observe that the closed homogeneous cone
$\{|x(p)|\leq L\|\pi_W(p)\|_K\}$ intersects the $d_{CC}$ unit sphere
in a compact set disjoint from the two pure $X_1$ directions. On this
compact set $|x(p)|<N(p)\le d_{CC}(0,p)=1$: equality
$|x(p)|=N(p)$ would force all other horizontal coordinates and the
central coordinate to vanish. Thus
$|x(p)|\leq\lambda_L d_{CC}(0,p)$ there for some $\lambda_L<1$ depending
on $L$. This is the graph cone condition used in \cite{CLY22}; see also
\cite[Remark~2.5]{FOR}.
Conversely, suppose that a graph displacement
$g=w\exp(xX_1)$, with $w=\pi_W(g)$, satisfies
$|x|\le\lambda_0d_{CC}(0,g)$ for some $0<\lambda_0<1$.
The triangle inequality and the horizontal segment in direction $X_1$
give
\[
 |x|\le\lambda_0\bigl(d_{CC}(0,w)+|x|\bigr),\qquad
 |x|\le\frac{\lambda_0C_{\mathrm{met}}}{1-\lambda_0}\|w\|_K.
\]
Thus the CC cone condition also implies \eqref{fw:eq:cone}, with
the displayed quantitative change of graph constant.

Put $\sigma_{\Gamma,CC}=\mathcal H^s_{d_{CC}}\lfloor\Gamma$.
The measure conversion \eqref{geo:hausdorff-translations} gives
\[
 \sigma_\Gamma\le\sigma_{\Gamma,CC}
                 \le C_{\mathrm{met}}^s\sigma_\Gamma.
\]
This transfers the projection estimate. To obtain ADR in the
Kor\'anyi metric, use \eqref{geo:metric-translations}: for every
$p\in\Gamma$ and $r>0$, we have
\[
 \begin{aligned}
 \sigma_\Gamma(\Gamma\cap B_K(p,r))
 &\ge C_{\mathrm{met}}^{-s}
      \sigma_{\Gamma,CC}(\Gamma\cap B_{CC}(p,r))\gtrsim r^s,\\
 \sigma_\Gamma(\Gamma\cap B_K(p,r))
 &\le\sigma_{\Gamma,CC}(\Gamma\cap B_{CC}(p,C_{\mathrm{met}}r))
       \lesssim r^s.
 \end{aligned}
\]
These estimates hold at all radii because the graphs are global.

Let $\beta_{\Gamma,CC}(p,r)$ be defined by \eqref{fw:eq:beta} with
$d_{CC}$, $B_{CC}$, and $\sigma_{\Gamma,CC}$ in place of
$d_K$, $B_K$, and $\sigma_\Gamma$. For every vertical plane $P$,
\eqref{geo:metric-translations} and \eqref{geo:hausdorff-translations}
give
\[
 \int_{\Gamma\cap B_K(p,r)}d_K(w,P)^2\,d\sigma_\Gamma(w)
 \le\int_{\Gamma\cap B_{CC}(p,C_{\mathrm{met}}r)}
                   d_{CC}(w,P)^2\,d\sigma_{\Gamma,CC}(w).
\]
Taking the infimum over $P$ and dividing by $r^{s+2}$, we obtain
\begin{equation}\label{geo:beta-metric-conversion}
 \beta_\Gamma(p,r)^2
 \le C_{\mathrm{met}}^{s+2}
       \beta_{\Gamma,CC}(p,C_{\mathrm{met}}r)^2.
\end{equation}
Consequently, with $t=C_{\mathrm{met}}r$,
\[
 \begin{aligned}
 &\int_{\Gamma\cap B_K(q,R)}\int_0^R\beta_\Gamma(p,r)^2
                   \frac{dr}{r}\,d\sigma_\Gamma(p)\\
 &\quad\le C_{\mathrm{met}}^{s+2}
  \int_{\Gamma\cap B_{CC}(q,C_{\mathrm{met}}R)}
  \int_0^{C_{\mathrm{met}}R}\beta_{\Gamma,CC}(p,t)^2
              \frac{dt}{t}\,d\sigma_{\Gamma,CC}(p)
 \lesssim R^s.
 \end{aligned}
\]
The last estimate is \cite[Theorem~1.2]{CLY22} at outer radius
$C_{\mathrm{met}}R$. This proves \eqref{fw:eq:sgl} in the Kor\'anyi
normalization.
\end{proof}

\subsection{Dyadic cubes}
We apply the dyadic construction for spaces of homogeneous type
\cite{Christ90,HK12} to $(E,d_K,\sigma_E)$.
For an $A$-ADR set $E$, it supplies a nested system
$\cD(E)$, with a fixed scale ratio $0<\rho<1$, centers $x_Q\in E$,
and side lengths $\ell(Q)\in\{\rho^k\}$, such that
\begin{align}
& E\cap B(x_Q,c\ell(Q)) \subset Q\subset E\cap B(x_Q,C\ell(Q)), \quad 
\sigma_E(Q) \asymp\ell(Q)^s,\label{fw:eq:dyadic}
\\
& \sigma_E\bigl(\{x\in Q:d(x,E\setminus Q)<t\ell(Q)\}\bigr)
\leq C t^\eta\sigma_E(Q), \quad 0 < t < 1.\label{fw:eq:thin}
\end{align}
Cubes can be chosen as a measurable partition at each generation by
assigning the null boundaries, consistently with nesting, to cubes
whose closures contain them. The open interiors retain their original
membership. Estimate~\eqref{fw:eq:thin} is preserved: on each original
open cube the distance to its new complement can only increase, and
the newly assigned boundary points have zero surface measure.
For bounded $E$, choose a top scale $\ell_{\rm top}\in\{\rho^k\}$ with
$\rho\diam E<\ell_{\rm top}\le\diam E$, and cap the system by the
single top cube $E$ at this scale. Below it use the original finer
generations. Increasing the fixed outer-ball constant if necessary
gives \eqref{fw:eq:dyadic} at the top; its thin-boundary estimate is
automatic since $E\setminus E=\varnothing$.
Every child $Q'$ of $Q$ satisfies
\begin{equation}\label{eq:child-mass}
 \sigma_E(Q')\ge\kappa\sigma_E(Q)
\end{equation}
for a fixed $\kappa>0$, by ADR and the fixed scale ratio.
The exact partition convention allows us to assign a cube to every
boundary point before proving absolute continuity of elliptic measure.
Under the $A_\infty$ assumption, the surface-null cube boundaries are
also elliptic-measure null.
Here and below $\asymp$ means two inequalities with uniform positive
constants.

We record the density stopping estimate used in
Sections~\ref{blk:section};
compare \cite[Section~3.2]{CHMT}.

\begin{lemma}\label{pre:lem:density-stops}
Let $\mu,\sigma$ be finite positive measures on a measurable set $R$,
with $0<\mu(R)=\sigma(R)$, and suppose that
\[
 \frac{\mu(H)}{\sigma(R)}
 \le C_A\left(\frac{\sigma(H)}{\sigma(R)}\right)^\theta
 \quad(H\subset R\text{ measurable}),
 \qquad C_A\ge1,\quad\theta>0.
\]
Let $0<a<1$ and let $\mathcal F_-$ be a countable pairwise disjoint
family of measurable subsets of $R$ satisfying $\mu(P)\le a\sigma(P)$.
With $U_-=\bigcup_{P\in\mathcal F_-}P$ and
$c_a=((1-a)/C_A)^{1/\theta}$, one has
\begin{equation}\label{pre:eq:density-remainder}
 \sigma(R\setminus U_-)\ge c_a\sigma(R),\qquad
 \sum_{P\in\mathcal F_-}\sigma(P)\le(1-c_a)\sigma(R).
\end{equation}
If $b>1$ and $\mathcal F_+$ is another countable pairwise disjoint
family satisfying $\mu(P)>b\sigma(P)$, put
$U_+=\bigcup_{P\in\mathcal F_+}P$. Then
\begin{equation}\label{pre:eq:two-density-remainder}
 \sigma(U_+)\le b^{-1}\sigma(R),\qquad
 \sigma(R\setminus(U_-\cup U_+))\ge(c_a-b^{-1})\sigma(R).
\end{equation}
\end{lemma}
\begin{proof}
Disjointness and normalization give
\[
 \mu(U_-)\le a\sigma(U_-)\le a\sigma(R),\qquad
 \mu(R\setminus U_-)\ge(1-a)\sigma(R).
\]
Apply the assumed power bound to $R\setminus U_-$ to obtain
\eqref{pre:eq:density-remainder}. Likewise,
$b\sigma(U_+)\le\mu(U_+)\le\mu(R)=\sigma(R)$.
Subtracting this upper bound from the first remainder proves
\eqref{pre:eq:two-density-remainder}.
\end{proof}

We next record the Whitney construction and the bounds for its
partition of unity. These are the homogeneous-group counterparts
of the constructions in \cite{HMM16} and
\cite[Sections~2--3]{HMM24}.

\begin{lemma}\label{fw:lem:whitney}
Fix a sufficiently small $\tau>0$. For $V=\Hn\setminus E$ there are
centers $p_I\in V$, numbers $d_I=\delta_E(p_I)$, balls
$I=B(p_I,\tau d_I)$, and a smooth partition of unity
$\{\eta_I\}_{I\in\W}$ on $V$, with the following properties.
The core balls $B(p_I,c\tau d_I)$ are pairwise disjoint,
$\supp\eta_I\subset I^*=B(p_I,C_0\tau d_I)$, and
\begin{equation}\label{fw:eq:whitneyderiv}
 \sum_I\eta_I=1,\quad 0\leq\eta_I\leq1,\quad
 |\nH\eta_I|\leq C_\tau d_I^{-1},\quad
 |X_kX_j\eta_I|\leq C_\tau d_I^{-2}.
\end{equation}
The family $I^*$ has bounded overlap, and intersecting supports have
comparable $d_I$. The family $B(p_I,a d_I)$ has bounded overlap for any
fixed $a<1$, with a bound depending on $a,\tau$.
\end{lemma}

\begin{proof}
Take a maximal disjoint family of balls of radius a small fixed multiple
of $\tau\delta_E$ by the Vitali selection procedure, and enlarge them by
a fixed factor to cover $V$. Since $\delta_E$ is 1-Lipschitz, intersecting
fixed enlargements of radius less than $\delta_E/2$ have comparable
scales. Haar-volume comparison and the disjoint core balls bound the
overlap. A fixed smooth bump, left translated and dilated at each
center, equals one on a covering ball and is supported on $I^*$.
Dividing these bumps by their sum produces $\eta_I$. Horizontal
derivatives scale as $d_I^{-1}$ and ordered second derivatives as
$d_I^{-2}$, which proves \eqref{fw:eq:whitneyderiv}.
If $p\in B(p_I,a d_I)$, then
$(1-a)d_I\leq\delta_E(p)\leq(1+a)d_I$; the same volume-packing
argument proves the last assertion.
\end{proof}

We call two Whitney indices neighbors when their supports intersect;
including a fixed enlargement of the supports gives the same estimates.
Every index has at most $C_\tau$ neighbors. Assign to every sufficiently
small Whitney index a cube $Q_I\in\cD(E)$ such that
\begin{equation}\label{fw:eq:association}
 \ell(Q_I)\asymp d_I,\qquad \dist(p_I,Q_I)\leq C d_I.
\end{equation}
This is done by choosing a nearest boundary point and the cube containing
it at the indicated generation. At each generation, only a bounded
number of Whitney indices can have the same associated cube, by
disjointness of the core balls. Neighboring indices satisfy
\begin{equation}\label{fw:eq:neighborcubes}
 \ell(Q_I)\asymp\ell(Q_J),\qquad
 \dist(Q_I,Q_J)\leq C\ell(Q_I).
\end{equation}

Finally ADR implies the tubular estimate
\begin{equation}\label{fw:eq:tubular}
 |\{p\in B(q,CR):\delta_E(p)<t\}|
 \leq C' tR^s\qquad(q\in E,\ 0<t\leq R).
\end{equation}
For $t<\diam E$, choose a maximal $t$-separated collection on
$E\cap B(q,(C+2)R)$. The lower ADR estimate and disjoint balls on $E$
give at most $C(R/t)^s$ centers. Ambient balls of radius $3t$ cover the
tube and have volume $C t^{\Q}$. If $E$ is bounded and $t\geq\diam E$,
one ambient ball of radius $C t$ suffices, and $t^{\Q}\leq tR^s$.
For radii exceeding $\diam E$, the upper bound for surface measure
follows from $\sigma_E(E)\leq C(\diam E)^s$.

\subsection{Boundary comparison}

We prove the boundary estimates needed in Sections~\ref{sec:AiCAD}
and~\ref{sec:AiCME} under uniformity, ADR and real bounded
horizontal ellipticity. They apply without symmetry or the DKP
condition. Write $\Delta(x,r)=\partial\Omega\cap B(x,r)$ and
retain the convention \eqref{eq:green-convention}, so that
$G_A(P,\cdot)$ is adjoint-harmonic away from $P$.

\begin{proposition}\label{prop:boundary-package}
Suppose that $\Omega\subsetneq\Hn$ is uniform, that $\partial\Omega$ is
$(\Q-1)$-ADR, and that $A$ is real and measurable with
$\langle A\xi,\xi\rangle\geq\lambda|\xi|^2$ and $\|A\|\leq\Lambda$.
Let $G=G_{A,\Omega}$ and $\omega^P=\omega_{A,\Omega}^P$ be the minimal
Green function and elliptic measure, respectively.  There are structural
constants $c\in(0,1)$ and $M,C>1$ with the following properties
for every $x\in\partial\Omega$.

There are structural constants $M_B>2$ and $C_B\ge1$ such that the
following holds for either $L_A$ or $L_{A^{\mathsf T}}$. If $u,v$ are
nonnegative solutions in $\Omega\cap B(x,M_Br)$, have weak zero
Dirichlet data on $\partial\Omega\cap B(x,M_Br)$, and
$M_Br<c\diam(\partial\Omega)$, then
\begin{equation}\label{eq:bp-bhp}
 u(X)v(Y)\le C_Bu(Y)v(X)
 \qquad(X,Y\in\Omega\cap B(x,r)).
\end{equation}
Moreover,
\begin{equation}\label{eq:bp-cfms}
 \omega^P(\Delta(x,r))\asymp r^{\Q-2}G(P,A_{x,r})
 \quad\text{if}\quad
 0<r<c\diam(\partial\Omega),\qquad d_K(P,x)>Mr,
\end{equation}
where $A_{x,r}$ is any quantitative interior corkscrew at scale $r$.
Consequently,
\begin{equation}\label{eq:bp-dyadic-cfms}
 \omega^P(Q)\asymp\ell(Q)^{\Q-2}G(P,A_Q)
 \quad\text{if}\quad
 \ell(Q)<c\diam(\partial\Omega),\qquad d_K(P,x_Q)>M\ell(Q).
\end{equation}

Assume also the quantitative local-corkscrew $A_\infty$ condition with
constants $C_\infty,\theta>0$.  For each root cube $R$ at these boundary
scales, choose a same-scale pole $P_R$ with
$d_K(P_R,x_R)\lesssim\ell(R)$ and
$\delta_\Omega(P_R)\asymp\ell(R)$.  It can be chosen so that
$\omega^{P_R}(R)\geq c$ and
\begin{equation}\label{eq:bp-root-normalization}
 \nu_R=\frac{\sigma(R)}{\omega^{P_R}(R)}\,\omega^{P_R},\qquad
 \nu_R(R)=\sigma(R),\qquad
 \frac{\nu_R(F)}{\sigma(R)}
 \leq C\left(\frac{\sigma(F)}{\sigma(R)}\right)^\theta
 \quad(F\subset R\text{ Borel}).
\end{equation}
\end{proposition}

\begin{proof}
\emph{The nonsymmetric form and its scale constants.}
Extend $A$ measurably by $\lambda I$ off $\Omega$, retaining the same
ellipticity and boundedness, and use the same letter for this extension.
On Haar measure $m$ set
\[
 \widehat{\mathcal E}(f,g)=\int\nabla_H f\cdot\nabla_H g\,dm,
 \qquad
 \mathcal E_A(f,g)=\int A\nabla_H f\cdot\nabla_H g\,dm,
 \qquad \mathcal F=W_H^{1,2}(\Hn).
\]
The reference form is strongly local, regular and symmetric; its intrinsic
metric is $d_{CC}$, which is complete and has volume growth $r^{\Q}$
\cite{FS}. The horizontal Poincar\'e inequality is \cite{Jer86}.
The form $\mathcal E_A$
is closed, local and regular.  Its sector bound follows from
\[
 |\mathcal E_A(f,g)|
 \leq\Lambda\widehat{\mathcal E}(f,f)^{1/2}
                    \widehat{\mathcal E}(g,g)^{1/2}.
\]
The chain rule for truncations gives the Markov property for the form and
its adjoint; hence they are Dirichlet forms.  Their symmetric energy
density is $\langle S\nabla_H f,\nabla_H f\rangle$, where
$S=(A+A^{\mathsf T})/2$, and there is no killing part.  In particular,
\begin{equation}\label{eq:bp-intrinsic}
 \lambda|\nabla_Hf|^2\leq
 \langle S\nabla_Hf,\nabla_Hf\rangle
 \leq\Lambda|\nabla_Hf|^2.
\end{equation}

To apply the nonsymmetric theory of \cite{LSC14}, put
$K=(A-A^{\mathsf T})/2$ and $k=\|K\|_\infty$. The product and
chain rules, together with $K\xi\cdot\xi=0$, give
\begin{align*}
 |\mathcal E_K(f,fg^2)|
 &\leq 2k\left(\int f^2|\nabla_Hg|^2\right)^{1/2}
             \left(\int g^2|\nabla_Hf|^2\right)^{1/2},\\
 |\mathcal E_K(f,f^{-1}g^2)|
 &\leq 2k\left(\int|\nabla_Hg|^2\right)^{1/2}
             \left(\int g^2|\nabla_H\log f|^2\right)^{1/2}.
\end{align*}
Here $g$ is compactly supported and $f>0$ in the second inequality, with
the local boundedness conditions in \cite[Assumptions~1--2]{LSC14}; the
identities extend from admissible bounded functions by truncation.
Thus those assumptions hold with $C_4=C_6=k^2$ and
$C_2=C_3=C_5=C_7=0$.  The quantity controlling growth with scale in that
reference is therefore
$C_8=C_2+\sqrt{C_3}+C_5+C_7=0$.  The same verification applies to
$A^{\mathsf T}$. Consequently, Theorem~2.8 and Corollary~2.9 of
\cite{LSC14} give interior Harnack and H\"older estimates with
scale-independent constants. These estimates are stated on CC balls.
To iterate them along a chain, apply Lemma~\ref{lem:localized-chains}
with $\tau$ at least the Harnack enlargement factor. The CC balls and
their enlargements then remain in $\Omega$ and in the Kor\'anyi region
of \eqref{eq:localized-chain-properties}. This gives the required
comparisons for both $L_A$ and $L_{A^{\mathsf T}}$.
Testing the weak equation with $\chi^2u$ gives
\begin{align*}
 \lambda\int\chi^2|\nabla_Hu|^2
 &\le 2\Lambda\int |u|\chi|\nabla_Hu|\,|\nabla_H\chi|\\
 &\le\frac\lambda2\int\chi^2|\nabla_Hu|^2
       +\frac{2\Lambda^2}{\lambda}
                       \int u^2|\nabla_H\chi|^2.
\end{align*}
Absorbing the first term on the right gives the Caccioppoli estimate
\begin{equation}\label{eq:bp-caccioppoli}
 \int\chi^2|\nabla_Hu|^2
 \le\frac{4\Lambda^2}{\lambda^2}
                       \int u^2|\nabla_H\chi|^2.
\end{equation}

Apply \cite[Theorem~3.9]{LSC14} on an exhaustion of $\Hn$ by CC
balls. The resulting ambient heat kernel estimates, expressed in
the Kor\'anyi metric by \eqref{geo:metric-comparison}, are
\[
 c\,t^{-\Q/2}\exp\!\left(-C t^{-1} d_K(X,Y)^2 \right)
 \le p_A(t,X,Y)
 \le C\,t^{-\Q/2}\exp\!\left(-c t^{-1} d_K(X,Y)^2 \right).
\]
Their constants are independent of the exhaustion radius because $C_8=0$.
For $d=d_K(X,Y)>0$, the substitution $t=d^2s$ yields
\[
 \int_0^\infty t^{-\Q/2}e^{-c d^2/t}\,dt
 =d^{2-\Q}\int_0^\infty s^{-\Q/2}e^{-c/s}\,ds
 \asymp d^{2-\Q},
\]
where finiteness uses $\Q>2$. Hence the ambient Green kernel $\Gamma_A$
satisfies
\begin{equation}\label{eq:bp-ambient-green}
 \Gamma_A(X,Y)\asymp d_K(X,Y)^{2-\Q},\qquad
 0\leq G_{A,U}(X,Y)\leq\Gamma_A(X,Y)
\end{equation}
for every open $U$.  Ball Green lower bounds follow from the same heat
kernel estimates.  Their propagation along interior Harnack chains is
also recorded in \cite[Lemma~3.12]{LSC14}.  In particular, for fixed
$a,b>0$, if $X,Y\in\Omega\cap B(x,br)$ have
$\delta_\Omega(X),\delta_\Omega(Y)\geq ar$, then
$G_{A,\Omega}(X,Y)\geq c_{a,b}r^{2-\Q}$.
To apply the cited local statement, take an inner ball of a sufficiently
large fixed multiple of $r$ containing the CC curve furnished by
Lemma~\ref{lem:localized-chains}, and then use domain monotonicity.
The radius of this inner ball is controlled by
\eqref{eq:inner-cc-comparison} and \eqref{eq:uniform-curve-depth}.
For nearby points, the same conclusion follows directly from the
interior-ball Green lower bound.

\emph{Borel harmonic extensions.}
Minimal extensions of bounded Borel boundary data are weakly harmonic.
Start with continuous compactly supported data, whose extensions are
weakly harmonic. This property is preserved under uniformly bounded
monotone limits: monotone convergence identifies the pointwise limit,
while interior Caccioppoli estimates give weak horizontal Sobolev
compactness and permit passage to the weak equation. The bounded
monotone-class theorem then includes all bounded Borel data. On an
unbounded boundary, first obtain the extension of the constant
boundary function by increasing compactly supported cutoffs, and use
the algebra generated by these continuous data and the constant.
This construction does not require absolute continuity of elliptic
measure with respect to $\sigma$.

\emph{Capacity density and boundary regularity.}
For the reference form $\widehat{\mathcal E}$, its ambient Green kernel is
comparable to $d_K^{2-\Q}$.  Set
$E=\partial\Omega\cap\overline{B(x,r/2)}$ and $\eta=\sigma|_E$.
ADR and an annular sum give
\[
 \eta(E)\asymp r^{\Q-1},\qquad
 \sup_{X\in E}\int_Ed_K(X,Y)^{2-\Q}\,d\eta(Y)
 \lesssim\sum_{j\geq0}2^{-j}r\lesssim r.
\]
Let $\Gamma_I$ be the ambient Green kernel for the reference form,
$U_\eta(X)=\int_E\Gamma_I(X,Y)\,d\eta(Y)$ and
$I(\eta)=\int_E U_\eta\,d\eta<\infty$. The Green-potential energy
identity in the zero-order Dirichlet-form construction
\cite[Section~3.1]{LSC14} gives, for every admissible smooth cutoff
$\psi\ge1$ near $E$,
\[
 \eta(E)\le\int_E\psi\,d\eta
 =\widehat{\mathcal E}(U_\eta,\psi)
 \le I(\eta)^{1/2}
       \widehat{\mathcal E}(\psi,\psi)^{1/2}.
\]
Taking the infimum over $\psi$ gives
\[
 \capacity_{\widehat{\mathcal E}}(E)
 \ge\frac{\eta(E)^2}
 {\displaystyle\iint\Gamma_I(X,Y)\,d\eta(X)d\eta(Y)}
 \gtrsim\frac{r^{2\Q-2}}{r^{\Q}}=r^{\Q-2}.
\]
Since relative capacity dominates ambient capacity, it remains to
compare the reference capacity with the capacity for $A$. We use
the equilibrium potentials of \cite[Section~3.1 and Lemma~3.2]{LSC14}.
For a compact $K\Subset U$, where $U$ is a bounded open set, let
$e_A,e_0$ be its equilibrium potentials in $U$ for
$\mathcal E_A,\widehat{\mathcal E}$.
In particular, the comparison below applies when $U$ is a CC ball.
They equal one quasi-everywhere on $K$, so
$\mathcal E_A(e_A,e_A-e_0)=0$. Consequently
\[
 \lambda\|\nabla_He_A\|_2^2
 \le\capacity_{A,U}(K)
 =\mathcal E_A(e_A,e_0)
 \le\Lambda\|\nabla_He_A\|_2\|\nabla_He_0\|_2.
\]
The variational characterization for the reference capacity, followed
by this inequality, gives
\begin{equation}\label{eq:bp-capacity-comparison}
 \lambda\capacity_{0,U}(K)
 \le\capacity_{A,U}(K)
 \le\frac{\Lambda^2}{\lambda}\capacity_{0,U}(K).
\end{equation}
Use the cutoff $\chi=\zeta_{x,r}$ from
\eqref{geo:koranyi-cutoff}. It equals one on $B_K(x,r)$, and
\eqref{geo:metric-translations} gives
\[
 \operatorname{supp}\chi\Subset B_K(x,2r)
 \subset B_{CC}(x,2C_{\mathrm{met}}r).
\]
Its energy is at most $Cr^{-2}r^{\Q}=Cr^{\Q-2}$.
Thus, choosing a fixed $a>2C_{\mathrm{met}}$ sufficiently large,
\begin{equation}\label{eq:bp-cdc}
 \capacity_{A,B_{CC}(x,ar)}(E)\gtrsim r^{\Q-2},\qquad
 \capacity_{A,B_{CC}(x,ar)}(B(x,r))\lesssim r^{\Q-2}.
\end{equation}
These estimates hold for $0<r<c\diam(\partial\Omega)$, including
when the boundary is bounded. For the corresponding CC-ball
capacity estimate, fix $0<t<c\diam(\partial\Omega)$ and set
\[
 E_t=\partial\Omega\cap
 \overline{B_K(x,t/(2C_{\mathrm{met}}))}
 \subset\partial\Omega\cap\overline{B_{CC}(x,t/2)}.
\]
The ambient lower capacity bound above and
\eqref{eq:bp-capacity-comparison} give
\[
 \capacity_{A,B_{CC}(x,at)}(E_t)\gtrsim t^{\Q-2},\qquad
 \capacity_{A,B_{CC}(x,at)}(B_{CC}(x,t))\lesssim t^{\Q-2}.
\]
For the second bound use $B_{CC}(x,t)\subset B_K(x,t)$ and the
cutoff just constructed. Thus the intrinsic CC-ball capacity ratio
has a positive structural lower bound at these scales.

We next derive boundary decay from this capacity bound. Let $e$ be
the equilibrium potential of $E$ in $B_{CC}(x,ar)$. It takes values
between zero and one, has zero outer boundary values and equals
one quasi-everywhere on $E$. Its
equilibrium measure has mass equal to the first capacity in
\eqref{eq:bp-cdc}.  The interior-ball Green lower bound therefore gives
$e\geq c_0>0$ on a fixed smaller ball about $x$.  If $v\geq0$ is harmonic
on the intersection of the larger ball with $\Omega$ and vanishes weakly
on its original boundary portion, comparison with
$\|v\|_\infty(1-e)$ gives a reduction of its supremum by $1-c_0$ on the
smaller ball. Iterating at concentric CC scales gives boundary decay
with some exponent $\alpha>0$. To express it in our geometric
convention, apply that estimate at CC radius $C_{\mathrm{met}}r$.
The comparisons in \eqref{geo:metric-translations} give $B_K(x,r)\subset B_{CC}(x,C_{\mathrm{met}}r)$, 
$d_{CC}(X,x)\le C_{\mathrm{met}}d_K(X,x)$, and $B_{CC}(x,C'C_{\mathrm{met}}r) \subset B_K(x,C'C_{\mathrm{met}}r)$. 
Absorb the fixed factors into $C$ and decrease the structural upper
scale $c$ so that all enlarged radii remain admissible. The result is
\begin{equation}\label{eq:bp-boundary-decay}
 v(X)\leq C\left(\frac{d_K(X,x)}r\right)^\alpha
       \sup_{\Omega\cap B(x,C r)}v,
 \qquad X\in\Omega\cap B(x,r).
\end{equation}
For the comparison, put $D=\Omega\cap B_{CC}(x,ar)$ and let
$M$ bound $v$ on the larger ball. The weak zero boundary condition
and the boundary values of $e$ imply
$\phi=(v-M(1-e))_+\in W^{1,2}_{H,0}(D)$. Since $e$ is harmonic
on $D$, the weak equations and ellipticity give
\[
 \lambda\int_D|\nabla_H\phi|^2
 \le\int_D
 \langle A\nabla_H(v-M(1-e)),\nabla_H\phi\rangle=0.
\]
Thus $v\le M(1-e)$. Applying the resulting decay estimate to
bounded Dirichlet solutions at decreasing scales proves regularity
of every boundary point. In particular, applying it to the probability
of leaving $B(x,r)$ before hitting $\partial\Omega$ shows that
\begin{equation}\label{eq:bp-nondegeneracy}
 \omega_A^X(\Delta(x,r))\geq\tfrac12
 \quad\text{when } X\in\Omega\cap B(x,\eps_0r)
\end{equation}
for a structural $\eps_0>0$.  Indeed, an exit from $\Omega$ outside
$\Delta(x,r)$, including escape to infinity, must first leave this
ball.  Interior Harnack propagates this lower bound to every
quantitative same-scale corkscrew.  All these statements hold for the
adjoint as well.

\emph{Local boundary Harnack.}
Proposition~\ref{prop:geometry-equivalence} supplies CC-uniform
curves, hence inner uniformity for the intrinsic CC metric.
The inner distance is $d_{\Omega,CC}$ and satisfies
\eqref{eq:inner-cc-comparison}.
Theorem~4.1 of \cite{LSC14} applies to both forms and compares
Green functions on bounded inner balls near a boundary point.
Proposition~4.5 of the same reference expresses a nonnegative local
harmonic function with weak zero boundary data as a positive integral
of these Green functions. The representing measure is supported on
an interior artificial boundary.
Let $V$ be the bounded inner ball used in that representation. Write
$u(X)=\int G_V(X,Z)\,d\mu_u(Z)$ and
$v(X)=\int G_V(X,W)\,d\mu_v(W)$ on the smaller inner ball,
using \cite[Proposition~4.5]{LSC14}. The two measures are positive
and supported on the same interior artificial boundary. The
Green-ratio estimate of \cite[Theorem~4.1]{LSC14} therefore yields
\[
 \begin{aligned}
 u(X)v(Y)
 &=\iint G_V(X,Z)G_V(Y,W)\,d\mu_u(Z)d\mu_v(W)\\
 &\le C_B\iint G_V(Y,Z)G_V(X,W)\,d\mu_u(Z)d\mu_v(W)
 =C_Bu(Y)v(X).
 \end{aligned}
\]
This is the argument in the proof of its Theorem~4.2.
At a boundary center $x$, extend
\eqref{eq:inner-cc-comparison} to the identified completion. If
$B_{\Omega,CC}(x,t)$ denotes the inner CC ball intersected with
$\Omega$, then \eqref{geo:metric-translations} gives
\[
 \Omega\cap B_K \bigg(x,\frac{t}{C_UC_{\mathrm{met}}} \bigg)
 \subset B_{\Omega,CC}(x,t)
 \subset\Omega\cap B_K(x,t).
\]
Choose the smaller comparison radius in the inner-ball theorem as
$t=C_UC_{\mathrm{met}}r$. Its comparison region contains
$\Omega\cap B_K(x,r)$, while the required fixed enlargement of that
inner ball lies in $\Omega\cap B_K(x,M_Br)$ after increasing $M_B$.
Decreasing the structural upper scale $c$ to account for these
fixed factors gives precisely \eqref{eq:bp-bhp}.
Both steps take place in bounded inner balls. Thus the argument
applies to unbounded $\Omega$ and uses no uniformity assertion for
arbitrary ball intersections with $\Omega$. Weak zero boundary
values of Green functions away from their pole follow from the
part-form construction; see \cite[Lemma~3.10]{LSC14}.
Boundary regularity gives continuous vanishing there.

\emph{Local zero traces for Borel boundary data.}
To apply the comparison to elliptic measure, we need its weak zero
trace away from the support of the boundary data. Let $F$ be a Borel
subset of a bounded closed boundary set $S$, and
let $U$ be a relatively compact open set with $\overline U\cap S=\varnothing$.
Fix $P_0\in\Omega$. By regularity of the finite measure
$\omega_A^{P_0}$, choose restrictions of smooth compactly supported
ambient functions $f_j$, with $0\le f_j\le1$, whose supports stay
away from $U\cap\partial\Omega$, and such that
$\|f_j-\mathbf1_F\|_{L^1(\omega_A^{P_0})}\to0$.
Let $u_j$ be their minimal harmonic extensions and
$u_F(X)=\omega_A^X(F)$. Interior Harnack applied to the extension
of $|f_j-\mathbf1_F|$ gives, for each compact $K\Subset\Omega$,
\[
 \sup_K|u_j-u_F|
 \le C_K\|f_j-\mathbf1_F\|_{L^1(\omega_A^{P_0})}\longrightarrow0.
\]
The Dirichlet construction gives $\chi u_j\in
W^{1,2}_{H,0}(\Omega)$ for $\chi\in C_c^\infty(U)$.
Testing with $\chi^2u_j$ and using \eqref{eq:bp-caccioppoli} yields
\[
 \int_\Omega\chi^2|\nabla_Hu_j|^2
 \le\frac{4\Lambda^2}{\lambda^2}
       \int_\Omega|\nabla_H\chi|^2.
\]
Since $0\le u_j\le1$, weak compactness and dominated convergence
of $\chi u_j$ in $L^2(\Omega)$ imply
\begin{equation}\label{eq:bp-borel-zero}
 \chi u_F\in W^{1,2}_{H,0}(\Omega)
 \qquad(\chi\in C_c^\infty(U)).
\end{equation}
Hence $u_F$ has the weak zero
Dirichlet data required in \eqref{eq:bp-bhp}. The same argument,
applied to Dirichlet Green functions on an exhaustion and using
\eqref{eq:bp-ambient-green} away from the pole, gives the weak zero
boundary condition for the minimal Green kernel.

\emph{The harmonic-measure--Green comparison.}
We now prove the horizontal CFMS estimate, using the preceding
boundary comparison. The corresponding Euclidean estimates are
collected in \cite[Lemma~2.24]{CHMT}.
Fix $x,r$ as in \eqref{eq:bp-cfms}, write $A_r=A_{x,r}$, and put
\[
 w(P)=\omega_A^P(\Delta(x,r)),\qquad
 g(P)=r^{\Q-2}G_A(P,A_r).
\]
Both functions are $L_A$-harmonic outside a fixed multiple of $B(x,r)$.
Choose a large structural $M_0$ so that $A_r$ and $\Delta(x,r)$ lie well
inside $B(x,M_0r)$.  We first compare $w$ and $g$ on
$\Omega\cap\partial B(x,M_0r)$.
At points there with $\delta_\Omega(P)\geq\eps r$, where $\eps>0$ is
fixed sufficiently small, \eqref{eq:bp-nondegeneracy} and the localized chains in Lemma~\ref{lem:localized-chains}
give $c\leq w(P)\leq1$.  The interior Green lower bound
and \eqref{eq:bp-ambient-green} give $c\leq g(P)\leq C$.
If instead $\delta_\Omega(P)<\eps r$, take a nearest boundary point $y$.
A boundary ball about $y$ of a small fixed radius $s\asymp r$ has its
required BHP enlargement disjoint from both $\Delta(x,r)$ and $A_r$.
Both functions have weak zero Dirichlet data on that boundary
patch by the preceding construction. Local BHP compares
$w(P)/g(P)$ with the ratio at its interior corkscrew $A_{y,s}$.
This corkscrew has depth comparable to $r$ and distance at most $Cr$
from $x$, so the preceding Harnack and Green bounds apply there too.
Consequently
\[
 c\,g\leq w\leq C\,g
 \quad\text{on }\Omega\cap\partial B(x,M_0r).
\]

When $\Omega$ is unbounded, consider the ambient potential
\[
 V(P)=C_0r^{-2}\int_{B(x,2r)}\Gamma_A(P,Y)\,dY
\]
is superharmonic, is at least one on $B(x,r)$ when $C_0$ is large,
and is $O((r/d_K(P,x))^{\Q-2})$ at infinity.  Comparing on bounded
exhaustions and passing monotonically to the minimal elliptic measure
gives $w\leq V$.  Also $g\to0$ by \eqref{eq:bp-ambient-green}.
Thus the maximum principle on
$\Omega\setminus\overline{B(x,M_0r)}$, using zero data on its original
boundary and zero limits at infinity, extends the two-sided comparison
to every exterior point. This proves \eqref{eq:bp-cfms}. The functions
compared are $L_A$-harmonic in the first Green variable. Comparisons
in the second variable use the adjoint equation by
\eqref{eq:green-convention}.
Sandwiching a dyadic cube between its inner and outer surface balls and
comparing their corkscrews by Harnack for $L_{A^{\mathsf T}}$ proves
\eqref{eq:bp-dyadic-cfms}.

\emph{Root normalization.}
Take a containing surface ball
$\Delta_R=\Delta(x_R,C_1\ell(R))$ and its local-corkscrew pole $P_R$.
The inner surface ball contained in $R$,
\eqref{eq:bp-nondegeneracy}, and a same-scale chain from
Lemma~\ref{lem:localized-chains} imply
$\omega_A^{P_R}(R)\geq c$.  Applying the assumed local $A_\infty$
inequality on $\Delta_R$ yields
\[
 \frac{\omega_A^{P_R}(F)}{\omega_A^{P_R}(R)}
 \leq C\left(\frac{\sigma(F)}{\sigma(R)}\right)^\theta,
 \qquad F\subset R,
\]
because $\omega_A^{P_R}(\Delta_R)\leq1$ and
$\sigma(\Delta_R)\asymp\sigma(R)$.  This is
\eqref{eq:bp-root-normalization}.  If the convention for local
$A_\infty$ specifies a different quantitative corkscrew on the same
scale, Harnack's inequality for $P\mapsto\omega_A^P(F)$ transfers
the estimate directly. This normalization therefore uses only a
same-scale comparison of poles. The separation from a descendant
required in \eqref{eq:bp-dyadic-cfms} is a separate condition and
will be checked whenever that estimate is used.
\end{proof}

\subsection{Bilateral flatness on ADR sets}\label{geo:sec:prelim}
The geometric arguments below apply to a closed, nonempty $s$-ADR
set $E$ of positive diameter.
Write $\sigma_E=\cH^s_{d_K}\lfloor E$. Thus
\begin{equation}\label{geo:eq:adr}
 C_E^{-1}r^s\le\sigma_E(B(x,r))\le C_Er^s
 \qquad(x\in E,\ 0<r<\diam E).
\end{equation}
The upper bound extends to all radii and all ambient centers.
Indeed, recenter a ball meeting $E$ at a point of $E$; if $E$ is
bounded, ambient doubling and a cover by balls of radius
$\diam(E)/2$ give $\sigma_E(E)\le C\diam(E)^s$.
Big pieces and UR have the meaning of Definition~\ref{def:UR}.
For a uniform class $\mathcal A$ of closed ADR sets, write
$\BP^1(\mathcal A)=\BP(\mathcal A)$ and
$\BP^{j+1}(\mathcal A)=\BP(\BP^j(\mathcal A))$, with uniform ADR
and overlap constants at every stage.

For $|\nu|=1$, the vertical plane $P=\{(z,t):\langle z,\nu\rangle=a\}$
has defining function $h_P(z,t)=\langle z,\nu\rangle-a$. Then
\begin{equation}\label{geo:eq:affine}
 \nabla_Hh_P=\nu,\qquad
 |h_P(p)-h_P(q)|\le d_K(p,q),\qquad d_K(p,P)=|h_P(p)|.
\end{equation}
For the last identity, use the point
$p\exp(-h_P(p)\nu)\in P$ and the preceding Lipschitz inequality.
Vertical planes are uniformly $s$-ADR at all positive radii.

For $W_\nu=\nu^\perp\times\R$ and
$V_\nu=\R\nu\times\{0\}$, the factorization $p=wv$ defines
projections $\pi_W,\pi_V$. If $p=(z,t)$ and $u=\langle z,\nu\rangle$,
then
\[
 \pi_V(p)=(u\nu,0),\qquad
 \pi_W(p)=(z-u\nu,t-\tfrac12\langle Jz,u\nu\rangle).
\]
The gauge formula implies
\begin{equation}\label{geo:eq:originprojection}
 \|\pi_W(p)\|_K+\|\pi_V(p)\|_K\le C_n\|p\|_K.
\end{equation}
This is an estimate at the identity, not a global Lipschitz assertion
for $\pi_W$. We also use the codimension-one extension theorem:
a subset satisfying the cone inequality \eqref{fw:eq:cone} is
contained in an entire intrinsic graph with controlled Lipschitz
constant. The extension and the conversion between cone conventions
are recorded in \cite[Theorem~3.6 and Remark~3.11]{Rig}.
The uniform upper ADR bound follows from
\cite[Proposition~3.13]{Rig}; see also \cite{FS16}.
The graph convention agrees with Definition~\ref{fw:def:ilg}
after increasing the cone constant.

For $x\in E$ and $r>0$, define
\begin{equation}\label{geo:eq:bbeta}
 b\beta_{v,E}(x,r)=\frac1r\inf_{P\text{ vertical}}
 \left[\sup_{y\in E\cap B(x,r)}d_K(y,P)
       +\sup_{y\in P\cap B(x,r)}d_K(y,E)\right].
\end{equation}
An empty supremum is zero. Replacing vertical planes by all affine
hyperplanes in exponential coordinates defines $b\beta_{\mathrm{aff},E}$.
Every distance in either definition is $d_K$.
The condition $\mathrm{BWGL}_v$ is the following: for each $\eps>0$ there is
$C_{\rm BW}(\eps)<\infty$ such that
\begin{equation}\label{geo:eq:bwgl}
 \int_{E\cap B(x,R)}\int_0^R
 \mathbf{1}_{\{b\beta_{v,E}(y,r)>\eps\}}\,\frac{dr}{r}\,d\sigma_E(y)
 \le C_{\rm BW}(\eps)R^s
 \quad(x\in E,\ 0<R<\diam E).
\end{equation}
The affine version uses $b\beta_{\mathrm{aff},E}$.
Open or closed ball conventions give equivalent conditions:
one contains each ball of radius $r$ in the other convention's
ball of radius $2r$, and the corresponding bilateral errors satisfy
$b\beta_1(x,r)\le2b\beta_2(x,2r)$.
The bounded-diameter tail is handled as in the next proof.

\begin{remark}\label{geo:rem:planes}
For closed $s$-ADR sets, F\"assler--Orponen--Rigot
\cite[Theorem~5.10]{FOR} prove the quantitative equivalence
\[
 \mathrm{BWGL}_v\quad\Longleftrightarrow\quad\mathrm{BWGL}_{\mathrm{aff}}.
\]
The forward direction also follows directly from
$b\beta_{\mathrm{aff},E}\le b\beta_{v,E}$.
We use this result to pass between the two formulations of BWGL.

The admissible-radius convention in \eqref{geo:eq:bwgl} does not change
this application. If $D=\diam E<\infty$, cover $E$ by a bounded
number of balls of radius $D/4$, centered on $E$. Applying
\eqref{geo:eq:bwgl}, or its affine counterpart, at radius $D/2$ bounds
the integral over $E\times(0,D/2)$ by $CD^s$. For $R\ge D/2$,
the additional contribution is bounded by
\[
 \sigma_E(E)\log^+(2R/D)\le C_sR^s.
\]
Thus the admissible-radius estimate extends to all testing radii;
the reverse restriction is immediate.
\end{remark}

\subsection{Dyadic flatness}
Use the system $\cD(E)$ from \eqref{fw:eq:dyadic}. In the purely
geometric arguments we denote its fixed scale ratio by $\rho_0\in(0,1)$,
and its ball constants by $c_d,C_d$. Thus
$\ell(Q)=\rho_0^{j(Q)}$ below each top generation and
$\sigma_E(Q)\asymp\ell(Q)^s$. All cubes retain their generation
labels, even if their underlying sets agree. A sum over $Q\subset R$
means a sum over dyadic descendants, including $R$. The children
partition their parent and satisfy \eqref{eq:child-mass}.
A tree has a specified top and contains every intervening ancestor.
It is coherent if each cube has either all or none of its children
in the tree, and semi-coherent if only the ancestor condition holds.

\begin{lemma}\label{geo:lem:bad}
Fix $M\ge1$ and $\delta>0$. If $E$ satisfies \eqref{geo:eq:bwgl}, then
\begin{equation}\label{geo:eq:bad}
 \sum_{\substack{Q\subset R_0\\b\beta_{v,E}(x_Q,M\ell(Q))>\delta}}
 \sigma_E(Q)\le C(M,\delta)\sigma_E(R_0)
 \qquad(R_0\in\cD).
\end{equation}
\end{lemma}
\begin{proof}
Set $A=2(M+C_d+1)$. For $y\in Q$ and
$A\ell(Q)\le t\le2A\ell(Q)$ the small testing ball is contained
in $B(y,t)$. Taking the infimum over the same planes gives
\[
 b\beta_{v,E}(y,t)\ge M t^{-1} \ell(Q) b\beta_{v,E}(x_Q,M\ell(Q)).
\]
Thus a bad cube contributes at least $\sigma_E(Q)\log2$ to the integral
over $Q\times[A\ell(Q),2A\ell(Q)]$ at threshold $M\delta/(2A)$.
These intervals overlap at most a bounded number of times along
each dyadic chain. All $y$ belong to $R_0$ and all $t$ are bounded
by $2A\ell(R_0)$. Apply \eqref{geo:eq:bwgl} on a ball of radius
$(2A+C_d+1)\ell(R_0)$ to get \eqref{geo:eq:bad} when that radius is
less than $\diam E$.

It remains to treat the large testing balls when $D=\diam E<\infty$.
The cubes with $\ell(Q)>D/(8A)$ occupy at most
$1+\lceil\log(8A)/\log(1/\rho_0)\rceil$ generations, so their
total measure below $R_0$ is at most this number times $\sigma_E(R_0)$.
For the other cubes, the integration intervals lie below $D/4$.
Cover $E$ by at most a dimensional constant number of balls
$B(z_k,D/4)$ with $z_k\in E$. Applying \eqref{geo:eq:bwgl} at radius
$D/2$ in each ball bounds the integral over $E\times(0,D/4)$
by $CD^s$. If $(2A+C_d+1)\ell(R_0)\ge D$, then
$D^s\le C(M)\sigma_E(R_0)$ by \eqref{fw:eq:dyadic}. This proves the claim
also at the bounded top scale.
This is the continuous-to-dyadic reduction used for BWGL in
\cite[Section~4.3]{Rig}, with the top scales included.
\end{proof}

\subsection{Semmes surfaces}\label{geo:sec:inputs}
A closed upper $s$-ADR set $F$ satisfies \emph{Condition B} if there
is $c_B>0$ such that every ball $B(x,r)$ with $x\in F$ and
$0<r<\diam F$ contains points $q_+,q_-$ in different components
of $\Hn\setminus F$ with
\[
 \dist(q_\pm,F)\ge c_Br.
\]
Such a set is called a Semmes surface.

\begin{theorem}[\cite{FOR}]\label{geo:thm:for}
A Semmes surface in $\Hn$ is ADR and has BPiLG, quantitatively in
$n$, its upper ADR bound, and its Condition B constant.
\end{theorem}

\begin{theorem}[\cite{Rig}]\label{geo:thm:rigot}
Entire intrinsic graphs with a uniform Lipschitz constant have uniform
$\mathrm{BWGL}_v$ data. An unbounded ADR set with big pieces of unbounded
ADR sets having uniform $\mathrm{BWGL}_v$ data also satisfies $\mathrm{BWGL}_v$.
\end{theorem}

For a uniform class $\mathcal A$ of unbounded ADR sets, a coronization
below a root consists of bad cubes $\mathcal B$ and coherent trees
$\{\mathcal T\}$ with
\begin{equation}\label{geo:eq:coronapacking}
 \sum_{Q\subset R,\,Q\in\mathcal B}\sigma_E(Q)
 +\sum_{\mathcal T:\,Q(\mathcal T)\subset R}\sigma_E(Q(\mathcal T))\le C_0\sigma_E(R)
\end{equation}
for every descendant $R$ of that root, and models $A_{\mathcal T}\in\mathcal A$ satisfying
\begin{equation}\label{geo:eq:coronaapprox}
 \sup_{x\in E\cap B(x_Q,K\ell(Q))}\dist(x,A_{\mathcal T})
 \le\eta\ell(Q)\quad(Q\in\mathcal T).
\end{equation}
Fix $K\ge K_0:=10(C_d+1)$. We apply the coronization theorem in
\cite[Definition~2.10]{BHHLN} with its enlargement parameter equal
to $2$. Its enlarged cube is
\[
 2Q=\{x\in E:\dist(x,Q)\le\diam Q\}
 \subset E\cap B(x_Q,K\ell(Q)),
\]
because $d_K(x,x_Q)\le2\diam Q\le4C_d\ell(Q)$ for $x\in2Q$.
Consequently \eqref{geo:eq:coronaapprox} gives the approximation
condition of \cite{BHHLN} with parameters $(2\eta,2)$.
Here $K$ is our centered-ball enlargement, whereas $2$ is the
cube-enlargement parameter in that reference.

\begin{theorem}\label{geo:thm:corona}
Suppose that such a decomposition exists below every dyadic root,
with uniform constants and a fixed $\eta>0$. Then $E\in\BP^2(\mathcal A)$.
\end{theorem}
We use the local form of \cite[Theorem~1.1 and Section~3.2]{BHHLN},
with ambient Borel regular measure $\cH^s$, not $\sigma_E=\cH^s\lfloor E$.
More precisely, the induction assertion $H^*(a)$ there constructs,
from the descendants of a root $R$, a closed set $F_R$ with
\begin{equation}\label{geo:eq:localtransfer}
 F_R\in\mathrm{ADR}(C_1)\cap\BP(\mathcal A)(\theta_1),\qquad
 \cH^s(F_R\cap R)\ge c_1\sigma_E(R).
\end{equation}
Its constants depend on the regularity data, $\eta,K,C_0$, and not
on $R$. The construction uses complete model sets for the
all-scale assertion $H^*(a)$; thus $F_R$ is regular at every radius.
The induction uses only descendants of $R$ and their packing bound.
It therefore applies to a bounded original set and does not require
the decompositions chosen at different roots to agree. To pass to balls, fix
$x\in E$, $0<r<\diam E$. By lower ADR, choose
$y\in E\cap B(x,r/4)$ outside the null exceptional set of the
dyadic partition, and choose its cube $R$ with
\[
 \frac{\rho_0 r}{4C_d}<\ell(R)\le\frac{r}{4C_d}.
\]
Then $R\subset B(y,r/2)\subset B(x,r)$, and
\eqref{geo:eq:localtransfer} yields an
overlap at least $c r^s$. This proves the stated local-to-global
formulation from the published induction. See also
\cite[Remark~2.12]{BHHLN} for the bounded-set convention.

\begin{theorem}\label{geo:thm:ks}
For a uniform class $\mathcal A$ of closed ADR sets in a metric space,
$\BP^3(\mathcal A)=\BP^2(\mathcal A)$ with quantitative changes of constants.
\end{theorem}
This is \cite[Corollary~3.2]{KS22}; its proof uses their
Theorem~3.1, which contains every $\BP^2(\mathcal A)$ set in a controlled
ADR set belonging to $\BP(\mathcal A)$. Their theorem includes bounded sets.

\subsection{Auxiliary estimates}
\begin{lemma}\label{geo:lem:partition}
Let $\rho:\Hn\to[0,R]$ be $1$-Lipschitz with respect to $d_K$,
and let $Z=\{\rho=0\}$.
Fix $0<\kappa<1/100$. There are centers $p_i\notin Z$, radii
$r_i=\kappa\rho(p_i)$, and a smooth partition $\{\varphi_i\}$ of
unity on $\Hn\setminus Z$ such that
\[
 \supp\varphi_i\subset B(p_i,2r_i),\qquad
 |\nabla_H\varphi_i|\le C/r_i.
\]
The supports have bounded overlap. Whenever two supports meet,
$\rho(p_i)\asymp\rho(p_j)$ and
$d_K(p_i,p_j)\le C\kappa\rho(p_i)$.
\end{lemma}
\begin{proof}
We use the Whitney covering and normalized partition of unity
from the corona construction in \cite{DS93}. The $5r$ selection
in the doubling ambient space gives a cover by $B(p_i,r_i)$ with
pairwise disjoint balls $B(p_i,r_i/5)$. The Lipschitz bound for
$\rho$ makes the radii of intersecting fixed dilations comparable.
For example, if $B(p_i,2r_i)$ and $B(p_j,2r_j)$ meet, then
\[
 |\rho(p_i)-\rho(p_j)|\le2\kappa(\rho(p_i)+\rho(p_j)),\qquad
 \frac{1-2\kappa}{1+2\kappa}
 \le\frac{r_i}{r_j}\le\frac{1+2\kappa}{1-2\kappa}.
\]
For all indices whose doubled balls contain one point, the
disjoint core balls therefore have comparable radii and lie in
one fixed dilation. The identity $|B(p,r)|=v_nr^{2n+2}$ gives
$\sum_i\mathbf{1}_{B(p_i,2r_i)}\le C_n$.
Choose a smooth bump equal to one on the unit Kor\'anyi ball and
supported in its double, and translate and dilate it to obtain
$\psi_i$. Such a bump is obtained as a smooth function of
$|z|^4+16t^2$, constant near zero. Left invariance and homogeneity give
$|\nabla_H\psi_i|\le C/r_i$. Set
$\varphi_i=\psi_i/(\sum_j\psi_j)$. The denominator is at least one,
and the preceding overlap and comparability estimates give the
derivative bound. Local finiteness holds on every compact subset of
$\Hn\setminus Z$.
\end{proof}

\begin{lemma}\label{geo:lem:localgraph}
There are constants $a,C>0$, depending only on $n$, with the following
property. Suppose $f$ is smooth on $B(p,r)$ and some unit horizontal
vector $\nu$ satisfies
\[
 X_\nu f\ge\tfrac12,\qquad |\nabla_H f|\le2
 \quad\hbox{on }B(p,r).
\]
Then $f^{-1}(0)\cap B(p,ar)$ is contained in a uniform intrinsic
Lipschitz graph. Consequently its intersection with any ball has
upper $s$-measure bounded by $C$ times the $s$th power of the radius.
\end{lemma}
\begin{proof}
Take two zeroes $u,v\in B(p,ar)$ and write
$u^{-1}v=w\exp(t\nu)$, $w\in W_\nu$.
By \eqref{geo:eq:originprojection},
$\|w\|_K+|t|\le C_nd_K(u,v)$.
Choose an ambient CC geodesic from $u$ to $uw$. By
\eqref{geo:metric-comparison}, its CC length is at most
$C_{\mathrm{met}}\|w\|_K$; the horizontal segment from $uw$ to $v$
has CC length $|t|$. Since $d_K\le d_{CC}$, these length bounds
also control the Kor\'anyi displacement along each path.
If $C_*$ bounds the total path length divided by $d_K(u,v)$,
choose $a<(2+4C_*)^{-1}$. Both paths then lie in $B(p,r)$.
The derivative bounds give
\[
 \tfrac12|t|\le |f(v)-f(uw)|
 =|f(uw)-f(u)|\le C_n\|w\|_K.
\]
Thus $|t|\le2C_n\|w\|_K$, which is precisely
\eqref{fw:eq:cone} for the zero set in the smaller ball.
The extension and upper-regularity results recorded in
Subsection~\ref{geo:sec:prelim}, namely
\cite[Theorem~3.6, Remark~3.11, and Proposition~3.13]{Rig}, give an entire graph
$\Gamma$ containing that zero set and
\[
 \mathcal H^s(f^{-1}(0)\cap B(p,ar)\cap B(q,\rho))
 \le\mathcal H^s(\Gamma\cap B(q,\rho))\le C\rho^s.
\]
\end{proof}

\begin{lemma}\label{geo:lem:globallip}
Suppose $Z$ is closed, $f$ is continuous on $\Hn$, smooth off $Z$,
$f|_Z=0$, and $|\nabla_H f|\le L$ off $Z$. Then
$|f(p)-f(q)|\le Ld_{CC}(p,q)\le C_{\mathrm{met}}L d_K(p,q)$
for all $p,q$.
\end{lemma}
\begin{proof}
Restrict $f$ to a horizontal curve parametrized by CC arclength. On every
component of the complement of the closed set of times at which the
curve meets $Z$, its derivative has absolute value at most $L$.
At all intervening times the function is zero. The interval estimates
therefore combine to give the same Lipschitz bound on the whole
parameter interval. Take the infimum over horizontal curves and
apply \eqref{geo:metric-comparison}.
\end{proof}

\begin{lemma}\label{geo:lem:cad-plane-extension}
Let $F\subset\Hn$ be a nonempty bounded closed $s$-ADR set of
diameter $D>0$. There is a vertical hyperplane $P_F$ such that
$F^*=F\cup P_F$ is $s$-ADR at all positive radii, with constants
depending only on $n$ and the ADR constant of $F$. If
$F\in\BP(\iLG(L))$ at radii below $D$, then $F^*\in\BP(\iLG(L))$
at all positive radii, with uniform quantitative constants.
\end{lemma}
\begin{proof}
Choose $p\in F$ and a horizontal unit vector $\nu$, and put
\[
 P_F=\{(z,t):\ip{z-z_p}{\nu}=10D\}.
\]
By \eqref{geo:eq:affine}, for every $q\in F$,
\begin{equation}\label{geo:eq:cad-plane-separation}
 9D\le d_K(q,P_F)\le11D.
\end{equation}
Ambient doubling permits a cover of $F$ by a bounded number,
depending only on $n$, of balls of radius $D/2$ centered on $F$.
Thus $\cH^s(F)\le C D^s$. Combining this with ADR at radii below
$D$ gives the upper bound $\cH^s(F\cap B(x,r))\le C r^s$ for
arbitrary centers and all radii. Vertical planes have uniform
$s$-regularity at all radii, so $F^*$ has the same upper bound.

For the lower bound, centers on $P_F$ use the plane. For $x\in F$
and $r<D$, use the original lower ADR bound. If $D\le r<32D$,
use $F\cap B(x,D/2)$, whose measure is at least $cD^s\ge c' r^s$.
If $r\ge32D$, choose $p_x\in P_F$ with $d_K(x,p_x)\le11D$;
then $B(p_x,r/2)\subset B(x,r)$, and the plane again gives the
lower bound. These arguments also show closedness and global ADR.

For the big-pieces assertion, a center on $P_F$ uses $P_F$ as its
graph. At a center $x\in F$, use the original graph at radius $r$
when $r<D$, the original graph at radius $D/2$ when
$D\le r<32D$, and $P_F$ when $r\ge32D$. In the middle range,
the original overlap is at least
$\theta(D/2)^s\ge\theta64^{-s}r^s$. In the last range use the
plane patch just constructed. Vertical planes belong to $\iLG(L)$,
and all constants are uniform.
\end{proof}

\section{Geometric characterizations of UR}\label{sec:BWGL}

\subsection{UR implies BWGL}\label{geo:sec:forward}
We apply Theorem~\ref{geo:thm:rigot} at each of the two big-pieces
levels. Since that theorem is stated for unbounded regular sets, we
first make the bounded-set reduction explicit.

Assume $E$ is uniformly rectifiable, and fix the graph constant $L$ and the ADR and
big-pieces constants at both levels. Replace every bounded intermediate set
$F\in\BP(\iLG(L))$ by $F^*$ from
Lemma~\ref{geo:lem:cad-plane-extension}, and leave unbounded sets
unchanged. The enlarged sets are ADR and belong to $\BP(\iLG(L))$ at all
scales, with uniform constants. Their intersections with $E$ contain
the original intersections.

If $E$ is unbounded, set $E^*=E$. If $E$ is bounded, apply the
same distant-plane construction to $E$, writing $D=\diam E$.
We claim that $E^*\in\BP^2(\iLG(L))$ at all scales, with controlled
constants. For centers on the added plane, take the plane itself as
the intermediate set. At a center $x\in E$, radii $r<D$ use the
enlarged original intermediate set, radii $D\le r<32D$ use the
one selected at radius $D/2$, and radii $r\ge32D$ use the added
plane. The same overlap estimates as in
Lemma~\ref{geo:lem:cad-plane-extension} apply.

Rigot's graph theorem, together with the equivalence of the two
plane conventions, gives global $\mathrm{BWGL}_v$ for $\iLG(L)$ with
uniform data \cite[Theorems~4.3 and~4.5]{Rig}. Apply the
big-pieces stability theorem twice, using its vertical version
\cite[Theorem~4.6 and Remark~4.17]{Rig}. First the intermediate
sets, and then $E^*$, have global $\mathrm{BWGL}_v$ data controlled by
the stated parameters. This proves the result if $E$ is unbounded.

Suppose now that $E$ is bounded. For $y\in E$, $0<t<D/2$, and
$0<\eps<1$, we claim
\begin{equation}\label{geo:eq:cad-local-beta-transfer}
 b\beta_{v,E^*}(y,t)\le\eps/4
 \quad\Longrightarrow\quad b\beta_{v,E}(y,t)<\eps.
\end{equation}
Choose a vertical plane whose total bilateral error for $E^*$ in
$B(y,t)$ is less than $\eps t/2$. The sets $E^*$ and $E$ agree
in $B(y,2t)$ by \eqref{geo:eq:cad-plane-separation}. For
$z\in P\cap B(y,t)$, a point of $E^*$ realizing its distance to
$E^*$ lies in $B(y,2t)$, since this distance is less than
$\eps t/2<t$. Such a point exists because the ambient space is
proper and $E^*$ is closed, and it belongs to $E$. The first
bilateral error term is also unchanged. Thus the chosen plane
has total error less than $\eps t/2$ for $E$, proving the claim.

For $x\in E$ and $0<R<D$, the part of the Carleson integral at
$t<D/2$ is bounded by the global estimate for $E^*$ at threshold
$\eps/4$. If $R>D/2$, the remaining part is at most
\[
 \sigma_E(B(x,R))\int_{D/2}^{R}\frac{dt}{t}
 \le C_E(\log2)R^s.
\]
This proves \eqref{geo:eq:bwgl} for $0<\eps<1$; larger thresholds
follow by inclusion in the bad set for any smaller fixed threshold.

\subsection{BWGL implies UR}\label{geo:sec:mainproof}
\subsubsection{Reduction to the tree-completion proposition}
We first state the geometric construction needed for the converse,
and deduce the converse from it. The remaining subsections prove
the construction.

Let $E$ be $s$-ADR and let $\mathcal T$ be a semi-coherent tree
with top $Q_0$. Suppose that, for each $Q\in\mathcal T$, there is
a vertical plane $P_Q$ such that
\begin{equation}\label{geo:eq:flatdata}
 \sup_{E\cap B(x_Q,M\ell(Q))}\dist(\cdot,P_Q)
 +\sup_{P_Q\cap B(x_Q,M\ell(Q))}\dist(\cdot,E)
 \le\eps\ell(Q).
\end{equation}
Write $h_Q(z,t)=\ip{z}{\nu_Q}-a_Q$.

\begin{proposition}\label{geo:prop:completion}
For each $K>1$ there are $M_*,\eps_*,C,c>0$, depending only on
$n,C_E,K$ and the dyadic constants, with the following property.
If a semi-coherent tree $\mathcal T$ satisfies \eqref{geo:eq:flatdata} with
$M\ge M_*$ and $0<\eps\le\eps_*$, then there is a closed unbounded
set $F=F_{\mathcal T}$ such that:
\begin{enumerate}
\item $F$ is upper $s$-ADR with constant $C$ and satisfies Condition B
with constant $c$;
\item if $R=\ell(Q_0)$, then $F$ agrees with $P_{Q_0}$ outside
$B(x_{Q_0},CR)$;
\item for all $Q\in\mathcal T$,
\begin{equation}\label{geo:eq:completedapprox}
 \sup_{x\in E\cap B(x_Q,K\ell(Q))}\dist(x,F)
 \le C\eps\ell(Q).
\end{equation}
\end{enumerate}
The constants are independent of the depth of the tree. Consequently,
$F$ is ADR and has BPiLG with uniform constants.
\end{proposition}

We next group the flat cubes into coherent trees. The proposition
will associate a uniformly regular Semmes surface with each tree,
as required by Theorem~\ref{geo:thm:corona}.

\begin{lemma}\label{geo:lem:goodtrees}
Fix $M,\eps$ as in Proposition~\ref{geo:prop:completion}.
If $E$ satisfies $\mathrm{BWGL}_v$, then below every root $R_0$ its dyadic
cubes split into bad cubes and coherent trees satisfying
\eqref{geo:eq:flatdata}, with uniformly Carleson bad cubes and tree tops.
\end{lemma}
\begin{proof}
Let $\mathcal B_0$ be the cubes for which
\[
 b\beta_{v,E}(x_Q,M\ell(Q))>\eps/(2M).
\]
This family is Carleson by \eqref{geo:eq:bad}. Every other cube has an
approximating vertical plane satisfying \eqref{geo:eq:flatdata}; the
factor $2$ allows us to choose a plane without assuming that the
infimum in \eqref{geo:eq:bbeta} is attained.

Let $\mathcal B$ be the union of $\mathcal B_0$ and all siblings of
cubes in $\mathcal B_0$. This enlargement preserves the Carleson
bound. To see this, fix a testing cube $R$. For each parent contained
in $R$, the measure of its children sums to its own measure, which is
at most a fixed multiple of the measure of an original bad child by
\eqref{eq:child-mass}. Charging the parent to one such child gives
the required bound. If the parent is not contained in $R$, only $R$
itself can contribute, at a cost of $\sigma_E(R)$.

Partition the remaining cubes below $R_0$ into maximal connected
components under the parent relation. Each component has a top and
is semi-coherent. Since siblings are either all in $\mathcal B$ or
all outside it, the component is coherent. Every tree top except
possibly $R_0$ is a child of a cube of $\mathcal B$. Therefore, for
every $R\subset R_0$,
\[
 \sum_{Q\subset R,\ Q\in\mathcal B}\sigma_E(Q)
 +\sum_{\mathcal T:\,Q(\mathcal T)\subset R}\sigma_E(Q(\mathcal T))
 \le C\sigma_E(R).
\]
The bound is independent of $R_0$. All tree cubes are outside
$\mathcal B_0$ and have the required flatness.
\end{proof}

\begin{proof}[Reduction of $\BWGL \Longrightarrow \UR$]
We first deduce the converse assuming
Proposition~\ref{geo:prop:completion}, which is proved in
Subsections~\ref{geo:sec:orient}--\ref{geo:sec:completion}.
Suppose that $E$ satisfies $\mathrm{BWGL}_v$, and fix
$K\ge K_0$, where $K_0>1$ is the centered-ball threshold in
Theorem~\ref{geo:thm:corona}.
Lemma~\ref{geo:lem:goodtrees} gives a decomposition below every root with
uniform packing constants. Apply Proposition~\ref{geo:prop:completion}
to each good tree. The resulting models form a class $\mathcal S$ of
Semmes surfaces with uniform upper ADR and Condition B constants.
By Theorem~\ref{geo:thm:for}, they have uniform ADR and BPiLG data.
Equation~\eqref{geo:eq:completedapprox} supplies the model approximation
required in Theorem~\ref{geo:thm:corona}, with the fixed parameter
$\eta=C_K\eps$. It follows that
\begin{equation}\label{geo:eq:bp2S}
 E\in\BP^2(\mathcal S).
\end{equation}

There is a single finite $L$ and uniform big-pieces data such that
$\mathcal S\subset\BP(\iLG(L))$. Monotonicity of the big-pieces operation
and \eqref{geo:eq:bp2S} give
\[
 E\in\BP^2(\BP(\iLG(L)))=\BP^3(\iLG(L)).
\]
Theorem~\ref{geo:thm:ks} reduces this to $E\in\BP^2(\iLG(L))$,
which proves \textup{(i)}.

For the quantitative assertion, fix $K$ once, then take $M$ and
$\eps$ from Proposition~\ref{geo:prop:completion}. In
Lemma~\ref{geo:lem:bad}, the only BWGL threshold needed is
$\eps_0=\eps/(4A)$, with $A=2(M+C_d+1)$.
The resulting UR constants therefore depend only on the Carleson
bound at $\eps_0$ and the dimension and ADR data.
\end{proof}

\subsection{Coherent orientations}\label{geo:sec:orient}
In this subsection $\mathcal T$ is a semi-coherent tree satisfying
\eqref{geo:eq:flatdata}. Fix large constants $A,N$. Call $Q,Q'$ neighbors if
\begin{equation}\label{geo:eq:neighbors}
 |j(Q)-j(Q')|\le N,
 \qquad \dist(Q,Q')\le A(\ell(Q)+\ell(Q')).
\end{equation}
Choose $N\ge1$ and $A$ large enough that parent--child pairs are
neighbors. This relation is preserved on replacing both cubes by their parents,
provided that both parents belong to the tree.

\begin{lemma}\label{geo:lem:planecomparison}
If $M$ is sufficiently large in terms of $A,N,C_d,\rho_0$, then
neighboring planes satisfy
\begin{equation}\label{geo:eq:projectivenormal}
 \min_{\eta\in\{-1,1\}}|\nu_Q-\eta\nu_{Q'}|
 \le C\eps.
\end{equation}
After choosing the sign for which the normals are close, for every
fixed $D<\infty$ and every $y$ with $d_K(y,x_Q)\le D\max(\ell(Q),\ell(Q'))$,
\begin{equation}\label{geo:eq:affinecomparison}
 |h_Q(y)-h_{Q'}(y)|
 \le C_D\eps\max(\ell(Q),\ell(Q')).
\end{equation}
Here $M$ can be increased in terms of $D$ when needed.
\end{lemma}
\begin{proof}
Put $r=\max(\ell(Q),\ell(Q'))$. The two centers are at distance at
most $C_Ar$, and both scales are at least $\rho_0^Nr$.
Choose $p\in P_Q$ with $d_K(p,x_Q)\le\eps\ell(Q)$ using
\eqref{geo:eq:affine}. For an orthonormal basis $e_1,\ldots,e_{2n-1}$
of $\nu_Q^\perp$, the points $p$ and $p\exp(re_j)$ lie in $P_Q$.
Choose $M$ large enough that these points, together with their
$2\eps\ell(Q)$-neighborhoods, lie in both testing balls.
The bilateral estimate for $Q$ places each point within
$2\eps\ell(Q)$ of $E$. Applying the unilateral estimate for $Q'$
to the corresponding points of $E$ gives
$|h_{Q'}|\le C\eps r$ at all these points.
Subtracting the values at $p$ and $p\exp(re_j)$ yields
$|\ip{\nu_{Q'}}{e_j}|\le C\eps$.
Since the normals have unit length, this proves
\eqref{geo:eq:projectivenormal}.
Also $x_Q\in E$ belongs to both enlarged balls, so
$|h_Q(x_Q)|+|h_{Q'}(x_Q)|\le C\eps r$.
After the compatible choice of sign, the horizontal linear part of
$h_Q-h_{Q'}$ has norm at most $C\eps$. Evaluate at $y$ to obtain
\eqref{geo:eq:affinecomparison}.
\end{proof}

\begin{lemma}\label{geo:lem:orient}
For $\eps$ sufficiently small there is a choice of signs of all $h_Q$
such that neighboring cubes satisfy
\begin{equation}\label{geo:eq:oriented}
 |\nu_Q-\nu_{Q'}|\le C\eps,
\end{equation}
and \eqref{geo:eq:affinecomparison} holds with these choices.
\end{lemma}
\begin{proof}
Orient the root arbitrarily. At each subsequent generation orient
every child to be close to its parent. Lemma~\ref{geo:lem:planecomparison}
gives $|\nu_Q-\nu_{\widehat Q}|\le C\eps$.
For a neighboring pair define its sign to be the sign of
$\ip{\nu_Q}{\nu_{Q'}}$. By \eqref{geo:eq:projectivenormal}, the absolute
value of this scalar product is greater than $3/4$, if $\eps$ is small.
More explicitly,
\[
 |\langle\nu_Q,\nu_{Q'}\rangle
   -\langle\nu_{\widehat Q},\nu_{\widehat Q'}\rangle|
 \le|\nu_Q-\nu_{\widehat Q}|
       +|\nu_{Q'}-\nu_{\widehat Q'}|\le2C\eps.
\]
Fix $\eps$ so that $2C\eps<1/2$. The scalar products of
neighboring pairs have absolute value greater than $3/4$;
therefore their signs cannot change on passing to the parents. Continue until one cube
is the root. The other is then at most $N$ generations below the root,
and its normal differs from the root normal by at most $NC\eps$.
Thus this final pair has positive sign, as did the original pair.
Combine positivity with \eqref{geo:eq:projectivenormal} to get
\eqref{geo:eq:oriented}. The affine estimate follows from
Lemma~\ref{geo:lem:planecomparison}.
This is the coherent orientation argument used in the
David--Semmes corona construction \cite{DS93}. The comparison above
shows that its constants are independent of the depth of the tree.
\end{proof}

\subsection{Proof of the tree-completion proposition}\label{geo:sec:completion}
Fix $\mathcal T$, write $Q_0=Q(\mathcal T)$, and set
$R=\ell(Q_0)$. We construct the completion as the zero set of a
function obtained by gluing the defining functions of the planes.
We then prove upper ADR, Condition B, and the approximation estimate;
the last assertion of the proposition follows from
Theorem~\ref{geo:thm:for}. 

\subsubsection{The stopping scale and the glued function}
Put
\begin{equation}\label{geo:eq:stopscale}
 d_{\mathcal T}(x)=\inf_{Q\in\mathcal T}\{\dist(x,Q)+\ell(Q)\},\qquad
 Z=\{d_{\mathcal T}=0\},\qquad \rho(x)=\min(R,d_{\mathcal T}(x)).
\end{equation}
These scale functions are $1$-Lipschitz, and
\begin{equation}\label{geo:eq:scaledist}
 \dist(x,E)\le d_{\mathcal T}(x),\qquad
 d_{\mathcal T}(x)\le\dist(x,Z)\quad(Z\ne\varnothing).
\end{equation}
Moreover $Z\subset\overline{Q_0}\subset E$.

Fix $\tau=\rho_0/100$ and $\kappa=10^{-3}$, and put
$C_{\rho_0}=\max(2,\rho_0^{-1})$.
Apply Lemma~\ref{geo:lem:partition} to $\rho$.
To a center $p_i$ with $d_i=d_{\mathcal T}(p_i)<\tau R$, associate a cube
$Q_i\in\mathcal T$ with
\begin{equation}\label{geo:eq:association}
 d_i\le\ell(Q_i)\le C_{\rho_0} d_i,
 \qquad\dist(p_i,Q_i)\le2d_i.
\end{equation}
To see this, choose $Q'\in\mathcal T$ with
$\dist(p_i,Q')+\ell(Q')<2d_i$. If its scale is below $d_i$, take
the first ancestor of scale at least $d_i$; otherwise use $Q'$.
Semi-coherence supplies all these ancestors, and
$C_{\rho_0}\tau<1$ ensures that the required scale is available.
For $d_i\ge\tau R$ set
$Q_i=Q_0$.

Choose $A,N$ large enough that associated cubes are neighbors
whenever the corresponding partition functions have intersecting
supports. If both cubes are nonroot cubes, this follows from
\eqref{geo:eq:association} and the comparability of their stopping
scales. If exactly one is $Q_0$, both stopping scales are comparable
to $\tau R$, and the same conclusion holds with constants depending
on $\tau$. If both are $Q_0$, the defining functions coincide.

Use Lemma~\ref{geo:lem:orient} to orient the planes, and define
\begin{equation}\label{geo:eq:fdef}
 f(x)=\sum_i\varphi_i(x)h_{Q_i}(x)\quad(x\notin Z),
 \qquad f(x)=0\quad(x\in Z).
\end{equation}
The sum is locally finite off $Z$. Near $Z$ all active cubes satisfy
\eqref{geo:eq:association}, and $|h_{Q_i}(x)|\le C\rho(x)$.
Thus $f$ is continuous on $\Hn$ and smooth off $Z$.
All supports with $Q_i\ne Q_0$ lie in a fixed ball
\[
 D_0=B(x_{Q_0},L_0R),
\]
where we may take $L_0=4(C_d+1)$. Indeed, every nonroot center is
within $2\tau R$ of a subset of $Q_0$, and its support adds at most
$2\kappa\tau R$ to this distance. Hence
\begin{equation}\label{geo:eq:outside}
 f=h_{Q_0}\quad\hbox{on }D_0^c.
\end{equation}
We may increase $L_0$ once to leave a fixed margin around these supports.

\begin{lemma}\label{geo:lem:gluing}
There are fixed $a_0=\kappa/10$ and $C>0$ such that for each $x\notin Z$ a unit vector
$\nu(x)$ satisfies
\begin{equation}\label{geo:eq:gradientcontrol}
 |\nabla_H f(y)-\nu(x)|\le C\eps
 \qquad(y\in B(x,a_0\rho(x))).
\end{equation}
In particular $|\nabla_H f|\le2$ if $\eps$ is small. If $i$ is active
at $x$, then
\begin{equation}\label{geo:eq:valuecontrol}
 |f(x)-h_{Q_i}(x)|\le C\eps\rho(x).
\end{equation}
For $x\in D_0$, active cubes also satisfy
$\ell(Q_i)\asymp\rho(x)$ and $d_K(x,x_{Q_i})\le C\rho(x)$.
\end{lemma}
\begin{proof}
For an active index $j$, use $\sum_i\nabla_H\varphi_i=0$ to write
\begin{equation}\label{geo:eq:derivativeidentity}
 \nabla_H f
 =\sum_i\varphi_i\nu_{Q_i}
  +\sum_i(h_{Q_i}-h_{Q_j})\nabla_H\varphi_i.
\end{equation}
Neighbor comparison gives
$|\nu_{Q_i}-\nu_{Q_j}|\le C\eps$ and
$|h_{Q_i}-h_{Q_j}|\le C\eps\rho$ on the relevant supports.
Lemma~\ref{geo:lem:partition} and bounded overlap bound the second sum
by $C\eps$. They also prove \eqref{geo:eq:valuecontrol}.
For $y\in B(x,a_0\rho(x))$, the Lipschitz property of $\rho$ makes
all active scales comparable to $\rho(x)$. Their associated cubes
remain neighbors of any active cube at $x$, unless all are the root.
Thus the same fixed normal can be used throughout that ball.
The final assertions follow from \eqref{geo:eq:association}. When an
active cube is the root, $\rho(x)\gtrsim\tau R$ and $x\in D_0$,
which gives the same assertions with larger fixed constants.
\end{proof}

\subsubsection{Proximity to the original set and local surface measure}
Set $F=f^{-1}(0)$. It is closed, contains $Z$, and agrees with
$P_{Q_0}$ outside $D_0$. Lemmas~\ref{geo:lem:gluing} and
\ref{geo:lem:localgraph} give, with
$a=\min(a_0/4,a_g a_0/4,1/100)$ and $a_g$ the constant of
Lemma~\ref{geo:lem:localgraph},
\begin{equation}\label{geo:eq:localmeasure}
 \cH^s(F\cap B(x,r))\le Cr^s
 \qquad(x\in F\setminus Z,\ 0<r\le a\rho(x)).
\end{equation}
Lemma~\ref{geo:lem:globallip} gives
\begin{equation}\label{geo:eq:fgloballip}
 |f(p)-f(q)|\le2d_{CC}(p,q)\le2C_{\mathrm{met}}d_K(p,q).
\end{equation}

\begin{lemma}\label{geo:lem:proximity}
For $x\in F\cap D_0$,
\begin{equation}\label{geo:eq:proximity}
 \dist(x,E)\le C\eps\rho(x).
\end{equation}
Furthermore
\begin{equation}\label{geo:eq:slab}
 F\subset\{x:|h_{Q_0}(x)|\le C\eps R\}.
\end{equation}
\end{lemma}
\begin{proof}
For $x\in Z$ the first assertion is immediate. Otherwise choose an
active $i$. Since $f(x)=0$, \eqref{geo:eq:valuecontrol} implies
$|h_{Q_i}(x)|\le C\eps\rho(x)$.
The point $x'=x\exp(-h_{Q_i}(x)\nu_{Q_i})$ belongs to $P_{Q_i}$
and satisfies $d_K(x,x')\le C\eps\rho(x)$.
The last assertion of Lemma~\ref{geo:lem:gluing} places $x'$ in
$B(x_{Q_i},M\ell(Q_i))$, for our choice of $M$.
The second supremum in \eqref{geo:eq:flatdata} then gives
$\dist(x',E)\le\eps\ell(Q_i)\le C\eps\rho(x)$.
This proves \eqref{geo:eq:proximity}.
Since $E$ is closed and the ambient metric is proper, nearest
points in $E$ exist. Choose $z\in E$ with $d_K(z,x)\le C\eps R$.
For $x\in D_0$, the point $z$ lies in the root's enlarged ball, so
$|h_{Q_0}(z)|\le\eps R$. Apply \eqref{geo:eq:affine} to obtain
\eqref{geo:eq:slab} in $D_0$. Outside $D_0$ it follows from
\eqref{geo:eq:outside}.
\end{proof}

\subsubsection{The global upper ADR estimate}
Fix $x\in F$ and $r>0$. If $r\le a\rho(x)$, use
\eqref{geo:eq:localmeasure}. Otherwise
\begin{equation}\label{geo:eq:rhoinball}
 \rho(y)\le\rho(x)+r\le(1+a^{-1})r
 \quad(y\in B(x,r)).
\end{equation}
Fix $\eta>0$ so small that $5\eta<a$ and
$\eta(1+a^{-1})<1/10$. Apply the $5r$ covering selection to the balls
\[
 B(y,\eta\rho(y)),\qquad y\in(F\setminus Z)\cap D_0\cap B(x,r).
\]
It yields disjoint balls $B_i=B(y_i,r_i)$ with
$r_i=\eta\rho(y_i)$ whose fivefold dilations cover that set.
By \eqref{geo:eq:localmeasure},
\begin{equation}\label{geo:eq:pack1}
 \cH^s(F\cap5B_i)\le Cr_i^s.
\end{equation}
Choose $\eps$ so that the constant in \eqref{geo:eq:proximity} satisfies
$C\eps<\eta/8$. There is $z_i\in E$ with $d_K(y_i,z_i)<r_i/4$, and
\[
 B(z_i,r_i/4)\subset B_i.
\]
The lower ADR estimate for $E$ gives
\begin{equation}\label{geo:eq:pack2}
 \sum_i r_i^s
 \le C\sum_i\sigma_E(B(z_i,r_i/4))
 \le C\sigma_E(B(x,2r))\le Cr^s.
\end{equation}
For bounded $E$, the top-scale convention gives $R\le\diam E$.
Since $r_i=\eta\rho(y_i)\le\eta R$ and $\eta<1/10$, every
radius $r_i/4$ in the lower ADR estimate is strictly smaller than
$\diam E$.
Thus the disjoint ambient balls $B_i$ charge the measure of the
completion directly to $\sigma_E$. Combining
\eqref{geo:eq:pack1}--\eqref{geo:eq:pack2}, adding
$\cH^s(Z\cap B(x,r))\le\sigma_E(B(x,r))$, and using
$F\setminus D_0\subset P_{Q_0}$, we obtain
\begin{equation}\label{geo:eq:upperadrF}
 \cH^s(F\cap B(x,r))\le Cr^s.
\end{equation}
The estimate for arbitrary ambient centers follows by recentering a
ball that meets $F$.

\subsubsection{Quantitative separation at every scale}
We show that there is $c>0$ such that every $B(x,r)$ centered on $F$
contains $q_+,q_-$ with
\begin{equation}\label{geo:eq:signcorkscrew}
 f(q_+)>0>f(q_-),\qquad\dist(q_\pm,F)\ge cr.
\end{equation}
The sign of $f$ is constant on each component of $\Hn\setminus F$.
Hence $q_+$ and $q_-$ lie in different components, and
\eqref{geo:eq:signcorkscrew} proves Condition B.

\emph{Small scales.}
For $r\le a\rho(x)$, use the direction $\nu(x)$ in
Lemma~\ref{geo:lem:gluing} and put $q_\pm=x\exp(\pm r\nu(x)/2)$.
The segment lies in the ball of horizontal monotonicity and
$X_{\nu(x)}f\ge1/2$. Since $f(x)=0$,
\[
 f(q_+)\ge r/4,\qquad f(q_-)\le-r/4.
\]
Equation~\eqref{geo:eq:fgloballip} proves the distance bound in
\eqref{geo:eq:signcorkscrew}.

\emph{Intermediate scales.}
Choose a fixed $b>0$ as specified below and suppose
\begin{equation}\label{geo:eq:middle}
 a\rho(x)<r<bR.
\end{equation}
Require $b<a\tau/10$.
Then $\rho(x)<\tau R/10$, hence $\rho(x)=d_{\mathcal T}(x)$ and $x\in D_0$.
If $x\notin Z$, choose a cube as in \eqref{geo:eq:association} for $x$,
and take an ancestor if its scale is below $r$. If $x\in Z$, choose
an arbitrarily small cube with $\dist(x,Q')+\ell(Q')<r$ and take
the first ancestor of scale at least $r$. In both cases the resulting
cube $Q\in\mathcal T$ satisfies
\begin{equation}\label{geo:eq:middlecube}
 r\le\ell(Q)\le C_ar,\qquad d_K(x,x_Q)\le C_ar.
\end{equation}
For definiteness, the two bounds in \eqref{geo:eq:middlecube} hold with
\[
 C_a=10(1+C_d)(1+C_{\rho_0})/(a\rho_0).
\]
In obtaining \eqref{geo:eq:middlecube}, require also $b<(10C_a)^{-1}$;
then every required ancestor is available below $Q_0$.
By \eqref{geo:eq:proximity} and the unilateral part of
\eqref{geo:eq:flatdata}, there is an error constant $C_{\rm mid}$,
which may depend on the already fixed comparison parameters, such that
\begin{equation}\label{geo:eq:middleh}
 |h_Q(x)|\le C_{\rm mid}\eps r.
\end{equation}
Let $q_\pm=x\exp(\pm r\nu_Q/2)$. Then
\[
 |h_Q(q_\pm)\mp r/2|\le C_{\rm mid}\eps r.
\]
Enlarge $C_{\rm mid}$, with $C_a$ fixed, so that
$C_{\rm mid}\ge C_a$, and require $C_{\rm mid}\eps\le1/16$. If $z\in E$ and $d_K(z,q_\pm)<r/8$, then
$z\in B(x_Q,M\ell(Q))$, whereas
\[
 |h_Q(z)|\ge r/2-C_{\rm mid}\eps r-r/8\ge5r/16,
 \qquad |h_Q(z)|\le\eps\ell(Q)\le r/16,
\]
a contradiction. Consequently
\[
 d_{\mathcal T}(q_\pm)\ge\dist(q_\pm,E)\ge r/8.
\]
On the other hand,
$d_{\mathcal T}(q_\pm)\le d_{\mathcal T}(x)+r/2\le(a^{-1}+1/2)r$.
Choose, altogether,
\[
 0<b<\min\left\{\frac{a\tau}{10},\frac1{10C_a},
                   \frac{\tau}{4(a^{-1}+1/2)}\right\}.
\]
This gives $d_{\mathcal T}(q_\pm)<\tau R/2$.
Thus all cubes active at $q_\pm$ have scale comparable to $r$,
are close to $Q$, and are neighbors of $Q$ for the fixed $A,N$.
Using their consistent orientations and
\eqref{geo:eq:affinecomparison} in \eqref{geo:eq:fdef} yields
\[
 |f(q_\pm)-h_Q(q_\pm)|\le C_{\rm mid}\eps r,
\]
after increasing $C_{\rm mid}$ with $a,b$ fixed.
The restriction $C_{\rm mid}\eps\le1/16$ gives
$f(q_+)\ge r/4$ and $f(q_-)\le-r/4$.
Apply \eqref{geo:eq:fgloballip} again.

\emph{Large scales.}
Suppose $r\ge bR$. Let $C_s$ be the constant in
\eqref{geo:eq:slab} and choose $\eps$ with $C_s\eps<b/16$.
Put $q_\pm=x\exp(\pm r\nu_{Q_0}/2)$.
Since $|h_{Q_0}(x)|\le C_s\eps R$,
\[
 h_{Q_0}(q_+)\ge7r/16,\qquad
 h_{Q_0}(q_-)\le-7r/16.
\]
Equation~\eqref{geo:eq:slab} and the Lipschitz property of $h_{Q_0}$ give
$\dist(q_\pm,F)\ge3r/8$.
The halfspaces $\{h_{Q_0}>C_s\eps R\}$ and
$\{h_{Q_0}<-C_s\eps R\}$ are connected and contain no zero of $f$.
By \eqref{geo:eq:outside}, $f$ has respectively positive and negative
sign there. This proves \eqref{geo:eq:signcorkscrew} at large scales and
completes the proof of Condition B.

\subsubsection{Approximation on every cube of the tree}
Fix $Q\in\mathcal T$ and $x\in E\cap B(x_Q,K\ell(Q))$.
If $x\in Z$, then $x\in F$. Otherwise
\begin{equation}\label{geo:eq:rhoonQ}
 \rho(x)\le d_{\mathcal T}(x)\le(K+1)\ell(Q).
\end{equation}
For every active nonroot cube $Q_i$,
\eqref{geo:eq:association} places $x$ in its enlarged ball and gives
$|h_{Q_i}(x)|\le\eps\ell(Q_i)\le C\eps\rho(x)$.
For an active root cube, $\rho(x)\gtrsim\tau R$, while
$d_K(x,x_{Q_0})\le(K+C_d)R<M R$, so the same bound follows from
the root flatness. Hence
\begin{equation}\label{geo:eq:fxsmall}
 |f(x)|\le C_K\eps\rho(x).
\end{equation}
In $B(x,a_0\rho(x))$ the derivative along $\nu(x)$ is at least
$1/2$. Require $2C_K\eps<a_0/2$. Along the segment in direction
$-\operatorname{sgn}(f(x))\nu(x)$ of length $2|f(x)|$, the function
therefore reaches or crosses zero; if $f(x)=0$ there is nothing to prove.
The intermediate value theorem gives a zero at distance at most
$2|f(x)|$ from $x$. Combine \eqref{geo:eq:rhoonQ} and \eqref{geo:eq:fxsmall} to obtain
\eqref{geo:eq:completedapprox}. Equations~\eqref{geo:eq:upperadrF},
\eqref{geo:eq:signcorkscrew}, and \eqref{geo:eq:outside} prove
Proposition~\ref{geo:prop:completion}.

To finish, we collect the smallness conditions on $\eps$.
With the geometric constants $A,N,M,a,b,\eta$ fixed, let $C_{\rm cmp},C_{\rm gl},C_{\rm pr},C_{\rm mid},C_s,C_K\ge1$
bound, respectively, plane comparison, the gluing errors, proximity,
all intermediate-scale errors, the slab thickness, and
\eqref{geo:eq:fxsmall}. They are independent of the tree and of
$\eps\in(0,1)$ in the preceding estimates. Choose
\begin{equation}\label{geo:eq:epschoice}
0<\eps_*<\min\left\{
\begin{gathered}
1,\ (16N C_{\rm cmp})^{-1},\ (4C_{\rm gl})^{-1},\\
\eta/(16C_{\rm pr}),\ (32C_{\rm mid})^{-1},\\
b/(32C_s),\ a_0/(8C_K)
\end{gathered}\right\}.
\end{equation}
This choice gives all the orientation, gradient, packing, and sign
bounds used in the construction, and completes the proof.\qed

\subsection{UR and CAD}
\label{sec:excks}
Set $E=\partial\Omega$, where $\Omega$ is a 1-sided
chord-arc domain. Following the geometric argument in
\cite{AHMNT}, we show that a sufficiently flat boundary ball has
an exterior corkscrew. BWGL then supplies such a ball at a controlled
scale inside every boundary ball.

\begin{proposition}\label{geo:prop:ur-cad}
Let $n\ge2$ and let $\Omega\subsetneq\Hn$ be a 1-sided chord-arc
domain. The following are quantitatively equivalent:
\begin{enumerate}
\item[(i)] $\partial\Omega$ is UR;

\item[(ii)] $\partial\Omega$ satisfies $\mathrm{BWGL}_v$;

\item[(iii)] $\Omega$ is a chord-arc domain.
\end{enumerate}
\end{proposition}

The implication \textup{(i)}$\Rightarrow$\textup{(ii)} is the
forward direction of Theorem~\ref{thm:URBWGL}. For
\textup{(ii)}$\Rightarrow$\textup{(iii)}, we use the following lemma;
the remaining implication follows from the Semmes-surface theorem.
Thus the proof of this proposition is independent of the
BWGL-to-UR construction in Section~\ref{geo:sec:mainproof}.

\begin{lemma}\label{geo:lem:flat-exterior}
Let $C_U$ be the CC-uniform constant in
Proposition~\ref{prop:geometry-equivalence}, and put
$C_{\rm met}=\sqrt\pi$. Fix
\begin{equation}\label{geo:eq:flat-parameters}
 M\ge4+4C_U,\qquad
 0<\varepsilon_f<\min\{1/8,(2C_{\rm met}C_U)^{-1}\}.
\end{equation}
If $x\in E$, $r>0$, and a vertical plane $P$ satisfy
\begin{equation}\label{geo:eq:flat-domain-ball}
 \sup_{E\cap B(x,Mr)}d_K(\cdot,P)
 +\sup_{P\cap B(x,Mr)}d_K(\cdot,E)\le\varepsilon_f r,
\end{equation}
then some $Y$ satisfies
$B(Y,r/4)\subset B(x,2r)\setminus\overline\Omega$.
\end{lemma}

\begin{proof}
Write $P=\{h=0\}$, with $h(z,t)=\langle z,\nu\rangle-a$ and
$|\nu|=1$. By \eqref{geo:eq:affine},
$p=x\exp(-h(x)\nu)\in P$ and $d_K(x,p)\le\varepsilon_fr$.
Put $Y_\pm=p\exp(\pm r\nu)$ and $B_\pm=B(Y_\pm,r/4)$.
Since $d_K(x,p)\le\varepsilon_f r$ and $\varepsilon_f<1/8$,
both balls lie in $B(x,2r)$. Moreover, for $Z\in B_\pm$,
\[
 |h(Z)|\ge |h(Y_\pm)|-|h(Z)-h(Y_\pm)|>3r/4.
\]
The first term in \eqref{geo:eq:flat-domain-ball} gives
$B_\pm\cap E=\varnothing$. Each ball is connected and disjoint from $\partial\Omega$;
it is therefore contained either in $\Omega$ or in
$\Hn\setminus\overline\Omega$. Suppose that both balls are
contained in $\Omega$. Join their centers by a CC-uniform curve
$\gamma:[0,\ell]\to\Omega$, parametrized by CC arclength.
The centers lie on one horizontal line at CC distance $2r$, so
\[
 \ell\le2C_Ur,\qquad
 d_{CC}(\gamma(t),E)\ge C_U^{-1}\min\{t,\ell-t\}.
\]
Some $Z=\gamma(t_0)$ lies in $P$, because $h(Y_\pm)=\pm r$.
The identity $|\nabla_Hh|=1$ gives $t_0\ge r$ and $\ell-t_0\ge r$.
Consequently \eqref{geo:metric-comparison} yields
\[
 d_K(Z,E)\ge C_{\rm met}^{-1}d_{CC}(Z,E)
 \ge(C_{\rm met}C_U)^{-1}r.
\]
On the other hand, $d_K\le d_{CC}$ gives
$d_K(x,Z)\le(1+\varepsilon_f+2C_U)r<Mr$.
The second term of \eqref{geo:eq:flat-domain-ball} gives
$d_K(Z,E)\le\varepsilon_fr$, a contradiction.
At least one of $B_+,B_-$ is therefore exterior.
\end{proof}

\begin{proof}[Proof of Proposition~\ref{geo:prop:ur-cad},
\textup{(ii)}$\Rightarrow$\textup{(iii)}]
Fix $M,\varepsilon_f$ as in \eqref{geo:eq:flat-parameters}.
Lemma~\ref{geo:lem:bad} supplies $C_b<\infty$ such that
\begin{equation}\label{geo:eq:domain-bad-packing}
 \sum_{\substack{Q\subset S\\
 b\beta_{v,E}(x_Q,M\ell(Q))>\varepsilon_f/(2M)}}
 \sigma_E(Q)\le C_b\sigma_E(S)\qquad(S\in\cD(E)).
\end{equation}
Fix an integer $N>C_b$. We claim that every $S$ has a descendant
$Q$ among its first $N+1$ generations, including $S$, such that
\begin{equation}\label{geo:eq:good-descendant}
 \rho_0^N\ell(S)\le\ell(Q)\le\ell(S),\qquad
 b\beta_{v,E}(x_Q,M\ell(Q))\le\varepsilon_f/(2M).
\end{equation}
Otherwise all cubes in these generations occur in
\eqref{geo:eq:domain-bad-packing}. Since each generation partitions
$S$, their total measure is $(N+1)\sigma_E(S)>C_b\sigma_E(S)$.

Fix $q\in E$ and $0<R<\diam E$. Choose the cube $S$ containing
$q$ at a generation with
\[
 \frac{\rho_0R}{8(C_d+1)}<\ell(S)\le\frac{R}{8(C_d+1)}.
\]
Such a cube exists for every $q$ under the exact partition
convention of Section~\ref{sec:pre}. For
$Q\subset S$ we have $d_K(q,x_Q)\le2C_d\ell(S)<R/4$.
Choose $Q$ as in \eqref{geo:eq:good-descendant}. The infimum in
\eqref{geo:eq:bbeta} supplies a vertical plane with bilateral error
less than $\varepsilon_f\ell(Q)$ in $B(x_Q,M\ell(Q))$; the factor
$2$ in the threshold leaves this margin.
Lemma~\ref{geo:lem:flat-exterior} gives
\[
 B(Y,\ell(Q)/4)\subset
 B(x_Q,2\ell(Q))\setminus\overline\Omega
 \subset B(q,R)\setminus\overline\Omega,
 \qquad
 \frac{\ell(Q)}4>\frac{\rho_0^{N+1}}{32(C_d+1)}R.
\]
This proves the exterior corkscrew condition with
$c_{\mathrm{ext}}=\rho_0^{N+1}/(32(C_d+1))$.
The chosen scale of $S$ is below $\diam E$, and
Lemma~\ref{geo:lem:bad} includes the bounded top-scale case.
\end{proof}

\begin{proof}[Proof of Proposition~\ref{geo:prop:ur-cad},
\textup{(iii)}$\Rightarrow$\textup{(i)}]
Fix $q\in E$ and $0<R<\diam E$. The interior condition applies
because $\diam E\le\diam\Omega$. Together with the exterior
condition it supplies $X_+\in\Omega\cap B(q,R)$ and
$X_-\in B(q,R)\setminus\overline\Omega$ with
\[
 d_K(X_\pm,E)\ge cR,
 \qquad c=\min\{c_{\mathrm{in}},c_{\mathrm{ext}}\}.
\]
Since $\Omega$ is a connected component of $\Hn\setminus E$,
the points $X_+$ and $X_-$ belong to different components of that
complement. This proves Condition B. The upper ADR estimate holds
for all ambient balls by the observation following
\eqref{geo:eq:adr}, so $E$ is a Semmes surface.

Theorem~\ref{geo:thm:for}, that is,
\cite[Theorem~1.8 and Corollary~1.12]{FOR}, gives
$E\in\BP(\iLG(L))$ quantitatively. To pass from the closed balls in that reference to our open balls,
apply its conclusion at radius $R/2$. The resulting graph patch
lies in $B(q,R)$ and has measure at least $c'(R/2)^s$.
The metric and cone conventions agree quantitatively, as explained
in Section~\ref{fw:sec:geometry}.
Every entire graph in $\iLG(L)$ itself belongs to $\BP(\iLG(L))$,
by its uniform lower ADR bound. Hence
\[
 E\in\BP(\iLG(L))\subset\BP^2(\iLG(L)),
\]
which is the required UR condition.
\end{proof}

\section{$A_{\infty}$ property implies CAD}\label{sec:AiCAD}
The goal of this section is to show the following result. 

\begin{theorem}\label{thm:AiCAD}
Let $\Omega \subset \Hn$, $n \ge 2$, be 1-sided chord-arc domain, and let $L=-\div_H(A \nabla_H)$ be a real uniformly elliptic operator satisfying the DKP condition. If $\w_L \in A_{\infty}(\sigma)$, then $\Omega$ satisfies the exterior corkscrew condition. 
\end{theorem}

\subsection{The constant-coefficient obstruction}\label{sec:rigidity}

Let $C$ be a constant real matrix satisfying
\begin{equation}\label{rig:constant-class}
 \langle C\xi,\xi\rangle\ge\lambda|\xi|^2,
 \qquad \|C\|_{\mathrm{op}}\le\Lambda.
\end{equation}
Write $S=(C+C^\top)/2$ and $K=(C-C^\top)/2$. Thus
$\lambda I\le S\le\Lambda I$ and $\|K\|_{\mathrm{op}}\le\Lambda$.
Set
\[
 \Delta_S=\sum_{i,j=1}^{2n}S_{ij}X_iX_j,
 \qquad
 \Gamma_S(v)=\langle S\nabla_Hv,\nabla_Hv\rangle,
 \qquad
 c_K=\frac12\sum_{i,j=1}^{2n}K_{ij}J_{ij}.
\]
The sign of the central term follows from the convention
$[X_i,X_j]=-J_{ij}T$:
\begin{equation}\label{rig:constant-operator}
 \begin{aligned}
 \mathcal P_Cv:=\divH(C\nabla_Hv)
 =\Delta_Sv+\frac12\sum_{i,j=1}^{2n}K_{ij}[X_i,X_j]v
 =\Delta_Sv-c_KTv,
 \end{aligned}
\end{equation}
where $|c_K|\le n\Lambda$. 
The skew part can therefore contribute a central derivative even for
constant coefficients. Both terms have homogeneous order two: if
$F_{q,r}(x)=q\delta_rx$, then
\begin{equation}\label{rig:operator-scaling}
 \mathcal P_C(v\circ F_{q,r})
 =r^2(\mathcal P_Cv)\circ F_{q,r}.
\end{equation}
Thus left translations and Heisenberg dilations preserve the matrix
$C$. The weak maximum principle and the interior Harnack inequality
for $-\mathcal P_C$ hold uniformly over this class: the symmetric
part controls the energy, and the full form has bound $\Lambda$.
We work with this divergence-form operator throughout.

We will use the following consequence of uniformity. For a closed
set $F$, write $D=\Hn\setminus F$ and $\delta_F=\dist(\cdot,F)$.
We say that $D$ has \emph{quantitative connectivity away from $F$} if, for every
$M\ge1$ and $\varepsilon>0$, there are $C_{\mathrm{conn}}\ge1$ and $c>0$ such that
\begin{equation}\label{rig:connectivity}
 \begin{gathered}
 q\in F,\quad r>0,\quad
 Z^\pm\in D\cap B(q,Mr),\quad \delta_F(Z^\pm)\ge\varepsilon r
 \\
 \Longrightarrow\quad
 \exists E\subset D\cap B(q,C_{\mathrm{conn}}r)\text{ compact and connected},
 \\
 Z^\pm\in E,\qquad \dist(E,F)\ge cr.
 \end{gathered}
\end{equation}
Uniform domains in Definition~\ref{def:CAD} satisfy this
property by Proposition~\ref{prop:geometry-equivalence} and
Lemma~\ref{lem:localized-chains}. In fact, the CC curve has length
at most $C_Mr$, lies in $B_K(q,C_Mr)$, and has Kor\'anyi boundary
distance at least $c\varepsilon r$ by \eqref{eq:uniform-curve-depth}.
In Lemma~\ref{cmp:domain-limit} we pass this property to the limit
by taking Hausdorff limits of the compact curve images.

\begin{lemma}\label{rig:tangent}
Let $F\subset\Hn$ be nonempty, closed, and Haar-null. There exist
$a\notin F$, $R>0$, and $p\in F$ such that
\[
 B=B(a,R)\subset\Hn\setminus F,\qquad p\in\partial B,
 \qquad \nabla_H\rho_B(p)\ne0,
\]
where $\rho_B$ is any smooth defining function for the Kor\'anyi sphere
$\partial B$ near $p$.
\end{lemma}
\begin{proof}
Set $d_F(X)=d_K(X,F)$. By
\eqref{geo:distance-horizontal-lipschitz}, this Kor\'anyi distance
function is globally 1-Lipschitz for $d_{CC}$.
It is locally Euclidean Lipschitz off $F$: on a compact subset of its
complement, nearest points in $F$ remain in a fixed compact set, and the
functions $X\mapsto d_K(X,Y)$ have uniformly bounded Euclidean derivatives
when their poles $Y$ are separated from that compact subset.

The horizontal weak gradient of $d_F$ cannot vanish almost everywhere.
Otherwise every $X_jd_F$ would vanish as a distribution. Commuting a
horizontal pair gives $Td_F=0$, and then the formulas for $X_j$ give all
Euclidean distributional derivatives equal to zero. This would make $d_F$
constant, whereas it vanishes on the nonempty set $F$ and is positive
somewhere else. Here the weak horizontal derivatives exist globally because
$d_F$ is $d_{CC}$-Lipschitz.

Since $F$ is Haar-null, choose a Euclidean differentiability point
$a\notin F$ with $|\nabla_Hd_F(a)|>0$. Properness gives a nearest point
$p\in F$, and put $R=d_K(a,p)$. The smooth function $X\mapsto d_K(X,p)$
touches $d_F$ from above at $a$, so their horizontal gradients agree there.
For the gauge fixed in Section~\ref{sec:pre}, direct differentiation
gives
\begin{equation}\label{rig:gauge-gradient}
 |\nabla_HN(z,t)|=\frac{|z|}{N(z,t)}\qquad ((z,t)\ne0).
\end{equation}
Consequently $z_a\ne z_p$. Applying \eqref{rig:gauge-gradient} to
$X\mapsto N(a^{-1}X)-R$ at $p$ shows that this contact point is
noncharacteristic. The open ball $B(a,R)$ misses $F$ by construction.
\end{proof}

The next lemma is a boundary lower bound uniform over
\eqref{rig:constant-class}. Its sub-Laplacian counterpart is
\cite[Theorem~1.2]{GP}. The barrier argument below also treats the
central term in \eqref{rig:constant-operator}.

\begin{lemma}\label{rig:patch}
Fix a Kor\'anyi ball $B$, a noncharacteristic point $p\in\partial B$, and
the inward horizontal unit normal $\nu$ at $p$. Set
$A_t=p\exp(t\nu)$. Fix $0<a_0<b_0<\infty$ and $\eta>0$ sufficiently small
relative to $a_0$. There are $r_0,c_0,c_1>0$ with the following property.
Suppose $0<r<r_0$, $q_r\in\partial B$, and
\[
 a_0r\le d_K(q_r,p)\le b_0r.
\]
Let $0\le\varphi_r\le1$ be continuous on $\partial B$, equal to one on
$\partial B\cap B(q_r,\eta r/2)$, and supported in
$\partial B\cap B(q_r,\eta r)$. Its bounded Perron extension $h_r$ for
$\mathcal P_C$ satisfies
\begin{equation}\label{rig:patch-lower}
 h_r(A_t)\ge c_1 t/r \qquad(0<t<c_0r).
\end{equation}
\end{lemma}

\begin{proof}
Choose a smooth defining function $\rho$ positive in $B$ near $p$.
We first normalize the geometry. Euclidean norms and balls are used
only in the local smooth barrier construction below; boundary distances
and the domain conditions continue to be measured by $d_K$.
For $q\in\partial B$ near $p$, the rescaled defining functions
\[
 \rho_{q,s}(x)=s^{-1}\rho(q\delta_sx),\qquad q\in\partial B\text{ near }p,
\]
have uniformly bounded Euclidean $C^2$ norms on each fixed coordinate ball
as $s\downarrow0$. Their linear limits are
$\sum_j(X_j\rho)(q)z_j$. Indeed, horizontal first derivatives have scale
one, a first central derivative has an extra factor $s$, and the
Euclidean second derivatives have factors $s$, $s^2$, or $s^3$.
Shrinking the neighborhood of $p$ preserves a positive lower bound for
$|\nabla_H\rho|$. The implicit function theorem therefore gives uniform
local graph bounds for all these rescaled domains. Their inward Euclidean
unit normals $\mathbf n$ at the origin have horizontal projection of
length at least a fixed $\kappa>0$.

In one such normalized chart, write the domain as
\[
 x\cdot\mathbf n>g(x'),\qquad g(0)=0,\quad Dg(0)=0,
 \quad |g(x')|\le K_g|x'|^2,
\]
where $x'$ denotes the Euclidean tangential coordinates. Choose a fixed
$a>0$ smaller than the chart radius and satisfying $aK_g\le1/8$, and then
$0<\epsilon<1/10$ sufficiently small. Within the cap $|x|<\epsilon a$, the Euclidean balls of radius $a$
centered at $a\mathbf n$ and $-a\mathbf n$ are, respectively,
interior and exterior tangent balls. All subsequent comparisons are
restricted to this cap.

Put $\phi_\pm(x)=|x\mp a\mathbf n|^2$. The coefficients of the horizontal
fields, and their first derivatives, are uniformly bounded in the chart.
At the origin, $|\nabla_H\phi_\pm|=2a|\mathbf n_H|$. Decreasing $\epsilon$
if necessary therefore gives, throughout the cap,
\begin{equation}\label{rig:barrier-derivatives}
 \Gamma_S(\phi_\pm)\ge c\lambda a^2\kappa^2,
 \qquad |\mathcal P_C\phi_\pm|\le C_b\Lambda.
\end{equation}
Here $\mathcal P_C\phi_\pm=\Delta_S\phi_\pm-c_KT\phi_\pm$;
the last bound uses $|c_K|\le n\Lambda$ and the uniform Euclidean
first-derivative bounds for $\phi_\pm$. Choose
\[
 \mu\ge\frac{C_b\Lambda}{c\lambda a^2\kappa^2},
\]
where $c,C_b$ are the constants in \eqref{rig:barrier-derivatives}.
Then $\mu\Gamma_S(\phi_\pm)\ge|\mathcal P_C\phi_\pm|$ throughout
the cap, uniformly in $C$. The chain rule reads
\[
 \mathcal P_C(e^{-\mu\phi})
 =e^{-\mu\phi}\bigl(\mu^2\Gamma_S(\phi)-\mu\mathcal P_C\phi\bigr).
\]
It follows that
\begin{align}
 w(x)&=1-\exp\{-\mu(\phi_-(x)-a^2)\},
       &\mathcal P_Cw&\le0,\label{rig:outer-barrier}\\
 b(x)&=\exp\{-\mu\phi_+(x)\}-\exp\{-\mu a^2\},
       &\mathcal P_Cb&\ge0.\label{rig:inner-barrier}
\end{align}

The exterior barrier $w$ is nonnegative on the local domain and vanishes
at the origin. On its artificial side $|x|=\epsilon a$, the graph bound
and the choice $aK_g\le1/8$ give
\[
 \phi_-(x)-a^2
 =|x|^2+2a\,x\cdot\mathbf n
 \ge |x|^2-2aK_g|x'|^2
 \ge\tfrac34\epsilon^2a^2.
\]

Thus $w\ge c_*>0$ there, with $c_*$ fixed. Comparison with $w/c_*$ proves
boundary regularity at the origin and, more quantitatively, the following
fact: if $0\le h\le1$ is harmonic and has boundary values one on the true
boundary portion of this cap, then
\begin{equation}\label{rig:patch-near-one}
 1-h(x)\le w(x)/c_*
 \quad\text{in the local domain.}
\end{equation}
For Perron solutions, paste the barrier with the constant one outside
the cap and apply comparison. This local construction also applies
when the ball has characteristic points elsewhere.
In particular, along the inward horizontal normal, $w(x)\le C_bs$ at
horizontal distance $s$ from the origin. A fixed sufficiently small
$s>0$ in \eqref{rig:patch-near-one} gives $h\ge1/2$ at an interior point
whose boundary distance is comparable to $s$.

Apply this construction at $q_r$, using scale $\eta r$ and a cap small
enough to lie in the region where $\varphi_r=1$. We obtain $Y_r\in B$ with
\[
 d_K(Y_r,q_r)\le C_y\eta r,
 \qquad d_K(Y_r,\partial B)\ge c\eta r,
 \qquad h_r(Y_r)\ge\tfrac12.
\]
The local graph bounds also give
\begin{equation}\label{rig:normal-depth}
 A_s\in B,\qquad d_K(A_s,p)=s,
 \qquad d_K(A_s,\partial B)\asymp s\quad(0<s<s_0).
\end{equation}
For the lower distance estimate, Taylor expansion along the inward
horizontal normal gives $\rho(A_s)\ge cs$. A nearest boundary point
$Q_s$ satisfies $d_K(A_s,Q_s)\le d_K(A_s,p)=s$ and remains in the
fixed chart for small $s$. The short horizontal path $\gamma$ from
$A_s$ to $Q_s$ supplied by Lemma~\ref{geo:koranyi-paths} stays in
that chart. Since $|\nabla_H\rho|\le L$ there,
\[
 cs\le|\rho(A_s)-\rho(Q_s)|
 \le L\ell_{CC}(\gamma)
 \le LC_{\mathrm{met}}d_K(A_s,Q_s).
\]
This proves the Kor\'anyi lower boundary-distance bound; the upper
bound follows from $p\in\partial B$.

To propagate this lower bound, we need Harnack chains uniform in $r$.
In the chart centered at $p$ and rescaled by $r$, the domain converges
locally in $C^1$ to a vertical half-space. After a unitary rotation write that
half-space as $\{x_1>0\}$. The normalized points under consideration
lie in a fixed bounded set and satisfy $x_1\ge d_0>0$. Such points can
be connected by horizontal paths in a fixed compact subset of
$\{x_1\ge d_0/2\}$: first move in the $X_1$ direction to a common
level, join the lifted points, and reverse the normal segment at the
second endpoint. For the middle part of the path, adjust the horizontal coordinates
other than $x_1$, keeping $x_1$ fixed. Correct the remaining central displacement
$\tau$ by the commutator path in the $X_3,X_4$ directions. Indeed,
$[X_3,X_4]=T$, and the group law gives
\[
 \exp(\alpha X_3)\exp(\beta X_4)\exp(-\alpha X_3)\exp(-\beta X_4)=\exp(\alpha\beta T).
\]
For $\alpha=\sqrt{|\tau|}$ and
$\beta=\operatorname{sgn}(\tau)\sqrt{|\tau|}$, this path has horizontal
length $2|\alpha|+2|\beta|=4\sqrt{|\tau|}$ and preserves $x_1$; see also
\cite{FS}. The hypothesis $n\ge2$ supplies this horizontal pair.

The bounds on the endpoint coordinates give a uniform bound $L_0$
on the CC length and a fixed compact set containing all these paths.
For sufficiently small $r$, the paths lie in the normalized domain
$D_r=\delta_{1/r}(p^{-1}B)$ and satisfy
$d_K(Z,\partial D_r)\ge d_1>0$. Fix an interior Harnack enlargement
factor $\tau_H\ge2$ and put $\rho_*=d_1/(4\tau_H)$.
Sample each path at successive CC arclength increments $\rho_*/2$,
with a possibly shorter final increment. The balls
$B_j^{CC}=B_{CC}(Z_j,\rho_*)$ form a chain, and
\[
 N_H\le2 + 2L_0/\rho_*,\qquad
 d_K(W,\partial D_r)\ge 3d_1/4, 
 \quad W\in\bigcup_j\tau_HB_j^{CC}.
\]
The depth bound follows from $d_K\le d_{CC}$ and
\eqref{geo:distance-horizontal-lipschitz}. Thus all Harnack
enlargements are contained in $D_r$. Left translation and dilation
back to the original scale give CC balls whose Harnack enlargements
have Kor\'anyi boundary distance at least $3d_1r/4$. If $C_H$ is the uniform interior Harnack
constant from Proposition~\ref{prop:boundary-package}, iteration along
this chain and $h_r(Y_r)\ge1/2$ yield
\begin{equation}\label{rig:reference-positive}
 h_r(A_r)\ge C_H^{-N_H}h_r(Y_r)
 \ge\tfrac12 C_H^{-N_H}=:c_2>0.
\end{equation}

Finally apply the interior barrier at $p$, normalized at scale $r$. Its
comparison region is the lens
\[
 U=B_E(a\mathbf n,a)\cap\{|x|<\epsilon a\}.
\]
Here $B_E$ denotes a Euclidean ball.
On the Euclidean-sphere portion of $\partial U$, $b=0$. On the artificial
side, $|x|=\epsilon a$ and $|x-a\mathbf n|\le a$ imply
$x\cdot\mathbf n\ge\epsilon^2a/2$. Hence the graph bound gives
\[
 x\cdot\mathbf n-g(x')\ge\epsilon^2a/4.
\]
Thus the artificial side is a compact subset of the normalized domain
at a fixed positive boundary distance. The Harnack chains just
constructed and \eqref{rig:reference-positive} give
$h_r\ge c_3>0$ on that side. Choose a fixed small $c_4>0$ so that
$c_4b\le h_r$ there. Since $\mathcal P_Cb\ge0$, comparison gives
$h_r\ge c_4b$ in $U$; at the contact point both boundary data are zero,
because the support of $\varphi_r$ stays away from $p$.
Along the inward horizontal normal, $b(0)=0$ and
\[
 \left.\frac{d}{ds}b(\exp(s\nu))\right|_{s=0}
 =2\mu a(\mathbf n_H\cdot\nu)e^{-\mu a^2}
 =2\mu a|\mathbf n_H|e^{-\mu a^2}>0.
\]
Thus $b(\exp(s\nu))\ge c_5s$ for $0<s<c_6$.

Putting $s=t/r$ proves \eqref{rig:patch-lower}.
\end{proof}

\begin{proposition}\label{prop:pcu}
Let $F\subset\Hn$ be nonempty, closed, and globally
$(\Q-1)$-ADR, and let $C$ satisfy \eqref{rig:constant-class}.
Suppose its entire complement $D=\Hn\setminus F$ satisfies
\eqref{rig:connectivity}. There is no continuous function
$u:\Hn\to[0,\infty)$ such that, for fixed $0<c_u\le C_u<\infty$,
\begin{equation}\label{rig:global-model}
 u=0\text{ on }F,\qquad \mathcal P_Cu=0\text{ in }D,
 \qquad c_u\delta_F\le u\le C_u\delta_F\text{ in }D.
\end{equation}
\end{proposition}
\begin{proof}
The ADR assumption makes $F$ Haar-null. Lemma~\ref{rig:tangent} supplies
a ball $B\subset D$ and a noncharacteristic contact point
$p\in F\cap\partial B$. Fix these once and for all. Constants in the
remainder of the proof may depend on this ball and point, but not on the
small scales or their number.

The local noncharacteristic geometry provides, for every sufficiently
small $r>0$, balls $B_r^+$ and $B_r^-$ of radius $c r$ inside
$B(p,C_g r)$, respectively contained in $B$ and in
$\Hn\setminus\overline B$. Their concentric half-balls have boundary
distance from $\partial B$ at least $c'r$. To select an exterior endpoint
which is also quantitatively separated from $F$, use the ADR tubular
estimate
\begin{equation}\label{rig:tube}
 \big|\{X:\delta_F(X)<\varepsilon r\}\cap B(p,C_g r)\big|
 \le C'\varepsilon r^{\Q}\qquad(0<\varepsilon<1).
\end{equation}
Indeed, the two ADR bounds show that a maximal $\varepsilon r$-separated
subset of $F\cap B(p,(C_g+1)r)$ has at most
$C''\varepsilon^{-(\Q-1)}$ points. Balls of radius $3\varepsilon r$
about these points cover the indicated tube, proving \eqref{rig:tube}.

Let $Z_r^+$ be the center of $B_r^+$. Then $\delta_F(Z_r^+)\ge cr$.
Choose $\varepsilon>0$ small enough that the right-hand side of
\eqref{rig:tube} is less than the volume of the concentric half-ball
of $B_r^-$. That half-ball then contains a point $Z_r^-$ with
$\delta_F(Z_r^-)\ge\varepsilon r$. Since $D=\Hn\setminus F$, both
$Z_r^+$ and $Z_r^-$ belong to $D$.
Apply \eqref{rig:connectivity} to these two endpoints. The resulting
connected set crosses $\partial B$ at some $q_r$ and gives constants
$a_1,b_1>0$, independent of $r$, such that
\begin{equation}\label{rig:crossing}
 a_1r\le d_K(q_r,p)\le b_1r,
 \qquad \delta_F(q_r)\ge a_1r.
\end{equation}
The lower bound for $d_K(q_r,p)$ follows from $p\in F$.

Fix $0<\eta<a_1/4$. The surface patches
$S_r=\partial B\cap B(q_r,\eta r)$ then satisfy
\begin{equation}\label{rig:positive-patches}
 u\ge c_7r\text{ on }S_r,
 \qquad S_r\subset\{X:a_2r<d_K(X,p)<b_2r\},
\end{equation}
where all constants are fixed. Choose $0\le\varphi_r\le1$ continuous,
equal to one on the concentric half-patch and supported in $S_r$, and
let $h_r$ be its Perron extension in $B$. Lemma~\ref{rig:patch} gives
\[
 h_r(A_t)\ge c_8t/r\qquad(0<t<c_9r).
\]

Choose $M>2b_2/a_2$, a sufficiently small $r_*>0$, and put
$r_j=r_*M^{-j}$ for $j\ge1$. The annular containments in
\eqref{rig:positive-patches} make the supports of $\varphi_{r_j}$ pairwise
disjoint. For every finite integer $N$, therefore,
\[
 u\ge c_7\sum_{j=1}^N r_j\varphi_{r_j}\quad\text{on }\partial B.
\]
The function $u$ is harmonic in $B$ and continuous on its closure.
Linearity and comparison for Perron solutions yield
\begin{equation}\label{rig:finite-sum}
 u(A_t)\ge c_7\sum_{j=1}^N r_jh_{r_j}(A_t)
 \ge c_7c_8Nt\qquad(0<t<c_9r_N).
\end{equation}
On the other hand, \eqref{rig:global-model} and $p\in F$ give
$u(A_t)\le C_u\delta_F(A_t)\le C_ut$. First choose
$N>C_u/(c_7c_8)$ and then any $0<t<c_9r_N$. This contradicts
\eqref{rig:finite-sum} and proves the proposition.
\end{proof}

\subsection{Simultaneous density}\label{blk:section}

We combine the density stopping argument of
\cite[Section~3.2]{CHMT} with coefficient-energy packing. The aim
is to find a complete finite block on which both quantities are
controlled. Proposition~\ref{blk:complete-block} gives an explicit
bound for the depth at which such a block occurs.

Write $\mathfrak d=\Q-1$. All constants in this section depend only on the
structural data in Proposition~\ref{thm:AiCAD}, unless an additional dependence
is displayed. We use $L_A=-\operatorname{div}_H(A\nabla_H)$, and write
$\delta(X)=\dist(X,\partial\Omega)$. The coefficient energy measure and
its Carleson bound are denoted by
\begin{equation}\label{blk:coefficient-measure}
 d\mathfrak m_A=\delta|\nabla_H A|^2\,dX,
 \qquad
 \mathfrak m_A(B(q,s)\cap\Omega)\le \mathcal K s^{\mathfrak d},
 \qquad 0<s<\diam(\partial\Omega).
\end{equation}
The compactness argument uses the local horizontal Sobolev regularity
of $A$ and the integrated bound \eqref{blk:coefficient-measure}.
The pointwise DKP bound is not needed in this step.

Let $\mathscr D$ be an ADR dyadic system on $E=\partial\Omega$, with
scale parameter $\rho\in(0,1)$. We set $\ell(Q)=\rho^k$ for a cube of
generation $k$, after fixing an initial scale. There are constants
$c_D,C_D>0$ and $\kappa\in(0,1)$ such that
\begin{equation}\label{blk:dyadic-properties}
 E\cap B(q_Q,c_D\ell(Q))\subset Q
 \subset E\cap B(q_Q,C_D\ell(Q)),
 \qquad \sigma(Q')\ge\kappa\sigma(Q)
\end{equation}
whenever $Q'$ is a child of $Q$. We fix nested Borel representatives of the dyadic cubes as in
Section~\ref{sec:pre}. These boundaries have
$\sigma$-measure zero, and also have measure zero for the normalized
elliptic measures used below.

We assign every sufficiently small Whitney region to a boundary cube.
This will give coefficient control on all compact subsets of the
rescaled limit. Take a Whitney covering $\mathscr W$ of $\Omega$,
with fixed enlargements
$I^*$ satisfying
\begin{equation}\label{blk:whitney-properties}
 \delta(X)\asymp\ell(I)\quad(X\in I^*),\qquad
 I^*\Subset\Omega,\qquad
 \sum_{I\in\mathscr W}{\bf1}_{I^*}\le C_W.
\end{equation}
The covering can equally well be implemented with Whitney balls.
Fix a sufficiently small structural constant $c_{\rm ad}>0$, and call
$I$ admissible if $\ell(I)\le c_{\rm ad}\diam(E)$; this restriction is
vacuous when $E$ is unbounded. For each admissible $I$, choose a
boundary point $\xi_I$ at distance $O(\ell(I))$ from $I$, and assign
$I$ to a dyadic cube $Q_I$ containing $\xi_I$ with
$\ell(Q_I)\asymp\ell(I)$. The choice of $c_{\rm ad}$ ensures that this
is an available boundary scale. Define
\begin{equation}\label{blk:alpha-definition}
 \alpha_Q:=\frac1{\sigma(Q)}
 \sum_{\substack{I\in\mathscr W\text{ admissible}\\Q_I=Q}}
 \int_{I^*} |\nabla_H A|^2 \delta \, dX.
\end{equation}
The sum includes every admissible Whitney region assigned to $Q$.
Fix a structural constant $C_*>1$ large enough that all Whitney
enlargements assigned to subcubes of $R$ lie in
$B(q_R,C_*\ell(R))$. In the coefficient packing and block arguments,
increase $C_*$ if necessary so that these roots also satisfy the
small-scale restrictions in Proposition~\ref{prop:boundary-package}.
We use only roots satisfying
\begin{equation}\label{blk:admissible-root}
 C_*\ell(R)<\diam(E).
\end{equation}

\begin{lemma}\label{blk:energy-packing}
For every root $R\in\mathscr D$ satisfying \eqref{blk:admissible-root},
\begin{equation}\label{blk:alpha-carleson}
 \sum_{Q\subset R}\alpha_Q\sigma(Q)
 \le C_W'\mathcal K\sigma(R).
\end{equation}
Consequently, for $\eta>0$, the family
$\mathscr B_\eta=\{Q\subset R:\alpha_Q>\eta^2\}$ satisfies
\begin{equation}\label{blk:bad-energy-packing}
 \sum_{Q\in\mathscr B_\eta}\sigma(Q)
 \le C_W'\mathcal K\eta^{-2}\sigma(R).
\end{equation}
\end{lemma}

\begin{proof}
If $Q_I\subset R$, then $\ell(I)\lesssim\ell(R)$ and
$I^*\subset B(q_R,C\ell(R))\cap\Omega$. Summing
\eqref{blk:alpha-definition}, using \eqref{blk:whitney-properties}, and
then applying \eqref{blk:coefficient-measure} gives
\eqref{blk:alpha-carleson}. The radius in this application is admissible
by \eqref{blk:admissible-root}. The second assertion follows by retaining
only terms for which $\alpha_Q>\eta^2$.
\end{proof}

For a root $R$, choose the pole $P_R$ supplied by
Proposition~\ref{prop:boundary-package}. In particular,
$\delta(P_R)\ge c_P\ell(R)$, and the probability ratios on $R$ have
uniform $A_\infty$ constants. Set
\begin{equation}\label{blk:normalized-measure}
 a_R=\frac{\sigma(R)}{\omega_A^{P_R}(R)},\qquad
 \mu_R=a_R\omega_A^{P_R}.
\end{equation}
Thus $\mu_R(R)=\sigma(R)$, and for Borel $H\subset R$,
\begin{equation}\label{blk:normalized-ainfinity}
 \frac{\mu_R(H)}{\sigma(R)}
 \le C_A\left(\frac{\sigma(H)}{\sigma(R)}\right)^{\theta_A}.
\end{equation}

\begin{lemma}\label{blk:density-residual}
There exist $0<a<1<b<\infty$ and $\vartheta>0$, depending only on
$C_A,\theta_A$, with the following property. Let $\mathscr F_R$ be the
maximal proper subcubes $P$ of $R$ for which
\[
 \frac{\mu_R(P)}{\sigma(P)}\notin[a,b].
\]
Define
\[
 F_R=R\setminus\bigcup_{P\in\mathscr F_R}P,
 \qquad
 \mathscr T(R)=\{Q\subset R:Q\text{ is not contained in any }
 P\in\mathscr F_R\}.
\]
Then $\sigma(F_R)\ge\vartheta\sigma(R)$, every $Q\in\mathscr T(R)$
has density in $[a,b]$, and at every relative generation $j\ge0$,
\begin{equation}\label{blk:mass-each-generation}
 \sum_{\substack{Q\in\mathscr T(R)\\\ell(Q)=\rho^j\ell(R)}}
 \sigma(Q)\ge\vartheta\sigma(R).
\end{equation}
\end{lemma}

\begin{proof}
Take $a=1/2$, set $c_0=(2C_A)^{-1/\theta_A}$, and choose
$b\ge2/c_0$. Apply Lemma~\ref{pre:lem:density-stops} to
$\mu_R$, $\sigma\lfloor R$, and the low- and high-density subfamilies
of $\mathscr F_R$, using \eqref{blk:normalized-ainfinity}. It gives
\[
 \sigma(F_R)\ge(c_0-b^{-1})\sigma(R)
             \ge\tfrac12c_0\sigma(R).
\]
Set $\vartheta=c_0/2$. A cube with density outside
$[a,b]$ is contained in a first such cube, so every cube of the tree
has the asserted density bounds. Finally, the tree cubes at any fixed
generation cover $F_R$, proving \eqref{blk:mass-each-generation}.
\end{proof}

For integers $L\ge0$, a complete $L$-block below $Q_*$ means all cubes
$Q\subset Q_*$ whose relative generations lie between $0$ and $L$,
including both endpoints.

\begin{proposition}\label{blk:complete-block}
Let $R$ satisfy \eqref{blk:admissible-root}, let $L\ge1$ and $\eta>0$,
and put
\begin{equation}\label{blk:explicit-depth}
N(L, \eta) =
\left\lceil 2(L+1) \vartheta^{-1} \kappa^{-L} (1+C_W'\mathcal K\eta^{-2}) \right\rceil.
\end{equation}
There exists $Q_*\in\mathscr T(R)$, at relative depth at most
$N(L,\eta)$ below $R$, such that its complete $L$-block belongs to
$\mathscr T(R)$ and satisfies $\alpha_Q\le\eta^2$ at every cube.
\end{proposition}

\begin{proof}
Mark the cubes in $\mathscr F_R\cup\mathscr B_\eta$. Call a tree cube
$A$ blocked if it has a marked descendant at relative depth at most
$L$. A marked cube $B$ has at most $L+1$ such ancestors; by
\eqref{blk:dyadic-properties}, each has measure at most
$\kappa^{-L}\sigma(B)$. Hence Lemma~\ref{blk:energy-packing} and the
disjointness of the density stops give
\begin{equation}\label{blk:blocked-packing}
 \sum_{\substack{A\in\mathscr T(R)\\A\text{ blocked}}}\sigma(A)
 \le (L+1)\kappa^{-L}
 (1+C_W'\mathcal K\eta^{-2})\sigma(R).
\end{equation}
If every tree cube in generations $0,\ldots,N(L,\eta)$ were blocked,
then \eqref{blk:mass-each-generation} and \eqref{blk:blocked-packing}
would give
\[
 (N(L,\eta)+1)\vartheta
 \le (L+1)\kappa^{-L}(1+C_W'\mathcal K\eta^{-2}),
\]
contrary to \eqref{blk:explicit-depth}. An unblocked cube has no density stop
among its first $L$ generations, so all those descendants remain in
the tree. None is a coefficient-energy bad cube either.
\end{proof}

We next rescale about a middle generation of the block. Every fixed
interior window then falls between the top and bottom generations once
the block is sufficiently long.

\begin{lemma}\label{blk:middle-window}
Suppose that the complete $3m$-block below $Q_*$ is good as in
Proposition~\ref{blk:complete-block}, with coefficient threshold
$\eta^2$. Put $q=q_{Q_*}$, $r=\rho^m\ell(Q_*)$, and
$u=a_RG_A(P_R,\cdot)$. For every fixed $M\ge1$ and $t>0$, once $m$
is sufficiently large depending on $M,t$ and the structural data,
\begin{equation}\label{blk:green-middle-window}
 c\delta(X)\le u(X)\le C\delta(X)
 \quad\text{if }X\in\Omega\cap B(q,Mr),\quad\delta(X)\ge tr.
\end{equation}
The constants $c,C$ do not depend on $M,t,m$. Moreover, for the
rescaled coefficients $A_r(Z)=A(q\delta_r Z)$ and rescaled distance
$\delta_r^{\Omega}(Z)=r^{-1}\delta(q\delta_r Z)$,
\begin{equation}\label{blk:coefficient-middle-window}
 \int_{\substack{Z\in q^{-1}\Omega/r\\
 d_K(Z,0)\le M,\ \delta_r^{\Omega}(Z)\ge t}}
 |\nabla_H A_r(Z)|^2\,dZ
 \le C_{M,t}\eta^2.
\end{equation}
Here $q^{-1}\Omega/r$ abbreviates $\delta_{1/r}(q^{-1}\Omega)$.
\end{lemma}

\begin{proof}
If a Whitney cube $I$ meets the region in
\eqref{blk:green-middle-window}, then
$\ell(I)\asymp\delta(X)$ for a point $X$ of that region. Since
$q\in E$, one also has $\delta(X)\le Mr$. Since
$r\le\rho^m\ell(R)$ and \eqref{blk:admissible-root} holds, this
Whitney cube is admissible once $m$ is sufficiently large. Its assigned
boundary cube satisfies
\[
 c\,tr\le\ell(Q_I)\le CMr,\qquad
 d_K(\xi_I,q)\le CMr,
\]
so its scale has relative generation $m+O_{M,t}(1)$ compared with
$Q_*$.
More explicitly, $d_K(\xi_I,q)\le C M\rho^m\ell(Q_*)$.
Choose $m$ so that $CM\rho^m<c_D/2$ and so that
$C M\rho^m<1$ in the bound for $\ell(Q_I)/\ell(Q_*)$.
Then $\xi_I\in E\cap B(q,c_D\ell(Q_*))\subset Q_*$.
The cube $Q_I$ is finer than $Q_*$ and contains $\xi_I$, so the
fixed nested representatives give $Q_I\subset Q_*$. Its relative
generation lies between $0$ and $3m$ for large $m$. Thus every
Whitney region meeting the window is assigned to a cube in the good
block.

We now use the density bounds. The inner and outer surface balls in
\eqref{blk:dyadic-properties}, the dyadic CFMS estimate in
Proposition~\ref{prop:boundary-package}, and adjoint Harnack
comparison between their corkscrews give
\[
 \omega_A^{P_R}(Q_I)
 \asymp\ell(Q_I)^{\Q-2}G_A(P_R,A_{Q_I}).
\]
The pole-separation condition in this application holds for all large
$m$: $\delta(P_R)\ge c_P\ell(R)$, whereas
$\ell(Q_I)\lesssim M\rho^m\ell(Q_*)\le M\rho^m\ell(R)$.
The good density of $Q_I$ implies $u(A_{Q_I})\asymp\ell(Q_I)$.
Since $G_A(P_R,\cdot)$ is $L_{A^{\mathsf T}}$-harmonic away from
$P_R$, the localized adjoint Harnack chain from
Lemma~\ref{lem:localized-chains}, joining $A_{Q_I}$ to $X$, proves
\eqref{blk:green-middle-window}. Its CC balls and their required
enlargements stay in $B_K(x_{Q_I},C\ell(Q_I))$ and avoid the pole
by the preceding depth separation.

There are at most $C_{M,t}$ Whitney cubes meeting the displayed
region: their sizes lie between fixed multiples of $tr$ and $Mr$,
and their shrunken interiors are disjoint. For every assigned cube,
$\alpha_{Q_I}\le\eta^2$. Summing
\eqref{blk:alpha-definition} therefore bounds the coefficient energy
over the region by $C_{M,t}\eta^2r^{\mathfrak d}$. Under the change of variables
$X=q\delta_r Z$,
\[
 \delta_r^{\Omega}|\nabla_H A_r|^2\,dZ
 =r^{-\mathfrak d}\delta|\nabla_H A|^2\,dX.
\]
Since $\delta_r^{\Omega}\ge t$ on the region of integration, this
proves \eqref{blk:coefficient-middle-window}. The same proof applies to fixed enlargements of the Whitney regions:
they change the generation offsets by a bounded amount, which is
absorbed by the $m$ generations above the chosen scale and the $2m$
generations below it.
\end{proof}

\subsection{Compactness argument}\label{cmp:section}

We now carry out the compactness argument, following the closed-set
and coefficient convergence method of \cite[Sections~3--5]{HMMTZ}.
The blocks selected above provide vanishing coefficient oscillation
on every fixed interior window. The additional convergence of the
full complementary phase will allow us to apply
Proposition~\ref{prop:pcu}.

Suppose, to the contrary, that no exterior corkscrew constant can be
chosen in terms of the stated data. Fix those data, including an upper
bound $\mathcal K$ for \eqref{blk:coefficient-measure}. For $m\ge1$ set
\begin{equation}\label{cmp:parameters}
 \eta_m=m^{-1},\qquad L_m=3m,\qquad
 N_m=N(3m,\eta_m),\qquad
 \varepsilon_m=d_0\rho^{N_m+2m},
\end{equation}
where $d_0>0$ is a fixed sufficiently small structural constant.
There are a domain $\Omega^{(m)}$, real coefficients $A^{(m)}$ satisfying the uniform ellipticity condition,
and a boundary ball $B(z_m,s_m)$ such that all the hypotheses hold
with the fixed data, but
\begin{equation}\label{cmp:no-exterior-ball}
 B(z_m,s_m)\setminus\overline{\Omega^{(m)}}
 \text{ contains no ball of radius }\varepsilon_m s_m.
\end{equation}
Choose a dyadic root $R_m$ with
\begin{equation}\label{cmp:root-location}
 c_Rs_m\le\ell(R_m)\le C_Rs_m,\qquad
 R_m\subset B(z_m,s_m/4),
\end{equation}
where $c_R,C_R$ are fixed and chosen sufficiently small; in particular,
$C_R<(2C_*)^{-1}$. A cube containing $z_m$ at an appropriate fixed
smaller dyadic scale has these properties. Since $s_m<\diam(\partial\Omega^{(m)})$, this choice gives
\eqref{blk:admissible-root}, so the coefficient packing estimate
applies to $R_m$.

Apply Proposition~\ref{blk:complete-block} to $R_m$. Let $Q_m$ be the
resulting cube, and set
\begin{equation}\label{cmp:rescaling}
 q_m=q_{Q_m},\qquad r_m=\rho^m\ell(Q_m),\qquad
 \Omega_m=\delta_{1/r_m}(q_m^{-1}\Omega^{(m)}),
 \qquad E_m=\partial\Omega_m.
\end{equation}
The relative depth of $Q_m$ is at most $N_m$. Consequently
\begin{equation}\label{cmp:exterior-radius-vanishes}
 \tau_m:=\frac{\varepsilon_ms_m}{r_m}
 \le \frac{d_0}{c_R}\rho^m\longrightarrow0,
 \qquad \frac{s_m}{r_m}\longrightarrow\infty.
\end{equation}
Here the second assertion follows from
$r_m\le\rho^m\ell(R_m)$. Together with
\eqref{cmp:root-location}, it shows that each fixed rescaled ball
eventually lies strictly inside the ball in
\eqref{cmp:no-exterior-ball}.

\begin{lemma}\label{cmp:domain-limit}
After passing to a subsequence there is a closed, globally $\mathfrak d$-ADR set
$E\subset\Hn$, containing the origin, such that
\[
 E_m\longrightarrow E,\qquad
 \Hn\setminus\Omega_m\longrightarrow E
\]
locally in Hausdorff distance. The open set $D=\Hn\setminus E$ is
connected, satisfies \eqref{rig:connectivity} with controlled constants,
and has $\partial D=E$.
Moreover, $\delta_m=\dist(\cdot,E_m)$ converges locally uniformly to
$\delta_D=\dist(\cdot,E)$, and every compact subset of $D$ lies in
$\Omega_m$ for all sufficiently large $m$.
\end{lemma}

\begin{proof}
Throughout this argument, Hausdorff convergence and distance functions
are taken with respect to $d_K$. For closed sets, local convergence
means locally uniform convergence of their Kor\'anyi distance functions.
This is the closed-set convergence used in
\cite[Section~2.3]{HMMTZ}. Since $0\in E_m$, the functions
$\delta_m=d_K(\cdot,E_m)$ are 1-Lipschitz and satisfy
$0\le\delta_m(X)\le d_K(X,0)$. Properness and a diagonal
Arzel\`a--Ascoli argument give a locally uniform limit $f$. Set
$E=\{f=0\}$. Then $0\in E$ and $f=d_K(\cdot,E)$: the inequality
$f(X)\le d_K(X,E)$ follows from the Lipschitz property, while
nearest points of $E_m$ to any fixed $X$ have a convergent subsequence
in a fixed compact ball, and their limits belong to $E$ and have
distance $f(X)$ from $X$.

Put $\nu_m=\mathcal H^{\mathfrak d}_{d_K}\lfloor E_m$. For each fixed
$R>0$, the ADR estimate gives a uniform bound for
$\nu_m(B(0,R))$, because
$\diam(E_m)=r_m^{-1}\diam(\partial\Omega^{(m)})\to\infty$.
After passing to a further subsequence, let $\nu_m\rightharpoonup\nu$
locally as Radon measures. Fix $q\in E$ and $r>0$, and choose
$q_m\in E_m$ with $q_m\to q$. For all sufficiently large $m$,
$d_K(q_m,q)<r/8$, and Portmanteau's inequalities give
\begin{align*}
 \nu(B(q,r))
 &\le\liminf_{m\to\infty}\nu_m(B(q,r))
 \le C_{\mathrm{ADR}}(2r)^{\mathfrak d},\\
 \nu(B(q,r))
 &\ge\nu(\overline{B(q,r/2)})
 \ge\limsup_{m\to\infty}\nu_m(\overline{B(q,r/2)})
 \ge C_{\mathrm{ADR}}^{-1}(r/4)^{\mathfrak d}.
\end{align*}
Distance-function convergence shows that $\supp\nu\subset E$,
and the lower estimate gives the reverse inclusion. The ball estimates
and the $5r$ covering lemma imply
\[
 C^{-1}\mathcal H^{\mathfrak d}\lfloor E
 \le\nu\le C\mathcal H^{\mathfrak d}\lfloor E.
\]
Indeed, the upper ball estimate bounds $\nu$ by Hausdorff measure
using arbitrary fine covers; the lower estimate bounds Hausdorff
measure by $\nu$ using disjoint balls whose fivefold dilates cover
the set. Thus $E$ is globally $\mathfrak d$-ADR. This is the metric
version of the measure argument in the proof of
\cite[Theorem~4.8(5)]{HMMTZ}; all radii used above are admissible
for sufficiently large $m$.

We next identify the limit of the full complements. Fix $M<\infty$.
For all large $m$, \eqref{cmp:no-exterior-ball} and
\eqref{cmp:exterior-radius-vanishes} imply
\begin{equation}\label{cmp:complement-near-boundary}
 (\Hn\setminus\Omega_m)\cap B(0,M)
 \subset\{X:\dist(X,E_m)\le\tau_m\}.
\end{equation}
Indeed, a complementary point at distance greater than $\tau_m$ from
$E_m$ would be the center of a ball of radius $\tau_m$ contained in
$\Hn\setminus\overline{\Omega_m}$. Its inverse image lies in $B(z_m,s_m)$ for all large $m$, by
\eqref{cmp:root-location} and \eqref{cmp:exterior-radius-vanishes},
contradicting \eqref{cmp:no-exterior-ball}. Since $E_m\subset
\Hn\setminus\Omega_m$, \eqref{cmp:complement-near-boundary} proves
convergence of the full complements to $E$. The assertions about
compact containment and distance functions follow.

The set $E$ has empty interior, since $\mathfrak d<\Q$ and its upper ADR bound
precludes an ambient open ball. Thus $D$ is dense and $\partial D=E$.
To prove \eqref{rig:connectivity}, fix $q\in E$, $r>0$,
$M\ge1$, and $Z^\pm\in D\cap B(q,Mr)$ with
$\delta_D(Z^\pm)\ge\varepsilon r$. For large $m$, both points lie
in $\Omega_m$ and have $\delta_m(Z^\pm)\ge\varepsilon r/2$.
The CC curves supplied by Proposition~\ref{prop:geometry-equivalence}
have compact connected images $K_m$ with
\[
 Z^\pm\in K_m\subset\overline{B(q,C_Mr)},\qquad
 \inf_{K_m}\delta_m\ge c_{M,\varepsilon}r>0.
\]
The depth estimate is \eqref{eq:uniform-curve-depth} with
$h=\varepsilon r/2$. Left translations and Heisenberg dilations
preserve the corkscrew and chain constants, so the derived curve
and depth constants are independent of $m$.
Properness supplies a Hausdorff convergent subsequence $K_m\to K$.
Its limit is compact and connected, contains both endpoints, and
local uniform convergence of $\delta_m$ gives
\[
 K\subset\overline{B(q,C_Mr)},\qquad
 \inf_K\delta_D\ge c_{M,\varepsilon}r.
\]
Increasing $C_M$ proves \eqref{rig:connectivity}. Every pair of
points of $D$ fits such a choice of $q,r,M,\varepsilon$, so $D$ is
connected, completing the proof.
\end{proof}

Put
\begin{equation}\label{cmp:coefficients-and-green}
 \widetilde A_m(X)=A^{(m)}(q_m\delta_{r_m}X),\qquad
 u_m(X)=\frac{a_{R_m}}{r_m}
 G_{A^{(m)}}(P_{R_m},q_m\delta_{r_m}X).
\end{equation}
These functions are considered only in $\Omega_m$. In the second
variable the Green kernel is adjoint-harmonic; hence
$L_{\widetilde A_m^{\mathsf T}}u_m=0$ away from its rescaled pole.
The poles escape every compact set, since
\begin{equation}\label{cmp:pole-escape}
 \dist\bigl(0,\delta_{1/r_m}(q_m^{-1}P_{R_m})\bigr)
 \ge\frac{\delta(P_{R_m})}{r_m}
 \ge c_P\rho^{-m}.
\end{equation}

\begin{lemma}\label{cmp:analytic-limit}
After taking a further subsequence, there are a constant real matrix
$B$, with $\langle B\xi,\xi\rangle\ge\lambda|\xi|^2$ and
$\|B\|\le\Lambda$, and a positive function $u$ on $D$ such that
\begin{equation}\label{cmp:coefficient-convergence}
 \widetilde A_m\longrightarrow B
 \quad\text{strongly in }L^2_{\mathrm{loc}}(D),
\end{equation}
\begin{equation}\label{cmp:limit-green-properties}
 u_m\longrightarrow u\quad\text{locally uniformly in }D,
 \qquad L_{B^{\mathsf T}}u=0\text{ in }D,
 \qquad c\delta_D\le u\le C\delta_D.
\end{equation}
The function obtained by setting $u=0$ on $E$ is continuous on $\Hn$.
\end{lemma}

\begin{proof}
Let $K\Subset D$. By Lemma~\ref{cmp:domain-limit}, it is contained in a
fixed rescaled window $B(0,M)\cap\{\delta_m\ge t\}$ for all large $m$,
with $t>0$. Lemma~\ref{blk:middle-window} gives
\begin{equation}\label{cmp:local-small-gradient}
 \int_K|\nabla_H\widetilde A_m|^2\le C_K\eta_m^2\longrightarrow0,
 \qquad c\delta_m\le u_m\le C\delta_m\quad\text{on }K.
\end{equation}
To check admissibility here, every Whitney cube meeting the inverse
image of $K$ has size $O_K(r_m)$, and
$r_m/\diam(\partial\Omega^{(m)})\to0$. Hence all such cubes occur
in the assignment \eqref{blk:alpha-definition} for sufficiently
large $m$, also when the original boundary is bounded.

The propagation of the constant coefficient limit follows the method of
\cite[Section~4.2]{HMMTZ}; we use the horizontal Kor\'anyi-ball
Poincar\'e inequality \eqref{eq:koranyi-poincare}, derived above from
\cite{Jer86}. Fix a ball $B_0$ whose fixed Poincar\'e enlargement
$C_{\rm PI}B_0$ is compactly contained in $D$, and let $B_m$ be the average of
$\widetilde A_m$ over $B_0$. The matrices $B_m$ remain in the compact
convex class
\[
 \mathcal E_{\lambda,\Lambda}=
 \{C\in\R^{2n\times2n}:\langle C\xi,\xi\rangle
 \ge\lambda|\xi|^2\text{ for all }\xi,\quad\|C\|\le\Lambda\}.
\]
Pass to a subsequence for which $B_m\to B\in\mathcal E_{\lambda,\Lambda}$.
The inequality \eqref{eq:koranyi-poincare}, applied entrywise,
and \eqref{cmp:local-small-gradient} give
\[
 \int_{B_0}|\widetilde A_m-B_m|^2
 \le C\operatorname{rad}(B_0)^2
      \int_{C_{\rm PI}B_0}|\nabla_H\widetilde A_m|^2
 \le C_{B_0}\eta_m^2\longrightarrow0.
\]
Since $D$ is connected, any relatively compact ball in $D$ can be
covered by finitely many smaller balls joined to $B_0$ by finite
chains of overlapping balls whose $C_{\rm PI}$-enlargements remain
compactly contained in $D$. If $B_i,B_j$ are consecutive balls in this
fixed chain and $O=B_i\cap B_j$ has positive Haar measure, their
averages satisfy
\[
 |(\widetilde A_m)_{B_i}-(\widetilde A_m)_{B_j}|^2
 \le\frac2{|O|} \bigg(
 \int_{B_i}|\widetilde A_m-(\widetilde A_m)_{B_i}|^2
 +\int_{B_j}|\widetilde A_m-(\widetilde A_m)_{B_j}|^2 \bigg)
 \le C_{i,j}\eta_m^2.
\]
Summing over the finite chain and covering $K$ by finitely many such
balls proves
\eqref{cmp:coefficient-convergence}, with the same matrix $B$
throughout $D$.

The distance bound in \eqref{cmp:local-small-gradient}, applied on
compact neighborhoods, gives locally uniform bounds for $u_m$.
Together with adjoint interior H\"older estimates and
\eqref{cmp:pole-escape}, it gives a subsequence converging locally
uniformly in $D$ to a function $u$. Passing to the limit in the
distance comparison proves the two-sided estimate in
\eqref{cmp:limit-green-properties}. For $K\Subset U\Subset D$, choose $\chi\in C_c^\infty(U)$ with
$\chi=1$ on $K$. Testing the adjoint equation by $\chi^2u_m$ and
using ellipticity and Young's inequality gives
\[
 \int_K|\nabla_Hu_m|^2\,dX
 \le C\int_U u_m^2|\nabla_H\chi|^2\,dX
 \le C_{K,U}\sup_U\delta_m^2\le C'_{K,U}.
\]
Here the pole is outside $\supp\chi$ for all large $m$, and the last
inequality follows from locally uniform convergence of $\delta_m$.
Thus $\nabla_Hu_m\rightharpoonup\nabla_Hu$ locally in $L^2$ after
a further subsequence. The identification of the weak limit follows
by integrating each horizontal derivative against a smooth compactly
supported test function and using local uniform convergence of $u_m$.

For $\varphi\in C_c^\infty(D)$, the adjoint weak equations are
valid for all sufficiently large $m$, since
$\supp\varphi\Subset\Omega_m$ and the pole lies outside this support:
\[
 \int_{\Omega_m}\langle\widetilde A_m^{\mathsf T}\nabla_Hu_m,
                    \nabla_H\varphi\rangle\,dX=0.
\]
The transpose occurs because
$L_{A^{\mathsf T},Y}G_A(P,Y)=0$ for $Y\ne P$.
By Cauchy--Schwarz,
\[
 \left|\int_{\supp\varphi}
 \langle(\widetilde A_m^{\mathsf T}-B^{\mathsf T})\nabla_Hu_m,
           \nabla_H\varphi\rangle\,dX\right|
 \le \|\widetilde A_m-B\|_{L^2(\supp\varphi)}
 \|\nabla_Hu_m\|_{L^2(\supp\varphi)}
 \|\nabla_H\varphi\|_\infty\to0.
\]
The remaining term passes to the limit by weak $L^2$ convergence of the
horizontal gradients. Thus
$\int_D\langle B^{\mathsf T}\nabla_Hu,\nabla_H\varphi\rangle=0$
for every such test function, proving $L_{B^{\mathsf T}}u=0$.

Finally, $u\le C\delta_D$ shows that the zero extension of $u$
is continuous at every point of $E$. Thus continuity on the limiting
boundary follows from the distance bound, whereas the compactness
argument itself takes place entirely inside $D$.
\end{proof}

We can now finish the proof of Theorem \ref{thm:AiCAD}.
By Lemmas~\ref{cmp:domain-limit} and~\ref{cmp:analytic-limit}, the
set $E$, its full complement $D$, and the zero extension of $u$
satisfy \eqref{rig:connectivity} and \eqref{rig:global-model} for
the constant matrix $B^{\mathsf T}\in\mathcal E_{\lambda,\Lambda}$.
This contradicts Proposition~\ref{prop:pcu}.
Consequently the exterior corkscrew constant can be chosen in terms
of the stated data, and $\Omega$ is a chord-arc domain.

\section{Carleson measure estimates on chord-arc domains}\label{sec:CADCME}

This section is devoted to proving Carleson measure estimates as follows. 

\begin{theorem}\label{thm:CADCME}
Let $\Omega \subset \Hn$, $n \ge 2$, be a chord-arc domain, and $L = -\div_H(A \nabla_H)$ be a real uniformly elliptic operator satisfying the DKP condition. Then every bounded weak solution $u$ of $Lu=0$ satisfies 
\begin{equation}\label{eq:CADCME}
\sup_{\substack{q \in \pom \\ r>0}} 
\int_{\Omega \cap B(q, r)} |\nabla_H u(X)|^2 \delta(X) \, dX
\lesssim \|u\|_{L^{\infty}}^2.
\end{equation}
\end{theorem}

\subsection{A corona decomposition}

We use the local corona theorem of Naor and Young
\cite[Definitions~45--53 and Theorem~57]{NY}. We state the result
in the form needed below and explain the conversion from its CC
metric to our Kor\'anyi conventions.
We retain $CC$ subscripts and superscripts for the comparison
neighborhoods supplied by that theorem. The Whitney regions, graph
heights, surface measure, and energy weights below use $d_K$.

\begin{lemma}\label{cad:lem:corona}
For every $0<r_*<D$ and $\theta>0$ there is a nested partition
$\mathscr D$ of $E$, with side lengths $\ell(Q)=2^j$, $j\le j_*$,
where $2^{j_*}\le r_*<2^{j_*+1}$, and a partition
\[
 \mathscr D=\mathscr B\,\dot\cup\!
       \bigcup_{S\in\mathscr F}S.
\]
The following assertions hold with constants depending only on
$n$, the ADR and corkscrew constants, and $\theta$.
\begin{enumerate}
\item The cubes have diameter at most $C\ell(Q)$ in either metric and
$\sigma(Q)\asymp\ell(Q)^s$. They satisfy
\begin{equation}\label{cad:eq:thin}
 \sigma\bigl(\{x\in P:d_K(x,E\setminus P)\le t\ell(P)\}\bigr)
 \le C t^\eta\sigma(P),\qquad 0<t<1.
\end{equation}
\item Each $S$ is coherent: it has a largest cube $P_S$, contains every
cube between any of its members and $P_S$, and contains either all or
none of the children of any member. For every $P\in\mathscr D$,
\begin{equation}\label{cad:eq:corona-packing}
 \sum_{\substack{Q\in\mathscr B\,:\,Q\subset P}}\ell(Q)^s
 +\sum_{\substack{S\in\mathscr F\,:\,P_S\subset P}}\ell(P_S)^s
 \le C\sigma(P).
\end{equation}
\item Each $S$ has an associated global intrinsic Lipschitz graph
$\Gamma_S$, with a uniform graph constant, and an open graph side
$\Gamma_S^+$. With
\[
 N_a^{CC}(Q)=\{X:d_{CC}(X,Q)<a\ell(Q)\},\qquad a>0,
\]
the metric comparison gives
\[
 \{X:d_K(X,Q)<a\ell(Q)/C_{\mathrm{met}}\}
 \subset N_a^{CC}(Q)
 \subset\{X:d_K(X,Q)<a\ell(Q)\}.
\]
With $\delta_{F,CC}=d_{CC}(\cdot,F)$ as above, one has
\begin{equation}\label{cad:eq:phase}
 (\Omega\mathbin\triangle\Gamma_S^+)\cap N_4^{CC}(Q)
 \subset\{\delta_{E,CC}\le\theta\ell(Q)\}
          \cap\{\delta_{\Gamma_S,CC}\le\theta\ell(Q)\},
 \qquad Q\in S.
\end{equation}
The boundaries in this neighborhood satisfy
\begin{equation}\label{cad:eq:boundary-phase}
 \begin{aligned}
 d_{CC}(x,\Gamma_S)&\le\theta\ell(Q)
       &&(x\in E\cap N_4^{CC}(Q)),\\
 d_{CC}(z,E)&\le\theta\ell(Q)
       &&(z\in\Gamma_S\cap N_4^{CC}(Q)).
 \end{aligned}
\end{equation}
\end{enumerate}
\end{lemma}

\begin{proof}
Write $d_K\le d_{CC}\le C_{\mathrm{met}}d_K$. For
$X\in\Omega$ and $0<\rho\le r_*$, first suppose that
$\delta(X)\ge\rho/(4C_{\mathrm{met}})$. A CC ball centered at
$X$, of radius $\rho/(8C_{\mathrm{met}})$, then lies in
$\Omega\cap B_{CC}(X,\rho)$. Otherwise choose $x\in E$ with
$d_K(X,x)<\rho/(4C_{\mathrm{met}})$. An interior corkscrew at $x$,
at scale $\rho/(4C_{\mathrm{met}})$, supplies a CC ball of radius
$c\rho$ in the same intersection: its center has CC distance less
than $\rho/2$ from $X$, and a Kor\'anyi ball contains the CC ball
of the same radius. Consequently
\[
 |\Omega\cap B_{CC}(X,\rho)|\ge c\rho^{\Q}.
\]
Exterior corkscrews give the corresponding bound for all
$X\in\Omega^c$, including $X\in E$. Upper volume bounds are
ambient volume bounds. For $x\in E$ and $0<\rho\le r_*<D$,
metric and Hausdorff-measure comparison give
\[
 \begin{aligned}
 \mathcal H^s_{d_{CC}}(E\cap B_{CC}(x,\rho))
 &\ge\sigma(E\cap B_K(x,\rho/C_{\mathrm{met}}))\gtrsim\rho^s,\\
 \mathcal H^s_{d_{CC}}(E\cap B_{CC}(x,\rho))
 &\le C_{\mathrm{met}}^s\sigma(E\cap B_K(x,\rho))\lesssim\rho^s.
 \end{aligned}
\]
Both Kor\'anyi radii are below $D$. Thus
$(\Omega,\Omega^c,E)$ has the local regularity required in
\cite[Definition~45]{NY} up to scale $r_*$.

Apply \cite[Theorem~57]{NY}, fixing its graph cone parameter at
$1/2$ and using phase tolerance $\theta/2$.
The cubical patchwork in \cite[Definition~46]{NY} is a sequence of
Borel partitions with the stated diameter and measure bounds. Its
two-sided thin-boundary estimate gives \eqref{cad:eq:thin}, since
$d_{CC}\le C_{\mathrm{met}}d_K$ and
$\sigma\asymp\mathcal H^s_{d_{CC}}\lfloor E$; for
$C_{\mathrm{met}}t\ge1$ the trivial
bound $\sigma(P)$ suffices. The packing assertions are
\cite[Definition~50]{NY}, after measure comparison.

By the definition of local distance in \cite[Definition~51]{NY},
the symmetric difference of the phases lies near both boundaries.
Hence \cite[Definition~53]{NY} gives \eqref{cad:eq:phase}.
The boundary estimates follow from
\cite[Lemma~52(3)]{NY}, applied in both orders. Indeed, if a
boundary point of one phase were farther than $\theta\ell(Q)$
from the other boundary, the other phase would be constant on a
small neighborhood of that point. Points of the symmetric difference
arbitrarily close to it would contradict \eqref{cad:eq:phase}.
The choice of tolerance $\theta/2$ permits the use of $\theta$ in
these inequalities even if the defining infimum is not attained.
The reverse cone comparison in the proof of Lemma~\ref{fw:lem:inputs},
with $\lambda_0=1/2$, gives the Kor\'anyi graph constant
$L=C_{\mathrm{met}}$. Thus the graphs belong to the class in
Definition~\ref{fw:def:ilg}.
\end{proof}

\subsection{A regularized graph height}\label{cad:sec:graph}

Fix $\Gamma\in\iLG(L)$ in the direction $X_1$, and let
$\Omega^+=\{(x,w):x>\varphi(w)\}$. Put $\delta=\delta_\Gamma$.
The horizontal Hessian below contains all ordered derivatives $X_kX_j$,
with $1\le j,k\le2n$.

\begin{lemma}\label{cad:lem:height}
There is $h\in C^\infty(\Omega^+)$ such that
\begin{align}
 c\delta\leq h\leq C\delta,\qquad
 |\nH h|+\delta|\nH^2h|&\leq C,\label{cad:eq:heightpoint}\\
 \sup_{\substack{q \in \Gamma \\ R>0}} \frac{1}{R^s} \int_{\Omega^+\cap B(q,R)}
 \left(\delta^{-1} |X_1h-1|^2
       +\delta|\nH^2h|^2\right)\, d p
 &\leq C,\label{cad:eq:heightenergy}
\end{align}
where $c,C$ depend only on $n,L$.
\end{lemma}

\begin{proof}
We construct $h$ by patching affine approximations to $\Gamma$ at
Whitney scales. The main point is to control the differences between
neighboring approximations by the corresponding $\beta$-numbers.
The strong geometric lemma will then give \eqref{cad:eq:heightenergy}.

\emph{Step 1: fiber height and footpoints.}
For $p=(x,w)\in\Omega^+$, define
\[
 r(p)=x-\varphi(w),\qquad q(p)=p\exp(-r(p)X_1)\in\Gamma.
\]
Then
\begin{equation}\label{cad:eq:fiberheight}
 c_Lr(p)\leq\delta(p)\leq r(p).
\end{equation}
The upper bound follows by using $q(p)$. To prove the lower bound,
left translate $q(p)$ to the identity and write a point of
$B(p,\varepsilon r(p))$ as $\exp(r(p)X_1)a$ with
$\|a\|_K<\varepsilon r(p)$. Its $x$ coordinate is at least
$(1-C\varepsilon)r(p)$, while \eqref{fw:eq:adaptedlaw} gives
\[
 \|\pi_W(\exp(r(p)X_1)a)\|_K
 \leq C(\varepsilon+\sqrt\varepsilon)r(p).
\]
For sufficiently small $\varepsilon=c_L$, every point of this ball
violates \eqref{fw:eq:cone}, and therefore lies off $\Gamma$.
This proves the lower bound in \eqref{cad:eq:fiberheight}.

There is also the footpoint estimate
\begin{equation}\label{cad:eq:footpoint}
 d(q(p),q(p'))\leq C_L\sqrt\varepsilon\,d_0
 \quad\text{if }\delta(p)\asymp d_0,
 \ d(p,p')\leq\varepsilon d_0,
 \ 0<\varepsilon<\varepsilon_L.
\end{equation}
In fact, writing $a=p^{-1}p'=(\xi,\zeta,v_a,\vartheta_a)$, one has
\[
 q(p)^{-1}q(p')=\exp(r(p)X_1)a\exp(-r(p')X_1),
 \qquad
 \pi_W(q(p)^{-1}q(p'))=(0,\zeta,v_a,\vartheta_a+r(p)\zeta).
\]
The horizontal entries of $a$ are $O(\varepsilon d_0)$ and its adapted
central entry is $O(\varepsilon^2d_0^2)$. By \eqref{cad:eq:fiberheight},
the last displayed projection has norm at most $C_L\sqrt\varepsilon d_0$.
Apply the graph cone condition to control the remaining $x$ entry.

\emph{Step 2: affine approximation on graph boxes.}
Let
\[
 \mathcal R_a=\{(y,v,\vartheta)\in W:
 |y|<a,\ |v_j|<a\ (1\leq j\leq2n-2),\ |\vartheta|<a^2\}.
\]
Take the Whitney construction of Lemma~\ref{fw:lem:whitney} in $\Omega^+$
with parameter $\tau$, to be chosen below. For each $I$ put
$q_I=q(p_I)$ and $\rho_I=\kappa d_I$, with $\kappa>0$ small depending
only on $n,L$. Write the graph
$\delta_{1/\rho_I}(q_I^{-1}\Gamma)$ as $x=f_I(w)$.
It satisfies $f_I(0)=0$ and
\begin{equation}\label{cad:eq:fitbound}
 \|f_I\|_{L^\infty(\mathcal R_4)}\leq C_L.
\end{equation}
Indeed \eqref{fw:eq:cone} at the identity gives
$|f_I(w)|\leq L\|w\|_K$. Let $a_I(w)=a_{I,0}+a_{I,h}\cdot(y,v)$
be the least-squares affine function, independent of $\vartheta$, and put
\begin{equation}\label{cad:eq:fiterror}
 b_I^2=\fint_{\mathcal R_4}|f_I(w)-a_I(w)|^2 \,d w.
\end{equation}
Orthogonal projection onto this finite-dimensional space and
\eqref{cad:eq:fitbound} imply
\begin{equation}\label{cad:eq:coeffbound}
 |a_{I,0}|+|a_{I,h}|+b_I\leq C_L.
\end{equation}
We claim that
\begin{equation}\label{cad:eq:reversebeta}
 b_I\leq C_L\beta_\Gamma(q_I,C_L\rho_I).
\end{equation}
Work in the normalized coordinates. The graph
over $\mathcal R_4$ lies in $B(0,C_L)$. For a vertical plane with unit
normal $\nu=(\nu_x,\nu_h)$ its squared distance on the graph is
$|\nu_x f_I(w)+\nu_h\cdot(y,v)-c|^2$, by
\eqref{fw:eq:planedistance}. Projection comparability
\eqref{fw:eq:projectionmeasure} bounds the integral of this expression
over $\mathcal R_4$ by the surface integral over the ball.
Write $\bar f_I=\fint_{\mathcal R_4}f_I$ and use the normalized
$L^2(\mathcal R_4)$ norm. Since the horizontal coordinates have mean
zero and variance $16/3$, for every unit normal $\nu=(\nu_x,\nu_h)$,
\begin{align*}
& \inf_c\left(\fint_{\mathcal R_4}
  |\nu_xf_I+\nu_h\cdot(y,v)-c|^2\,dw\right)^{1/2}
  \\
 &=\|\nu_x(f_I-\bar f_I)+\nu_h\cdot(y,v)\|_{2,\mathrm{av}}
 \ge \frac4{\sqrt3}|\nu_h|-C_L|\nu_x|.
 \end{align*}
Choose $c_L\in(0,1/2)$ so that $C_Lc_L\le1/2$. If
$|\nu_x|<c_L$, then $|\nu_h|\ge\sqrt3/2$, so the last expression
is at least $3/2$. In particular, an error smaller than $1$ forces
$|\nu_x|\ge c_L$.

For a plane satisfying $|\nu_x|\ge c_L$, set
$a_P(w)=(c-\nu_h\cdot(y,v))/\nu_x$. Minimality of $a_I$ gives
\[
 b_I^2\le\fint_{\mathcal R_4}|f_I-a_P|^2
 \le c_L^{-2}\fint_{\mathcal R_4}
             |\nu_xf_I+\nu_h\cdot(y,v)-c|^2.
\]
If the infimal plane error is at least $1$, use $b_I\le C_L$ instead.
Taking an infimizing sequence of planes and restoring the scale gives
\eqref{cad:eq:reversebeta}.

\emph{Step 3: compatibility of the affine heights.}
Define the global affine function $\ell_I$ by
\begin{equation}\label{cad:eq:affineheight}
 \ell_I(q_I\delta_{\rho_I}(x,w))
       =\rho_I(x-a_I(w)).
\end{equation}
Left translation changes horizontal variables by addition; hence
$\ell_I$ is affine in the original horizontal variables and independent
of the original central variable. In particular,
\begin{equation}\label{cad:eq:affineproperties}
 X_1\ell_I=1,\qquad \nH^2\ell_I=0,\qquad |\nH\ell_I|\leq C_L.
\end{equation}
Since $\ell_I(p_I)=r(p_I)-\rho_I a_{I,0}$, choose $\kappa$ so small
that $\kappa C_L<1/4$. Equations~\eqref{cad:eq:fiberheight} and
\eqref{cad:eq:coeffbound}, followed by a sufficiently small choice of
$\tau$, give
\begin{equation}\label{cad:eq:positiveaffine}
 c_Ld_I\leq\ell_I(p)\leq C_Ld_I\qquad(p\in I^*).
\end{equation}

For neighboring $I,J$ we claim
\begin{equation}\label{cad:eq:compatibility}
 \sup_{I^*\cap J^*}\frac{|\ell_I-\ell_J|}{d_I}
       +|\nH\ell_I-\nH\ell_J|
 \leq C_L(b_I+b_J).
\end{equation}
To prove this, we choose $\tau$ after $\kappa$. By
\eqref{cad:eq:footpoint},
$d(q_I,q_J)\le(C_L\sqrt\tau/\kappa)\rho_I$, and
$\rho_I/\rho_J=1+O(\tau)$ by the Lipschitz property of $\delta$.
Write $q_I^{-1}q_J=(a,b,c,d)$ in adapted coordinates.
The change from the $I$ coordinates to the $J$ coordinates on $W$ is
\begin{equation}\label{cad:eq:boxchange}
 \mathcal A_{JI}(y,v,\vartheta)=
 \left(\frac{\rho_Iy-b}{\rho_J},\frac{\rho_Iv-c}{\rho_J},
 \frac{\rho_I^2\vartheta-d+ab-a\rho_Iy
                   -\frac12\rho_I\omega(c,v)}{\rho_J^2}\right).
\end{equation}
It is independent of the graph value $x$, has Jacobian
$(\rho_I/\rho_J)^s$, and satisfies
$f_J(\mathcal A_{JI}(w))=(\rho_If_I(w)-a)/\rho_J$.
Set $\varepsilon_*=C_L\sqrt\tau/\kappa$. The footpoint estimate and
$|d_I-d_J|\le d(p_I,p_J)$ give
\[
 \left|\frac{\rho_I}{\rho_J}-1\right|\le C\tau,
 \qquad \frac{|a|+|b|+|c|}{\rho_I}\le\varepsilon_*,
 \qquad \frac{|d|}{\rho_I^2}\le C\varepsilon_*^2.
\]
In the last inequality $d$ is the adapted central coordinate of
$q_I^{-1}q_J$. Consequently, for $(y,v,\vartheta)\in\mathcal R_2$,
\[
 \begin{aligned}
 |\mathcal A_{JI}^{\mathrm{hor}}(y,v,\vartheta)-(y,v)|
 &\le C_n(\tau+\varepsilon_*),\\
 |\mathcal A_{JI}^{\mathrm{cen}}(y,v,\vartheta)-\vartheta|
 &\le C_n(\tau+\varepsilon_*+\varepsilon_*^2).
 \end{aligned}
\]
Choose $\tau$ after $\kappa$ so that both right-hand sides are at
most $1$ and $1/2\le\rho_I/\rho_J\le2$. This ensures
$\mathcal A_{JI}(\mathcal R_2)\subset\mathcal R_4$ and bounds its
Jacobian above and below by constants depending only on $n$.

On the graph over that common box, the $L^2$ triangle inequality
and \eqref{cad:eq:fiterror} give
\[
 \left(\fint_{\mathcal R_2}
  |(\ell_I-\ell_J)(q_I\delta_{\rho_I}(f_I(w),w))|^2\, d w\right)^{1/2}
 \leq C_L\rho_I(b_I+b_J).
\]
The difference $\ell_I-\ell_J$ has zero $x$ coefficient, is independent
of $\vartheta$, and is affine in $(y,v)$. For an affine function
$A_0+A_h\cdot(y,v)$ on $\mathcal R_2$, symmetry gives
\[
 \fint_{\mathcal R_2}|A_0+A_h\cdot(y,v)|^2\, d w
       =|A_0|^2+\tfrac43|A_h|^2.
\]
Applied to the normalized difference, this identity bounds its
horizontal coefficients by $C_L(b_I+b_J)$ and its values on $\mathcal R_1$ by
$C_L\rho_I(b_I+b_J)$. The footpoints of points of $I^*\cap J^*$
belong to this smaller box, by \eqref{cad:eq:footpoint}. Evaluation at a
point or its fiber footpoint gives the same difference, proving
\eqref{cad:eq:compatibility}.

\emph{Step 4: patching the heights.}
Set
\begin{equation}\label{cad:eq:heightdefinition}
 h=\sum_{I\in\W}\eta_I\ell_I.
\end{equation}
The sum is locally finite and \eqref{cad:eq:positiveaffine} proves
$h\asymp\delta$. At a point in the support of $\eta_J$ use
$\sum_I X_k\eta_I=\sum_I X_kX_j\eta_I=0$ to obtain
\begin{align}
 X_1h-1&=\sum_I(\ell_I-\ell_J)X_1\eta_I,\label{cad:eq:heightfirst}\\
 X_kX_jh
 &=\sum_I(\ell_I-\ell_J)X_kX_j\eta_I\notag\\
 &\quad+\sum_I(X_k\ell_I-X_k\ell_J)X_j\eta_I
       +\sum_I(X_j\ell_I-X_j\ell_J)X_k\eta_I.\label{cad:eq:heightsecond}
\end{align}
All contributing indices are neighbors of $J$. Thus, with
$\widetilde b_J=\sum_{I:I\sim J}b_I$, including $J$ itself,
\begin{equation}\label{cad:eq:heightdefect}
 |X_1h-1|+d_J|\nH^2h|\leq C_L\widetilde b_J,
 \qquad |\nH h|\leq C_L.
\end{equation}
This also proves the pointwise Hessian bound, since $b_I\leq C_L$ and
the number of neighbors is bounded.

\emph{Step 5: the Carleson estimate.}
For fixed scale $d_I\asymp t$, the surface balls
$\Gamma\cap B(q_I,c\kappa t)$ have bounded overlap. To see this, if
one such ball contains $q$, then $p_I\in B(q,C_Lt)$ by
\eqref{cad:eq:fiberheight}; the disjoint core balls, all of radius
comparable to $\tau t$, give a bound depending only on the fixed
parameters. Moreover, for $p\in\Gamma\cap B(q_I,c\kappa t)$ and
$r\in[A\kappa t,2A\kappa t]$, with $A=A(n,L)$ large enough,
\eqref{fw:eq:beta} and containment of balls imply
\[
 \beta_\Gamma(q_I,C_L\rho_I)^2
 \leq C_L\beta_\Gamma(p,r)^2.
\]
Integrating this inequality on the surface ball and on that interval
of radii, then using ADR, gives
\begin{equation}\label{cad:eq:betadiscrete}
 d_I^s b_I^2\leq C_L
 \int_{\Gamma\cap B(q_I,c\kappa t)}
 \int_{A\kappa t}^{2A\kappa t}
 \beta_\Gamma(p,r)^2\frac{\, d r}{r}\, d\sigma_\Gamma(p).
\end{equation}
Split the Whitney family into dyadic ranges $d_I\asymp2^{-k}$.
At each range the surface balls have bounded overlap, and the intervals
of radii in \eqref{cad:eq:betadiscrete} have bounded overlap as $k$ varies.
If $I^*\cap B(q,R)\neq\varnothing$, then $d_I\leq C R$ and
$q_I\in B(q,C_LR)$. The same statements hold for its neighbors.
Consequently the strong geometric lemma \eqref{fw:eq:sgl}, due to
Chousionis, Li and Young \cite[Theorem~1.2]{CLY22}, and the bounded
degree of the neighbor relation yield
\begin{equation}\label{cad:eq:heightpacking}
 \sum_{J:J^*\cap B(q,R)\neq\varnothing}
 d_J^s\widetilde b_J^{\,2}\leq C_LR^s.
\end{equation}

Since $|J^*|\leq C d_J^{\Q}$ and $\delta\asymp d_J$ on $J^*$,
\eqref{cad:eq:heightdefect} gives
\[
 \int_{J^*}
 \left(\frac{|X_1h-1|^2}{\delta}+\delta|\nH^2h|^2\right)\, d p
 \leq C_L d_J^{\Q-1}\widetilde b_J^{\,2}.
\]
Summing and using $\Q-1=s$ and \eqref{cad:eq:heightpacking} proves
\eqref{cad:eq:heightenergy}.
\end{proof}

\subsection{A coefficient-dependent height--flux decomposition}\label{cad:sec:flux}

We next adapt the height to the coefficients. The normalization uses
the vector $(1,X_2h,\ldots,X_{2n}h)$, so it remains well defined even
where $X_1h$ vanishes. The error $X_1h-1$ is controlled by
Lemma~\ref{cad:lem:height}. A skew-symmetric correction with zero
Levi contraction will ensure that the resulting horizontal field
is divergence-free. For comparison, the Euclidean antisymmetric
integration by parts in \cite[Lemma~4.1]{CHMT} uses commutation
of the coordinate derivatives. Here the zero Levi contraction
cancels the additional central term.

\begin{lemma}\label{cad:lem:skew}
Let $\mathcal J=-J$, so that $[X_i,X_j]=\mathcal J_{ij}T$.
For $v,w\in\R^{2n}$ with $|v|\ge1$ and $v\cdot w=0$, put
\[
 P_v=I-\frac{v\otimes v+\mathcal Jv\otimes\mathcal Jv}{|v|^2},
 \qquad \ell(S)=\frac12\sum_{i,j}S_{ij}\mathcal J_{ij},
\]
and define
\begin{equation}\label{cad:eq:skewformula}
 S_0=\frac{v\otimes w-w\otimes v}{|v|^2},\qquad
 S=S_0-\frac{\ell(S_0)}{n-1}\mathcal J P_v.
\end{equation}
Then $S^T=-S$, $S^Tv=w$, and $\ell(S)=0$.
The matrix $S$ depends smoothly on $(v,w)$, with uniformly bounded
derivatives when $1\le |v|\le C_0$ and $|w|\le C_0$.
\end{lemma}
\begin{proof}
The matrix $P_v$ is the orthogonal projection onto the orthogonal
complement of $\operatorname{span}\{v,\mathcal Jv\}$. It commutes with
$\mathcal J$, so $\mathcal J P_v$ is skew, annihilates $v$, and
\[
 \ell(\mathcal J P_v)=\tfrac12\operatorname{tr}P_v=n-1.
\]
Also $S_0^Tv=w$ by orthogonality. Formula~\eqref{cad:eq:skewformula}
now proves the three identities. Smoothness and the derivative bounds
follow from $|v|\ge1$. The assumption $n\ge2$ is used here to divide
by $n-1$.
\end{proof}

\begin{proposition}\label{cad:prop:graphflux}
Let $h$ be the height of Lemma~\ref{cad:lem:height} on one side of an
intrinsic $L$-Lipschitz graph $\Gamma$. On any open subset $V$ of that
side, let $A\in W^{1,\infty}_{H,\mathrm{loc}}(V)$ satisfy the uniform ellipticity condition. There are
$H\in W^{1,\infty}_{H,\mathrm{loc}}(V)$, $H>0$, and locally bounded
horizontal fields $N,B$ such that
\begin{equation}\label{cad:eq:graphfluxid}
 A^T\nabla_HH=N+B,\qquad \divH N=0
\end{equation}
in distributions. With
\begin{equation}\label{cad:eq:graphG}
 G_\Gamma=\frac{|X_1h-1|^2}{h}+h|\nabla_H^2h|^2,
\end{equation}
one has, almost everywhere on $V$,
\begin{align}
 H&\asymp\delta_\Gamma,&
 |\nabla_HH|+|N|&\le C(1+\delta_\Gamma|\nabla_HA|),
 \label{cad:eq:graphfluxpoint}\\
|B|^2 H^{-1}&\le C(G_\Gamma+
                   \delta_\Gamma|\nabla_HA|^2).
 \label{cad:eq:graphfluxerror}
\end{align}
The constants depend only on $n,L,\lambda,\Lambda$. The function
$G_\Gamma$ is independent of $A$, satisfies $G_\Gamma\le C/\delta_\Gamma$,
and has Carleson norm bounded in terms of $n,L$.
\end{proposition}

\begin{proof}
Set $p=\nabla_Hh$, $e=e_1$, and
\[
 v=(1,p_2,\ldots,p_{2n}),\qquad b=(v^TAv)^{-1},\qquad
 w=bA^Tv-e.
\]
Then $|v|\ge1$, $v\cdot w=0$, and $c\le b\le C$. Use
Lemma~\ref{cad:lem:skew} to define $S=S(A,\nabla_Hh)$ and put
\begin{equation}\label{cad:eq:HNformula}
 H=bh,\qquad N_j=e_j+\sum_iX_i(hS_{ij}),\qquad
 (d_S)_j=\sum_iX_iS_{ij},
\end{equation}
where $e_j$ denotes the $j$th component of $e$. Set $F_{ij}=hS_{ij}$. These functions belong to
$W^{1,\infty}_{H,\mathrm{loc}}(V)$, satisfy $F_{ji}=-F_{ij}$, and
$N_j=e_j+\sum_iX_iF_{ij}$ is locally bounded. For
$\psi\in C_c^\infty(V)$, the horizontal fields have zero Haar
divergence, and therefore
\begin{align}
 \langle\divH N,\psi\rangle
 &=-\sum_{i,j}\int_V X_iF_{ij}\,X_j\psi\,dX
 =\sum_{i,j}\int_V F_{ij}X_iX_j\psi\,dX\notag\\
 &=\frac12\sum_{i,j}\int_VF_{ij}[X_i,X_j]\psi\,dX
 =\int_Vh\ell(S)T\psi\,dX=0.
 \label{cad:eq:levicancel}
\end{align}
Thus $\divH N=-T(h\ell(S))=0$ in distributions. The central
derivative falls on the test function, while $h\ell(S)=0$ almost
everywhere; no central regularity of $A$ is required. Since
$p=v+(p_1-1)e$, we obtain
\begin{equation}\label{cad:eq:Bformula}
 B=(p_1-1)(bA^Te-S^Te)
       +h(A^T\nabla_Hb-d_S),
\end{equation}
and $A^T\nabla_HH=N+B$. Indeed,
$N=e+S^Tp+hd_S$ and $S^Tv=bA^Tv-e$.

All first derivatives of $b$ and $S$ as functions of $(A,v)$ are
bounded on the range under consideration. Indeed, $|A|+|v|\le C$,
$|v|\ge1$, and $v^TAv\ge\lambda$. The horizontal Sobolev chain rule
can be applied along almost every integral curve of each $X_k$, where it is
the one-dimensional chain rule for locally Lipschitz functions. It gives
\[
 |\nabla_Hb|+|\nabla_HS|
 \le C(|\nabla_HA|+|\nabla_H^2h|)
 \quad\text{almost everywhere}.
\]
Since $c\le b\le C$ and $h\asymp\delta_\Gamma$, we have
\[
 \begin{aligned}
 H&\asymp h\asymp\delta_\Gamma,\\
 |\nabla_HH|+|N|
 &\le C\bigl(1+h|\nabla_HA|+h|\nabla_H^2h|\bigr)
 \le C\bigl(1+\delta_\Gamma|\nabla_HA|\bigr),\\
 \frac{|B|^2}{H}
 &\le C\left(\frac{|p_1-1|^2}{h}
         +h|\nabla_H^2h|^2+h|\nabla_HA|^2\right)
 \le C\bigl(G_\Gamma+\delta_\Gamma|\nabla_HA|^2\bigr).
 \end{aligned}
\]
Finally Lemma~\ref{cad:lem:height} yields
\[
 G_\Gamma\le C\delta_\Gamma^{-1},\qquad
 \int_{\Omega^+\cap B(q,R)}G_\Gamma\,dX\le CR^s.
\]
All products above involve only first horizontal derivatives of $A$.

For the other side of the graph, rotate the first horizontal pair by
$\pi$ and repeat. Unitary rotations preserve the commutator structure
and the ellipticity bounds. This defines the data separately on both
components of $\Hn\setminus\Gamma$.
\end{proof}

\subsection{Whitney regions}

Fix $q\in E$ and $0<R<D$. Apply Lemma~\ref{cad:lem:corona} with
$r_*=R/100$, and denote its largest cube scale by $\ell_0$. Thus
\begin{equation}\label{cad:eq:top-scale}
 R/200<\ell_0\le R/100.
\end{equation}
Restrict Lemma~\ref{fw:lem:whitney} to $\Omega$, write
$t_I=\delta(p_I)$ and $\phi_I=\eta_I$, and choose its parameter
$\tau$ sufficiently small. Enlarge $I^*$ by two further fixed
factors to obtain $I^{**},I^{***}$, with
\begin{equation}\label{cad:eq:whitney-interior}
 I^{***}\subset B(p_I,t_I/10)\Subset\Omega,
 \qquad \delta\asymp t_I\quad\hbox{on }I^{***}.
\end{equation}
The enlargement factors are strictly greater than one, so
$\overline{I^*}\subset I^{**}$ and
$\overline{I^{**}}\subset I^{***}$.
These families have bounded overlap and bounded neighbor degree.

Fix $M$ sufficiently large depending only on the metric comparison
and Whitney constants. Call $I$ macroscopic if
$t_I\ge\ell_0/(2M)$. Otherwise choose a nearest boundary point
$q_I$ to $p_I$ and the unique NY cube $Q_I\ni q_I$ with
\begin{equation}\label{cad:eq:Whitney-assignment}
 Mt_I\le\ell(Q_I)<2Mt_I\le\ell_0.
\end{equation}
Call $I$ bad if it is macroscopic or $Q_I\in\mathscr B$, and good
otherwise. A good index has the unique label $S$ such that $Q_I\in S$.
Throughout the construction, $Q_I$ belongs to the same NY patchwork
as the stopping-time regions.

\begin{lemma}\label{cad:lem:model-region}
After fixing $M$, choose the corona tolerance $\theta$ sufficiently
small depending on $M$. If $I$ is good with label $S$, then
\begin{equation}\label{cad:eq:model-region}
 I^{**}\subset\Omega\cap\Gamma_S^+,
 \qquad \delta_{\Gamma_S}\asymp\delta\asymp t_I
                 \quad\hbox{on }I^{**}.
\end{equation}
\end{lemma}
\begin{proof}
For $X\in I^{**}$, choose a Kor\'anyi nearest point $q_X\in E$. The Whitney
estimates give
\[
 d_{CC}(X,Q_I)+d_{CC}(q_X,Q_I)\le C C_{\mathrm{met}}t_I.
\]
Take $M$ large enough that both points lie in $N_1^{CC}(Q_I)$.
The first inequality of \eqref{cad:eq:boundary-phase}, followed by
$d_K\le d_{CC}$, gives
\begin{equation}\label{cad:eq:model-upper}
 \delta_{\Gamma_S}(X)\le\delta(X)+\theta\ell(Q_I).
\end{equation}
A Kor\'anyi nearest point $z_X\in\Gamma_S$ to $X$ therefore satisfies
\[
 d_{CC}(z_X,Q_I)
 \le C_{\mathrm{met}}\bigl(\delta(X)+\theta\ell(Q_I)\bigr)
       +d_{CC}(X,Q_I)<4\ell(Q_I)
\]
if $\theta$ is small enough. Applying the second inequality of
\eqref{cad:eq:boundary-phase} at this point and using $d_K\le d_{CC}$ yields
\[
 \delta(X)\le\delta_{\Gamma_S}(X)+\theta\ell(Q_I).
\]
Since $\ell(Q_I)<2Mt_I$ and $\delta(X)\ge c t_I$, the distance
comparison follows by taking $2\theta M<c/2$. If
$X\notin\Gamma_S^+$, the phase estimate \eqref{cad:eq:phase}
would give $\delta(X)\le\delta_{E,CC}(X)\le\theta\ell(Q_I)$,
a contradiction. This proves both assertions in
\eqref{cad:eq:model-region}.
\end{proof}

Let $\mathcal P$ be the highest-generation NY cubes containing $Q_I$
for some nonmacroscopic $I$ with
$I^{***}\cap B(q,3R)\ne\varnothing$. They form a finite family and
\begin{equation}\label{cad:eq:local-roots}
 \sum_{P\in\mathcal P}\sigma(P)\le CR^s.
\end{equation}
Indeed $t_I\lesssim R$, and the points $p_I,q_I$ lie in $B(q,CR)$.
The corresponding highest-generation cubes have diameter
$O(\ell_0)$ and are disjoint subsets of $E\cap B(q,C'R)$.
ADR bounds their total measure by $CR^s$; for $C'R\ge D$, use
$\sigma(E)\lesssim D^s\le(C'R)^s$. Their individual measures
are comparable to $\ell_0^s\asymp R^s$, proving finiteness.
Every relevant tree, including its top, is contained below one of
these roots.

\begin{lemma}\label{cad:lem:bad}
The bad indices satisfy
\begin{equation}\label{cad:eq:bad-packing}
 \sum_{\substack{I\ {\rm bad}\\
                  I^{***}\cap B(q,3R)\ne\varnothing}}t_I^s\le CR^s.
\end{equation}
The set $F=\Omega\cap\bigcup_{I\ {\rm bad}}\overline{I^{**}}$
is relatively closed in $\Omega$, and
\begin{equation}\label{cad:eq:bad-energy}
 \int_{F\cap B(q,R)}\delta|\nabla_Hu|^2
 \le CR^s\|u\|_\infty^2
\end{equation}
for every bounded weak solution.
\end{lemma}
\begin{proof}
For relevant macroscopic indices, $c_MR\le t_I\le CR$.
At a dyadic scale $t_I\asymp t$, disjoint Whitney core balls
give at most $C(R/t)^{\Q}$ indices. Hence
\[
 \sum_{\substack{I\ {\rm macro}\\I^{***}\cap B(q,3R)\ne\varnothing}}t_I^s
 \le CR^{\Q}\sum_{c_MR\lesssim t\lesssim R}t^{-1}
 \le C_MR^{\Q-1}.
\]
The scales in this sum are dyadic and bounded below by a fixed
multiple of $R$. For a fixed nonmacroscopic cube $Q$, the indices
with $Q_I=Q$ have $t_I\asymp\ell(Q)/M$, centers within
$C\ell(Q)$ of $Q$, and disjoint core balls of radius comparable
to $\ell(Q)/M$. Their number is bounded in terms of $M,\tau$
and the structural data. Thus
\[
 \sum_{\substack{I\ {\rm bad, nonmacro}\\
                  I^{***}\cap B(q,3R)\ne\varnothing}}t_I^s
 \le C_M\sum_{P\in\mathcal P}
       \sum_{\substack{Q\in\mathscr B\\Q\subset P}}\ell(Q)^s
 \le CR^s
\]
by \eqref{cad:eq:corona-packing} and \eqref{cad:eq:local-roots}.
This proves the packing assertion. Local finiteness of the Whitney
family proves relative closedness of $F$.

Choose a smooth cutoff which is one on $\overline{I^{**}}$, supported
in $I^{***}$, and has horizontal gradient bounded by $C/t_I$.
Testing the equation with the cutoff squared times $u$ and using
ellipticity and Young's inequality, as in
\eqref{eq:bp-caccioppoli}, gives
\[
 \int_{\overline{I^{**}}}|\nabla_Hu|^2
 \le Ct_I^{-2}\int_{I^{***}}|u|^2
 \le Ct_I^{\Q-2}\|u\|_\infty^2.
\]
Multiply by $Ct_I$, use \eqref{cad:eq:whitney-interior}, and sum
\eqref{cad:eq:bad-packing}. This proves \eqref{cad:eq:bad-energy}.
\end{proof}

For every tree of the fixed NY forest define
\begin{equation}\label{cad:eq:tree-cutoff}
 \xi_S=\sum_{I:Q_I\in S}\phi_I.
\end{equation}
These sums are smooth and locally finite on $\Omega$. We keep this
partition fixed when introducing the boundary cutoffs below.
Since $\phi_I\ge0$ and $\sum_I\phi_I=1$, we have
\begin{equation}\label{cad:eq:cover-upper}
 0\le\xi_S\le1,\qquad \sum_S\xi_S^2\le\sum_S\xi_S\le1.
\end{equation}
Let $\mathscr F_{q,R}$ be the trees with a labeled support ball meeting
$B(q,2R)$. All their tops lie below $\mathcal P$, so
\begin{equation}\label{cad:eq:local-top-packing}
 \sum_{S\in\mathscr F_{q,R}}\ell(P_S)^s\le CR^s.
\end{equation}
At a point of $(\Omega\cap B(q,2R))\setminus F$, every active
Whitney index is good, and at most $N$ support balls are active.
Cauchy--Schwarz therefore gives the local lower bound
\begin{equation}\label{cad:eq:cover-lower}
 \sum_{S\in\mathscr F_{q,R}}\xi_S(X)=1,
 \qquad \sum_{S\in\mathscr F_{q,R}}\xi_S(X)^2\ge N^{-1},
 \qquad X\in(\Omega\cap B(q,2R))\setminus F.
\end{equation}

\begin{lemma}\label{cad:lem:transitions}
The cutoff functions satisfy
\begin{equation}\label{cad:eq:transition-budget}
 \sum_{S\in\mathscr F_{q,R}}\int_{\Omega\cap B(q,2R)}
 \left(|\nabla_H\xi_S|+\delta|\nabla_H\xi_S|^2\right)\le CR^s.
\end{equation}
\end{lemma}
\begin{proof}
Call neighboring indices a transition pair if their labels differ,
counting bad indices as a separate label. We consider only pairs
whose supports intersect in $B(q,2R)$. Their indices belong to the
local family considered above. Pairs involving a bad index
contribute at most $CR^s$ to the sum of $t_I^s$, by
\eqref{cad:eq:bad-packing}, comparable neighboring scales, and the
bounded neighbor degree.

Consider good neighbors $I,J$ with distinct labels $S,T$.
Charge the pair to the smaller tree top, say $P=P_S$.
Then $Q_I\subset P$ and $\ell(P)\le\ell(P_T)$.
If $t_I\ge c_M\ell(P)$, the centers lie in a fixed enlargement
of $P$ and the possible scales form a fixed finite range; the
disjoint-core-ball argument bounds their total charge by
$C_M\ell(P)^s$. At the smaller scales both $\ell(Q_I)$ and
$\ell(Q_J)$ are at most $\ell(P)$. If $Q_J$ met $P$, nesting
would imply $Q_J\subset P\subset P_T$. Coherence of $T$ would
then force $P\in T$, contradicting $P\in S$. Thus $Q_J$ is
disjoint from $P$. Since
\[
 d_K(q_I,q_J)\le t_I+d_K(p_I,p_J)+t_J\le Ct_I,
\]
the whole of $Q_I$ lies in the inner boundary layer of $P$ of
width $C_Mt_I$. At fixed scale $t_I\asymp t$, the cubes $Q_I$
belong to a bounded number of generations and have bounded Whitney
multiplicity. Estimate \eqref{cad:eq:thin} therefore gives
\begin{equation}\label{cad:eq:transition-scale}
 \sum_{\substack{(I,J)\ {\rm charged\ to}\ P\\t_I\asymp t}}t_I^s
 \le C_M\left(\frac{t}{\ell(P)}\right)^\eta\sigma(P),
 \qquad t<c_M\ell(P).
\end{equation}
Sum this geometric series and the finitely many larger scales.
The charge to $P$ is at most $C\sigma(P)$. Both tree tops of
every relevant pair lie below the selected roots. By
\eqref{cad:eq:local-top-packing},
\begin{equation}\label{cad:eq:transition-sum}
 \sum_{(I,J)\ {\rm relevant\ transition}}t_I^s\le CR^s.
\end{equation}

Where all active indices have the same good label,
$\nabla_H\xi_S=0$ for every $S$, since
$\sum_I\nabla_H\phi_I=0$. At every other point with a nonzero
derivative there is a transition pair. The partition derivative
bounds, bounded overlap, and $\delta\asymp t_I$ imply
\[
 \sum_S\left(|\nabla_H\xi_S|+\delta|\nabla_H\xi_S|^2\right)
 \le C\sum_{I\ {\rm in\ a\ transition}}t_I^{-1}\mathbf1_{I^*}.
\]
Integration over $B(q,2R)$, using $|I^*|\lesssim t_I^{\Q}$,
and \eqref{cad:eq:transition-sum} complete the proof.
\end{proof}

\subsection{Carleson measure estimates}

\begin{lemma}\label{cad:lem:large-DKP}
For every $q\in E$ and $r>0$,
\begin{equation}\label{cad:eq:large-DKP}
 \int_{\Omega\cap B(q,r)}\delta|\nabla_HA|^2
 \le C(K_2+K_1^2)r^s.
\end{equation}
\end{lemma}
\begin{proof}
Only $D<\infty$ and $r\ge D$ require proof. A bounded number of
balls centered on $E$ of radius $D/8$ cover $E$. Fixed enlargements
of radius less than $D$ cover $\{\delta<D/16\}$, so the
coefficient integral there is at most $CK_2D^s$. On the remaining
dyadic layers $\delta\asymp t\ge D/16$,
$\delta|\nabla_HA|^2\le CK_1^2/t$. Each layer is contained in a
ball of radius $Ct$ about a fixed point of $E$, since $\diam E=D$;
its volume is at most $Ct^{\Q}$. On $B(q,r)$, $\delta\le r$.
Summing the dyadic bounds gives
$CK_1^2\sum_{D/16\lesssim t\lesssim r}t^{\Q-1}\le CK_1^2r^s$.
\end{proof}

Set $V_S=\bigcup_{I:Q_I\in S}I^{**}$. Apply
Proposition~\ref{cad:prop:graphflux} on $V_S$ and denote its data
by $H_S,N_S,B_S,G_S$. Unitary rotations align the graph direction
with $X_1$ and preserve the metric, horizontal structure, and
ellipticity constants. Expressed in the original frame, the data obey
\begin{align}
& H_S \asymp\delta, \quad 
A^T\nabla_HH_S=N_S+B_S, \quad 
\divH N_S = 0,
 \label{cad:eq:local-flux}
 \\
& |N_S|+|\nabla_HH_S| \le C(1+K_1), \quad 
 \frac{|B_S|^2}{H_S} \le C\bigl(G_S+\delta|\nabla_HA|^2\bigr).
 \label{cad:eq:local-errors}
\end{align}
The comparison in Lemma~\ref{cad:lem:model-region} justifies the use
of $\delta$. Note that $A\in W^{1,\infty}_{H,\mathrm{loc}}(\Omega)$. Thus
Proposition~\ref{cad:prop:graphflux} applies to the restriction
of $A$ to $V_S$.

Choose $y_S\in\Gamma_S$ within $C\theta\ell(P_S)$ of $P_S$,
using \eqref{cad:eq:boundary-phase}. For $I$ labeled by $S$,
$q_I\in P_S$ and $t_I\le\ell(P_S)/M$. Hence
$\supp\xi_S\subset B(y_S,C\ell(P_S))$ and the full graph
height estimate gives
\begin{equation}\label{cad:eq:model-budget}
 \int_{\supp\xi_S}G_S\le C\ell(P_S)^s,
 \qquad
 \sum_{S\in\mathscr F_{q,R}}\int_{\supp\xi_S}G_S\le CR^s.
\end{equation}

The next lemma is a weighted energy estimate. A related integration
by parts with a Green-function weight is used in
\cite[Proposition~3.58]{CHMT}.

\begin{lemma}\label{cad:lem:local-energy}
For a horizontally Lipschitz function $0\le\chi\le1$ with compact
support in $V_S$ and a real bounded weak solution,
\begin{equation}\label{cad:eq:local-energy}
 \int H_S\chi^2|\nabla_Hu|^2
 \le C\|u\|_\infty^2
 \left[\int H_S|\nabla_H\chi|^2
       +\int\chi^2\frac{|B_S|^2}{H_S}
       +(1+K_1)\int|\chi\nabla_H\chi|\right].
\end{equation}
All integrals are over $V_S$.
\end{lemma}
\begin{proof}
Test with $H_S\chi^2u\in W^{1,2}_{H,0}(V_S)$ and use
\eqref{cad:eq:local-flux} to obtain
\begin{align*}
 \int H_S\chi^2A\nabla_Hu\cdot\nabla_Hu
 ={}&-2\int H_S\chi u A\nabla_Hu\cdot\nabla_H\chi
       -\int\chi^2u B_S\cdot\nabla_Hu
 +\int\chi u^2N_S\cdot\nabla_H\chi.
\end{align*}
For the last term use $\divH N_S=0$ against $\chi^2u^2$.
Smooth Sobolev approximation justifies this step: $N_S$ is locally
bounded and $\chi^2u^2\in W^{1,1}_{H,0}(V_S)$.
For the first two terms, Young's inequality gives
\begin{align*}
 2\Lambda\int H_S\chi|u|\,|\nabla_Hu|\,|\nabla_H\chi|
 &\le \frac\lambda4\int H_S\chi^2|\nabla_Hu|^2
       +\frac{4\Lambda^2}{\lambda}\|u\|_\infty^2
                            \int H_S|\nabla_H\chi|^2,\\
 \int\chi^2|u|\,|B_S|\,|\nabla_Hu|
 &\le \frac\lambda4\int H_S\chi^2|\nabla_Hu|^2
       +\frac1\lambda\|u\|_\infty^2
                            \int\chi^2\frac{|B_S|^2}{H_S}.
\end{align*}
Bound the remaining term by \eqref{cad:eq:local-errors} and absorb
the two energy terms into the left-hand side. This proves
\eqref{cad:eq:local-energy}.
\end{proof}

\begin{proof}[Proof of Proposition~\ref{thm:CADCME}]
Choose a smooth Kor\'anyi cutoff $\zeta$ supported in $B(q,2R)$,
equal to one on $B(q,R)$, with $0\le\zeta\le1$ and
$|\nabla_H\zeta|\le C/R$. Let $\eta:[0,\infty)\to[0,1]$
be Lipschitz, zero on $[0,1]$, one on $[2,\infty)$, and
$|\eta'|\le2$. For $0<\varepsilon<R/4$ put
\[
 a_\varepsilon=\zeta\eta(\delta/\varepsilon),
 \qquad \chi_{S,\varepsilon}=a_\varepsilon\xi_S.
\]
The Kor\'anyi boundary distance $\delta$ is also 1-Lipschitz for
$d_{CC}$ by \eqref{geo:distance-horizontal-lipschitz}, so
$|\nabla_H\delta|\le1$ a.e. Consequently,
the chain rule and \eqref{fw:eq:tubular} imply
\begin{equation}\label{cad:eq:common-cutoff}
 \int_\Omega\left(|\nabla_Ha_\varepsilon|
       +\delta|\nabla_Ha_\varepsilon|^2\right)\le CR^s.
\end{equation}
The outer cutoff contributes at most $CR^{-1}|B(q,2R)|\le CR^s$.
The boundary cutoff contributes at most $C\varepsilon^{-1}$ times
the volume of
$\{X\in B(q,2R):\varepsilon<\delta(X)<2\varepsilon\}$,
which is at most $C\varepsilon R^s$.

For fixed $\varepsilon$, only finitely many Whitney balls contribute:
their centers lie in a bounded set and their scales satisfy
$c\varepsilon\le t_I\le CR$, so disjoint core balls bound their
number. Only finitely many trees are therefore active, and each
$\chi_{S,\varepsilon}$ has compact support in $V_S$. Apply
Lemma~\ref{cad:lem:local-energy} and sum over these trees.
Equations \eqref{cad:eq:cover-upper},
\eqref{cad:eq:transition-budget}, and \eqref{cad:eq:common-cutoff}
give
\begin{align}
 \sum_S\int H_S|\nabla_H\chi_{S,\varepsilon}|^2
 &\le C\int\delta|\nabla_Ha_\varepsilon|^2
       +C\sum_S\int_{B(q,2R)\cap\Omega}
                         \delta|\nabla_H\xi_S|^2
 \le CR^s,\label{cad:eq:sum-cutoff-square}\\
 \sum_S\int|\chi_{S,\varepsilon}\nabla_H\chi_{S,\varepsilon}|
 &\le\int|\nabla_Ha_\varepsilon|
       +\sum_S\int_{B(q,2R)\cap\Omega}|\nabla_H\xi_S|
 \le CR^s.\label{cad:eq:sum-cutoff-linear}
\end{align}
For the errors use \eqref{cad:eq:model-budget}, the overlap bound,
and Lemma~\ref{cad:lem:large-DKP}:
\begin{align}
 \sum_S\int\chi_{S,\varepsilon}^2\frac{|B_S|^2}{H_S}
 &\le C\sum_{S\in\mathscr F_{q,R}}
                      \int_{\supp\xi_S}G_S
       +C\int_{B(q,2R)\cap\Omega}
                  \delta|\nabla_HA|^2\sum_S\xi_S^2\notag\\
 &\le C(1+K_2+K_1^2)R^s.
 \label{cad:eq:sum-errors}
\end{align}
Lemma~\ref{cad:lem:large-DKP} applies also when $D<\infty$ and
$2R\ge D$. We conclude that
\begin{equation}\label{cad:eq:truncated-total}
 \sum_S\int H_Sa_\varepsilon^2\xi_S^2|\nabla_Hu|^2
 \le C(1+K_1+K_1^2+K_2)R^s\|u\|_\infty^2,
\end{equation}
uniformly in $\varepsilon$.

On $(\Omega\cap B(q,R))\setminus F$, the height comparison and
\eqref{cad:eq:cover-lower} bound the left side from below by
\[
 c\int_{(\Omega\cap B(q,R))\setminus F}
          \delta\eta(\delta/\varepsilon)^2|\nabla_Hu|^2.
\]
For each $X\in\Omega$ the cutoff tends to one as
$\varepsilon\downarrow0$. Fatou's lemma gives the desired bound
off $F$, while Lemma~\ref{cad:lem:bad} supplies the bound on $F$.
This proves \eqref{eq:CADCME} for $0<R<D$.

If $D<\infty$ and $R\ge D$, cover $E$ by a bounded number of
balls $B(q_j,D/64)$ with $q_j\in E$. Their enlargements of
radius $D/32$ cover $\{\delta<D/64\}$, so the estimate already
proved bounds the energy in this whole tubular neighborhood by
$CD^s\|u\|_\infty^2$. For the remaining part of $B(q,R)$,
cover by Whitney balls meeting $\{\delta\ge D/64\}$.
Their scales satisfy $cD\le t_I\le CR$. At each dyadic scale
$t_I\asymp t$, their centers lie within distance $Ct$ of a fixed
point of $E$, since $\diam E=D\lesssim t$. Disjoint core balls
therefore bound their number by a structural constant. Caccioppoli
on each enlarged ball gives
\[
 \int_{\Omega\cap B(q,R)\cap\{\delta\ge D/64\}}
             \delta|\nabla_Hu|^2
 \le C\|u\|_\infty^2\sum_{cD\lesssim t\lesssim R}t^s
 \le CR^s\|u\|_\infty^2.
\]
Thus \eqref{eq:CADCME} holds at all radii. If $D=\infty$, the
first part already covers every radius.

For complex-valued $u$, apply the estimate to its real and imaginary
parts and add the resulting inequalities.
\end{proof}

\section{$A_{\infty}$ property and Carleson measure estimates}\label{sec:AiCME}
Let us prove Theorem~\ref{thm:CME}. Let $L = -\div_H(A \nabla_H)$ be a real uniformly elliptic operator.

We begin with $\eqref{list-cme-a}  \Longrightarrow \eqref{list-cme-b}$. A global
Green-weighted energy estimate, proved by exhaustion, supplies the
energy bound on each low-density stopping tree. Iterating the
stopping construction gives the dyadic Carleson estimate, and a
Whitney covering recovers the estimate on balls. This is the density
stopping method of \cite[Section~3.2]{CHMT}.
For the converse we follow \cite[Section~3.1]{CHMT}: good covers
produce a single bounded solution with a definite oscillation at
each covering cube, and Poincar\'e converts these oscillations into
an energy lower bound. The required boundary comparisons are in
Proposition~\ref{prop:boundary-package}; the horizontal Poincar\'e
inequality is due to Jerison \cite{Jer86}.

All harmonic measures below are associated with $L_A$ on $\Omega$.
We use the exact Borel dyadic partitions from Section~\ref{sec:pre},
with shrinking diameters and inner surface balls. These representatives
are fixed independently of the boundary measures. Write $\mathcal D=\mathcal D(E)$ and, for
$R\in\mathcal D$, put
\[
 \mathcal D_R=\{Q\in\mathcal D:Q\subseteq R\}.
\]
Thus $R\in\mathcal D_R$. In sums indexed by $Q\subset R$, the root
$R$ is included; strict inclusion is written $Q\subsetneq R$.

We first estimate energy against the Green kernel of $L_A$, using
the convention \eqref{eq:green-convention} for its two variables.

\begin{lemma}\label{fw:lem:greenenergy}
Let $u$ be a bounded real weak $L_A$-harmonic function on $\Omega$,
and use its continuous interior representative. For every $P\in\Omega$,
\begin{equation}\label{fw:eq:global-green-energy}
 2\lambda\int_\Omega G_A(P,X)|\nabla_Hu(X)|^2\,dX
 \le 2\int_\Omega G_A(P,X)
       \langle A\nabla_Hu,\nabla_Hu\rangle(X)\,dX
 \le \|u\|_\infty^2-u(P)^2.
\end{equation}
\end{lemma}

\begin{proof}
Put $e_u=\langle A\nabla_Hu,\nabla_Hu\rangle$.
For $\varphi\in C_c^\infty(\Omega)$, the admissible test function
$u\varphi$ in the weak equation gives
\[
 \int_\Omega \varphi e_u
 +\int_\Omega u\langle A\nabla_Hu,\nabla_H\varphi\rangle=0.
\]
The horizontal Sobolev chain rule therefore yields
\begin{equation}\label{fw:eq:square-supersolution}
 L_A(u^2)=-2e_u,\qquad
 w:=\|u\|_\infty^2-u^2\ge0,\qquad L_Aw=2e_u
\end{equation}
in distributions.

Choose bounded open sets $\Omega_j\Subset\Omega$ increasing to
$\Omega$. For $k\in\mathbb N$, let $v_{j,k}\in
W^{1,2}_{H,0}(\Omega_j)$ be the variational solution of
\[
 L_Av_{j,k}=2\min\{e_u,k\}\quad\hbox{in }\Omega_j.
\]
Existence follows from coercivity and the horizontal Poincar\'e
inequality on bounded sets. Positivity follows by testing with the
negative part. The Dirichlet Green representation for this bounded
source is
\[
 v_{j,k}(P)=2\int_{\Omega_j}
       G_{A,\Omega_j}(P,X)\min\{e_u(X),k\}\,dX.
\]
Here we use the minimal Dirichlet kernels from
Proposition~\ref{prop:boundary-package}; their potential construction
is described in \cite[Section~3.4]{LSC14}.
In particular, \eqref{eq:bp-ambient-green} implies
\[
 0\le v_{j,k}(P)
 \le Ck\int_{\Omega_j}d_K(P,X)^{2-\Q}\,dX
 \le Ck\,\diam(\Omega_j)^2
\]
for almost every $P\in\Omega_j$, so $v_{j,k}$ is bounded.
Moreover, $(v_{j,k}-w)_+\in W^{1,2}_{H,0}(\Omega_j)$:
$w$ belongs to $W_H^{1,2}(\Omega_j)$ and is nonnegative. Testing the
difference equation with this positive part gives
\[
 \lambda\int_{\Omega_j}|\nabla_H(v_{j,k}-w)_+|^2
 \le 2\int_{\Omega_j}(\min\{e_u,k\}-e_u)(v_{j,k}-w)_+
 \le0.
\]
To justify this test with the $L^1$ source $e_u$, note that
$\psi=(v_{j,k}-w)_+$ is bounded and belongs to
$W^{1,2}_{H,0}(\Omega_j)$. Truncation and smooth Sobolev
approximation give $\psi_i\in C_c^\infty(\Omega_j)$ converging to
$\psi$ in $W_H^{1,2}$ and almost everywhere, with a common
$L^\infty$ bound. The gradient pairings converge by Cauchy--Schwarz;
the source pairings converge by dominated convergence, since
$e_u\in L^1(\Omega_j)$. The displayed inequality is therefore
valid and gives $0\le v_{j,k}\le w$.

The comparison initially holds almost everywhere. Continuity of the
Green kernel off its diagonal and Fatou's lemma make the nonnegative
potential lower semicontinuous in $P$. Since $w$ is continuous, the
inequality extends to every interior point by approaching it through
points where the comparison holds.

First let $k\to\infty$. Then let $j\to\infty$, using
$G_{A,\Omega_j}(P,X)\uparrow G_A(P,X)$, with kernels extended by
zero off their domains. Monotone convergence proves
\[
 2\int_\Omega G_A(P,X)e_u(X)\,dX\le w(P).
\]
Ellipticity gives \eqref{fw:eq:global-green-energy}. Exhaustion
accounts for unbounded domains without prescribing a value for $u$
at infinity.
\end{proof}

We next pass from dyadic estimates to estimates on balls. Set
$D_E=\diam E\in(0,\infty]$ and use the Whitney balls of
Lemma~\ref{fw:lem:whitney} whose centers lie in $\Omega$.
Choose their fixed enlargement sufficiently small that
\[
 I^*=B(p_I,\varepsilon d_I),\qquad
 d_I=\delta_\Omega(p_I),\qquad 0<\varepsilon<1/10,
\]
covers $\Omega$, has bounded overlap, and admits a further fixed
enlargement $I^{**}\Subset\Omega$.
These properties follow by choosing the parameter $\tau$ in that
lemma sufficiently small. The core balls remain pairwise disjoint.

For each $I$ with $d_I<D_E/10$, choose a nearest point $z_I\in E$
and assign $I$ to the unique boundary cube $Q_I$ containing $z_I$
at the generation satisfying
\[
 \rho d_I<\ell(Q_I)\le d_I.
\]
When $D_E=\infty$, assign every index. Put
\begin{equation}\label{fw:eq:energy-whitney-regions}
 U_Q=\bigcup_{I:Q_I=Q}I^*,\qquad
 b_Q=\int_{U_Q}\delta_\Omega|\nabla_Hu|^2\,dX.
\end{equation}
Empty unions are allowed. The assignment and disjoint core balls give
\begin{equation}\label{fw:eq:energy-whitney-properties}
 \delta_\Omega(X)\asymp\ell(Q),\quad
 U_Q\subset B(x_Q,C\ell(Q)),\quad
 \sum_Q\mathbf1_{U_Q}\le C.
\end{equation}
The first two estimates follow from $d_K(p_I,z_I)=d_I$ and
$\diam Q\lesssim\ell(Q)$. The overlap bound follows from the
Whitney overlap and the unique assignment of each index.

\begin{lemma}
\label{fw:lem:dyadic-to-balls}
Fix $0<c_*<1/100$. Suppose a bounded weak solution $u$ satisfies
\begin{equation}\label{fw:eq:small-dyadic-energy}
 \sum_{Q\subset R}b_Q\le B\sigma(R)\|u\|_\infty^2
 \qquad\bigl(R\in\mathcal D,\ \ell(R)<c_*D_E\bigr).
\end{equation}
Then
\begin{equation}\label{fw:eq:all-ball-energy}
 \int_{B(q,r) \cap \Omega} |\nabla_H u|^2 \delta \, dX
 \le C(1+B)r^s\|u\|_\infty^2
 \qquad(q\in E,\ r>0),
\end{equation}
where $C$ depends only on the structural data and $c_*$.
\end{lemma}

\begin{proof}
We adapt the Whitney reduction in \cite[Lemma~3.39]{CHMT},
keeping track of the largest scales when the boundary is bounded.
By homogeneity take $\|u\|_\infty\le1$. Fix $q,r$ and
let $\mathcal I(q,r)$ be the indices with $I^*\cap B(q,r)\ne\varnothing$.
For such an index,
\begin{equation}\label{fw:eq:whitney-near-ball}
 d_I\le r+\varepsilon d_I<r+\tfrac1{10}d_I,
 \qquad d_I<2r,\qquad z_I\in B(q,4r)
\end{equation}
whenever $z_I$ has been chosen.

Choose a dyadic side length $t$ so that
\[
 \rho\min\{r,c_*D_E/2\}<t\le\min\{r,c_*D_E/2\},
\]
where the minimum is $r$ if $D_E=\infty$.
If $I\in\mathcal I(q,r)$ and $d_I\le t$, its assigned cube has
an ancestor $R$ of side length $t$. By
\eqref{fw:eq:whitney-near-ball}, this ancestor meets $B(q,4r)$.
The family $\mathcal R$ of all such ancestors is disjoint and is
contained in $E\cap B(q,Cr)$. Hence
\[
 \sum_{R\in\mathcal R}\sigma(R)\le Cr^s.
\]
For $r$ comparable to or larger than $D_E<\infty$, this uses
$\sigma(E)\lesssim D_E^s\lesssim r^s$, which follows by a finite
ADR covering of the bounded set $E$. For smaller $r$ it follows
directly from upper ADR. Consequently,
\begin{equation}\label{fw:eq:small-whitney-sum}
 \int_{\bigcup\{I^*:I\in\mathcal I(q,r),\ d_I\le t\}}
                  \delta_\Omega|\nabla_Hu|^2
 \le\sum_{R\in\mathcal R}\sum_{Q\subset R}b_Q
 \le CB r^s.
\end{equation}

It remains to consider $t<d_I<2r$. The Kor\'anyi cutoff construction
\eqref{geo:koranyi-cutoff} gives a smooth $\zeta_I$ equal to one on
$I^*$, supported in $I^{**}$, and satisfying
$|\nabla_H\zeta_I|\lesssim d_I^{-1}$; the two Whitney radii and their
gap are fixed multiples of $d_I$. Applying
\eqref{eq:bp-caccioppoli} directly with this cutoff gives
\begin{equation}\label{fw:eq:large-whitney-caccioppoli}
 \int_{I^*}\delta_\Omega|\nabla_Hu|^2
 \lesssim d_I\int_{I^*}|\nabla_Hu|^2
 \lesssim d_I^{-1}\int_{I^{**}}|u|^2
 \lesssim d_I^{\Q-1}=d_I^s.
\end{equation}
At a fixed scale $h\le d_I<2h$ with $h\ge t$, the number of
these indices is bounded by a constant depending on $c_*$.
To see this, if $r\le c_*D_E/2$ (including $D_E=\infty$), then
$r<t/\rho\le h/\rho$ and all centers lie in $B(q,Ch)$ by
\eqref{fw:eq:whitney-near-ball}. Otherwise $D_E<\infty$ and
$D_E<2t/(\rho c_*)\le2h/(\rho c_*)$; a nearest point of $E$
then gives $p_I\in B(q,C_{c_*}h)$. In both cases the disjoint
core balls have volume comparable to $h^{\Q}$, proving the count.
Summing \eqref{fw:eq:large-whitney-caccioppoli} over scales
$h=2^jt$, $j\ge0$, $h<2r$, yields
\[
 \sum_{\substack{I\in\mathcal I(q,r)\\d_I>t}}
       \int_{I^*}\delta_\Omega|\nabla_Hu|^2
 \lesssim_{c_*}\sum_{\substack{j\ge0\\2^jt<2r}}(2^jt)^s
 \lesssim_{c_*}r^s.
\]
Together with \eqref{fw:eq:small-whitney-sum} and the Whitney
covering, this proves \eqref{fw:eq:all-ball-energy}.
\end{proof}

\begin{proposition}\label{fw:prop:ainfty-dyadic-energy}
Suppose $\omega_{L_A}\in A_\infty(\sigma)$ with data
$C_\infty,\theta$. There are a structural $c_*>0$ and
$B<\infty$, depending only on the structural and $A_\infty$ data,
such that \eqref{fw:eq:small-dyadic-energy} holds for every bounded $L$-harmonic function $u$.
\end{proposition}

\begin{proof}
It suffices to treat real $u$ with $\|u\|_\infty\le1$.
We first estimate energy on a single stopping tree and then iterate.

\emph{Choice of poles.}
Fix a sufficiently large structural number $M_0$.
For each $R$ with $\ell(R)<c_*D_E$, choose an interior corkscrew
$P_R$ for $\Delta(x_R,M_0\ell(R))$. Choose $c_*$ small enough that
$M_0c_*<1$ and all smaller boundary balls used below lie in the
range of Proposition~\ref{prop:boundary-package}.
The corkscrew depth is at least $cM_0\ell(R)$.
Lemma~\ref{lem:localized-chains} connects any $X\in U_Q$,
$Q\subset R$, to a corkscrew $A_Q$ by a CC Harnack chain whose
required enlargements lie in $B_K(x_Q,C\ell(Q))$. Its constants
are fixed by \eqref{fw:eq:energy-whitney-properties}. All these chains lie
in $B(x_R,C'\ell(R))$. Take $M_0$ large enough that $P_R$ lies
outside twice this ball and satisfies the separation required in
\eqref{eq:bp-dyadic-cfms} for every $Q\subset R$.

Write $\omega_R=\omega_{L_A}^{P_R}$ and set
\begin{equation}\label{fw:eq:reverse-normalization}
 \nu_R=\frac{\sigma(R)}{\omega_R(R)}\,\omega_R,
 \qquad
 g_R(X)=\frac{\sigma(R)}{\omega_R(R)}G_A(P_R,X).
\end{equation}
Nondegeneracy on the inner surface ball of $R$, followed by Harnack
comparison to $P_R$, gives $\omega_R(R)\ge c_0>0$. The constant
may depend on the already fixed $M_0$, hence is structural.
Applying the assumed $A_\infty$ estimate on
$\Delta(x_R,M_0\ell(R))$ gives
\begin{equation}\label{fw:eq:reverse-root-power}
 \nu_R(R)=\sigma(R),\qquad
 \frac{\nu_R(F)}{\sigma(R)}
 \le C_0\left(\frac{\sigma(F)}{\sigma(R)}\right)^\theta
 \quad(F\subset R\text{ Borel}),
\end{equation}
with $C_0\ge1$ depending only on the structural and $A_\infty$
data. This is also the normalization in
\eqref{eq:bp-root-normalization}.

\emph{Low-density stops.}
Let $\mathcal F_R$ consist of the maximal strict dyadic subcubes
$S\subsetneq R$ for which
\[
 \nu_R(S)<\tfrac12\sigma(S).
\]
They are pairwise disjoint. Put $B_R=\bigcup_{S\in\mathcal F_R}S$.
Apply Lemma~\ref{pre:lem:density-stops} with $\mu=\nu_R$,
$a=1/2$, and the power bound \eqref{fw:eq:reverse-root-power} to obtain
\begin{equation}\label{fw:eq:reverse-packing}
 \sigma(R\setminus B_R)\ge\eta\sigma(R),\qquad
 \sum_{S\in\mathcal F_R}\sigma(S)\le(1-\eta)\sigma(R),
 \qquad \eta=(2C_0)^{-1/\theta}>0.
\end{equation}
Define the tree
\[
 \mathcal T_R=\mathcal D_R\setminus
              \bigcup_{S\in\mathcal F_R}\mathcal D_S.
\]
Maximality of the stopping cubes implies
\begin{equation}\label{fw:eq:reverse-density-lower}
 \nu_R(Q)\ge\tfrac12\sigma(Q)\qquad(Q\in\mathcal T_R).
\end{equation}
Indeed, any cube violating this inequality has, among its finitely
many ancestors below $R$, a maximal violating ancestor and is
therefore excluded from $\mathcal T_R$.

\emph{Energy on one tree.}
By \eqref{eq:bp-dyadic-cfms} and Harnack comparison for the adjoint
equation in the second Green variable,
\begin{equation}\label{fw:eq:reverse-green-density}
 \begin{split}
 g_R(X)
 &\asymp\frac{\nu_R(Q)}{\ell(Q)^{\Q-2}}
 \asymp\frac{\nu_R(Q)}{\sigma(Q)}\,\delta_\Omega(X)\qquad(X\in U_Q),\\
 g_R(X)&\gtrsim\delta_\Omega(X)
       \qquad(Q\in\mathcal T_R,\ X\in U_Q).
 \end{split}
\end{equation}
The pole separation above ensures that every Harnack chain used
here avoids $P_R$. Thus \eqref{fw:eq:energy-whitney-properties},
Lemma~\ref{fw:lem:greenenergy}, and $\omega_R(R)\ge c_0$ give
\begin{align}
 \sum_{Q\in\mathcal T_R}b_Q
 &\le C\sum_{Q\in\mathcal T_R}
            \int_{U_Q}g_R|\nabla_Hu|^2
 \le C\int_\Omega g_R|\nabla_Hu|^2\notag\\
 &\le\frac{C\sigma(R)}{2\lambda\omega_R(R)}
 \le C\sigma(R).
 \label{fw:eq:reverse-tree-energy}
\end{align}
The constant is structural. The global bound
\eqref{fw:eq:global-green-energy} is why a lower density threshold
alone suffices in this stopping construction.

\emph{Recursive summation.}
Start with any root $R_0$ in the allowed scale range and set
\[
 \mathcal S_0=\{R_0\},\qquad
 \mathcal S_{k+1}=\bigcup_{R\in\mathcal S_k}\mathcal F_R.
\]
At each new root use its own pole and normalized measure as in
\eqref{fw:eq:reverse-normalization}. Their constants are uniform.
Equation~\eqref{fw:eq:reverse-packing} implies inductively that
\[
 \sum_{R\in\mathcal S_k}\sigma(R)
 \le(1-\eta)^k\sigma(R_0).
\]
The trees $\mathcal T_R$, $R\in\bigcup_{k\ge0}\mathcal S_k$,
partition $\mathcal D_{R_0}$. In fact, a fixed cube has only finitely
many ancestors between it and $R_0$, so repeated passage to a strict
stopping descendant must place it in exactly one tree.
Summing over finite families and then applying monotone convergence, \eqref{fw:eq:reverse-tree-energy} yields
\begin{equation}\label{fw:eq:reverse-dyadic-sum}
 \sum_{Q\subset R_0}b_Q
 =\sum_{k\ge0}\sum_{R\in\mathcal S_k}
                \sum_{Q\in\mathcal T_R}b_Q
 \le C\sum_{k\ge0}(1-\eta)^k\sigma(R_0)
 =\frac C\eta\sigma(R_0).
\end{equation}
Restoring $\|u\|_\infty^2$ proves
\eqref{fw:eq:small-dyadic-energy} with $B=C/\eta$.
For complex $u$, apply the real estimate to its real and imaginary
parts and use
$|\nabla_Hu|^2=|\nabla_H\operatorname{Re}u|^2+
|\nabla_H\operatorname{Im}u|^2$; this changes the constant by at
most a factor of two.
\end{proof}

\begin{proof}[Proof of Theorem~\ref{thm:CME} $\eqref{list-cme-a} \Longrightarrow \eqref{list-cme-b}$]
Assume \eqref{list-cme-a}. Proposition~\ref{fw:prop:ainfty-dyadic-energy}
gives \eqref{fw:eq:small-dyadic-energy} for every bounded weak
solution, with uniform $B$. Lemma~\ref{fw:lem:dyadic-to-balls}
then gives \eqref{list-cme-b} for every $q\in E$ and $r>0$,
with $M\le C(1+B)$. All constants depend only on
$n,\lambda,\Lambda$, the geometric data in
Definition~\ref{def:CAD}, and $C_\infty,\theta$.
\end{proof}

\subsection{Reduction of the pole}

We turn to $\eqref{list-cme-b} \Longrightarrow \eqref{list-cme-a}$. The first step
is a change-of-pole estimate, derived from the boundary package and
interior Harnack. It requires only the domain geometry and ellipticity.

\begin{lemma}\label{fw:lem:pole}
There are structural constants $c_*,c,C>0$ with the following property.
Let $Q_0$ be a boundary cube with $\ell(Q_0)<c_*\operatorname{diam}E$,
and let $P\in\Omega$ satisfy $\delta_\Omega(P)\ge c\ell(Q_0)$.
For every $Q\subset Q_0$, every Borel $F\subset Q$, and a quantitative
corkscrew $A_Q$ at scale $\ell(Q)$,
\begin{equation}\label{fw:eq:polechange}
 \omega^{A_Q}(F)\asymp
 \frac{\omega^P(F)}{\omega^P(Q)}.
\end{equation}
The comparison constants may depend on the fixed lower-depth constant
$c$. The measure $\nu=\omega^P$ is dyadically doubling on $Q_0$,
with uniform parent--child comparison. If
$\delta_\Omega(Y)\ge c\eta\ell(Q)$ and
$d_K(Y,x_Q)\le C_0\ell(Q)$, then
\begin{equation}\label{fw:eq:shallowpole}
 \omega^Y(F)\le C_{\eta,C_0}
                  \frac{\nu(F)}{\nu(Q)}.
\end{equation}
\end{lemma}

\begin{proof}
Write $r=\ell(Q)$, $q=x_Q$, and
$u(X)=\omega^X(F)$, $v(X)=\omega^X(Q)$.
The nondegeneracy estimate and the inner ball of $Q$ give
$c\le v(A_Q)\le1$. If $u(A_Q)=0$, the strong maximum principle gives
$u=0$ and the assertions involving $F$ are immediate. Otherwise compare
$u/v$ on $\Omega\cap\partial B(q,Mr)$, where $M$ is fixed large enough
that this sphere is separated from $Q$.

At points with $\delta_\Omega(X)\ge\epsilon r$,
Lemma~\ref{lem:localized-chains} and interior Harnack compare both
functions with their values at $A_Q$. At a point
with smaller depth, choose a nearest boundary point $z$ and a boundary
ball about $z$ of radius $ar$, where $a>0$ is fixed small compared
with $M$. Its required BHP enlargement is disjoint from $Q$.
Both $u$ and $v$ have weak zero Dirichlet data on that boundary
patch by \eqref{eq:bp-borel-zero}. The local BHP
of Proposition~\ref{prop:boundary-package} compares their ratio with
that at an interior corkscrew for this small ball; Harnack chains then
compare that ratio with $u(A_Q)/v(A_Q)$. We obtain
\[
 c\,u(A_Q)v\le u\le C\,u(A_Q)v
 \quad\hbox{on }\Omega\cap\partial B(q,Mr).
\]
Both functions vanish on the original boundary outside this ball.
In an unbounded domain, $0\le u\le v$ and $v$ tends to zero at
infinity: the ambient potential used in the proof of
\eqref{eq:bp-cfms}, with a ball containing $Q$, bounds $v$ by
$C(r/d_K(X,q))^{\Q-2}$ outside a fixed enlargement.
Thus the maximum principle, or bounded exhaustion followed by this
decay, proves the same comparison outside the ball.
This proves \eqref{fw:eq:polechange} when $P$ is outside it.
When $P$ is inside it, its depth is at least $c r$, and at most $Mr$;
Lemma~\ref{lem:localized-chains} and the CC-ball interior Harnack
inequality give the comparison directly.
The restriction on $\ell(Q_0)$ ensures that all boundary balls used
above lie in the scale range of the boundary package.

For a child $Q'$ of $Q$, nondegeneracy at $A_{Q'}$ and a CC Harnack
chain from $A_{Q'}$ to $A_Q$, furnished by
Lemma~\ref{lem:localized-chains}, give $\omega^{A_Q}(Q')\ge c_1>0$;
the scale ratio of parent and child is fixed. Apply
\eqref{fw:eq:polechange} to obtain
$\nu(Q')\ge c_2\nu(Q)$. Positivity of every cube follows in the same
way. Finally compare $Y$ to $A_Q$ by Harnack; the chain constants may
depend on $\eta,C_0$. This proves \eqref{fw:eq:shallowpole}.
\end{proof}

\subsection{A covering lemma}

We use the good-cover construction of \cite[Lemma~3.5]{CHMT}.
The proof below works with the fixed Borel representatives and covers
every point of the given set, including when that set has measure zero.

\begin{lemma}\label{fw:lem:goodcover}
Let $\mu$ be a finite regular Borel measure on $Q_0$, positive on every
dyadic subcube, and suppose
$\mu(\widehat Q)\le D_\mu\mu(Q)$ for every child $Q$ and its parent
$\widehat Q$. Fix $0<\epsilon<1$ and choose
$K>\max\{2,D_\mu/\epsilon\}$.
If $F\subset Q_0$ is Borel and $\mu(F)\le a\mu(Q_0)$, with $a>0$
sufficiently small, then there are nested sets
\begin{equation}\label{fw:eq:covernest}
 F\subset O_m\subset\cdots\subset O_1\subset Q_0,
 \qquad O_j=\bigcup_{Q\in\mathcal F_j}Q,
\end{equation}
where each $\mathcal F_j$ is a disjoint family of strict dyadic
subcubes and
\begin{equation}\label{fw:eq:coverdecay}
 \mu(O_{j+1}\cap Q)\le\epsilon\mu(Q)
 \quad(Q\in\mathcal F_j),\qquad
 m=\left\lfloor\frac{\log(1/(4a))}{\log K}\right\rfloor.
\end{equation}
In particular $m-1\ge c_K\log(1/a)$ once $a<a_K$.
The inclusions of $F$ hold pointwise, even if $\mu(F)=0$.
\end{lemma}

\begin{proof}
By outer regularity of the finite measure on the metric subspace $Q_0$,
choose a relatively open $U\subset Q_0$ containing $F$, with
$\mu(U)\le2a\mu(Q_0)$. For $t_j=2aK^j$ let $\mathcal F_j$ consist
of the maximal dyadic cubes for which
$\mu(U\cap Q)>t_j\mu(Q)$. Since the root average is at most $2a<t_j$,
these cubes are strict descendants and maximal ancestors exist.
They are disjoint and their unions are nested. For $j\le m$,
$t_j\le1/2$. Every point of $F$ belongs to all $O_j$, because the
dyadic cubes containing it eventually lie in the relatively open
set $U$ and their averages of $\mathbf1_U$ equal one.
For $Q\in\mathcal F_j$, maximality at its parent implies
\[
 \mu(U\cap Q)\le t_j\mu(\widehat Q)
                  \le D_\mu t_j\mu(Q).
\]
The maximal cubes of $O_{j+1}$ that meet $Q$ are contained in $Q$:
a larger one would contradict maximality at level $j$.
Consequently
\[
 \mu(O_{j+1}\cap Q)
 \le t_{j+1}^{-1}\mu(U\cap Q)
 \le (D_\mu/K)\mu(Q)\le\epsilon\mu(Q).
\]
In particular,
\[
 m-1\ge\frac{\log(1/a)-\log4}{\log K}-2
       \ge\frac{\log(1/a)}{2\log K}
       \quad\text{if }a\le(16K^4)^{-1}.
\]
\end{proof}

Following \cite[Lemma~3.10]{CHMT}, we construct one boundary
datum whose harmonic extension oscillates at every covering cube.
We first choose two well-separated patches inside each cube.

\begin{lemma}\label{fw:lem:twopatches}
There are fixed $a_0,c_0>0$ such that each sufficiently small dyadic
cube $Q$ contains two surface balls $\Delta_Q^+,\Delta_Q^-$ of radius
$a_0\ell(Q)$ whose centers have distance at least $c_0\ell(Q)$.
Both balls lie in the inner surface ball of $Q$. Put $R_Q=\Delta_Q^+$.
For sufficiently small fixed $\eta>0$, there are corkscrews $Y_Q^\pm$
at scale $\eta\ell(Q)$ near their respective centers such that
\begin{align}
 \omega^{Y_Q^+}(R_Q)&\ge1-\tau,&
 \omega^{Y_Q^-}(R_Q)&\le\tau,&
 \omega^{Y_Q^\pm}(E\setminus Q)&\le\tau,
 \label{fw:eq:patchprob}
\end{align}
where $\tau=C(\eta/a_0)^\alpha$ and $\alpha>0$ is the boundary
H\"older exponent.
\end{lemma}

\begin{proof}
The inner ball of $Q$ has $\sigma$ measure comparable to $\ell(Q)^s$.
Upper ADR implies that a sufficiently small concentric ball cannot
contain all the measure of its half-sized inner ball. Choose the
second center outside that smaller ball, and then choose $a_0$
small enough that both patches lie in the inner ball and are disjoint.
Apply the boundary decay argument preceding
\eqref{eq:bp-nondegeneracy} at radius $a_0\ell(Q)$. More explicitly,
a continuous boundary cutoff equal to one on a concentric half-patch
and supported on the full patch has a harmonic extension $v$ with
$0\le v\le1$. The function $1-v$ vanishes on the half-patch, so
\eqref{eq:bp-boundary-decay} gives
$\omega^{Y_Q^\pm}(\Delta_Q^\pm)\ge1-C(\eta/a_0)^\alpha$.
The other two bounds follow because $R_Q$ is disjoint from
$\Delta_Q^-$ and both patches lie in $Q$. Using $1-v$ also accounts for the possible mass lost at infinity
when $\Omega$ is unbounded.
\end{proof}

\begin{lemma}\label{fw:lem:oscillation}
Fix $Q_0,P$ as in Lemma~\ref{fw:lem:pole} and put $\nu=\omega^P$.
There exist fixed $\eta,\epsilon>0$, depending only on the structural
data, with the following property. If $F\subset Q_0$ has a good
$\epsilon$-cover of length $m\ge2$ relative to $\nu$, then a single
bounded weak solution $u$, $0\le u\le1$, satisfies
\begin{equation}\label{fw:eq:oscillation}
 u(Y_Q^+)-u(Y_Q^-)\ge\tfrac12
 \qquad(Q\in\mathcal F_j,\ 1\le j<m).
\end{equation}
\end{lemma}

\begin{proof}
With the patches of Lemma~\ref{fw:lem:twopatches}, set
\[
 S=\bigcup_{j=1}^{m-1}\ \bigcup_{Q\in\mathcal F_j}
                 (R_Q\setminus O_{j+1}),\qquad u(X)=\omega^X(S).
\]
The Borel-data construction in the proof of
Proposition~\ref{prop:boundary-package} makes $u$ a bounded weak
harmonic function.

For $Q\in\mathcal F_j$, the earlier layers avoid $Q$, since they
avoid $O_j$; the later layers lie in $O_{j+1}$. Other cubes at the
same layer are disjoint from $Q$. Hence
\begin{equation}\label{fw:eq:symmetricdifference}
 (S\cap Q)\mathbin{\triangle}R_Q\subset O_{j+1}\cap Q.
\end{equation}
Equations~\eqref{fw:eq:shallowpole} and~\eqref{fw:eq:coverdecay} give
$\omega^{Y_Q^\pm}(O_{j+1}\cap Q)\le C_\eta\epsilon$.
Therefore
\[
 u(Y_Q^+)\ge1-\tau-C_\eta\epsilon,\qquad
 u(Y_Q^-)\le2\tau+C_\eta\epsilon.
\]
Choose $\eta$ first so that $\tau\le1/16$, and then choose
$\epsilon$ so that $C_\eta\epsilon\le1/16$. These structural choices give \eqref{fw:eq:oscillation} on every
layer of the cover.
\end{proof}

\begin{lemma}\label{fw:lem:chainenergy}
For the fixed $\eta$ above there are open sets $V_Q\Subset\Omega$
with
\begin{equation}\label{fw:eq:chainlocation}
 V_Q\subset B(x_Q,C\ell(Q)),\qquad
 c_\eta\ell(Q)\le\delta_\Omega(X)\le C\ell(Q)\quad(X\in V_Q),
\end{equation}
such that every $u$ satisfies
\begin{equation}\label{fw:eq:cubecost}
 \sigma(Q)\le C_\eta\int_{V_Q}\delta_\Omega|\nabla_Hu|^2.
\end{equation}
Moreover, for any collection of distinct dyadic cubes,
\begin{equation}\label{fw:eq:chainoverlap}
 \sum_Q\mathbf1_{V_Q}\le C_\eta.
\end{equation}
\end{lemma}

\begin{proof}
Put $r=\ell(Q)$. The two points $Y_Q^+,Y_Q^-$ lie in
$B_K(x_Q,Cr)$ and have Kor\'anyi depth at least $c\eta r$.
Apply Lemma~\ref{lem:localized-chains} with $\tau$ exceeding the
fixed Poincar\'e enlargement factor. It gives a chain of CC balls
of radius $c_\eta r$ with at most $C_\eta$ members, quantitatively
overlapping neighbors, and all required enlargements compactly
contained in $\Omega\cap B_K(x_Q,Cr)$. Include small CC endpoint
balls and let $V_Q$ be the union of these enlargements. This proves
\eqref{fw:eq:chainlocation}. Write the chain balls as
$B_i^{CC}=B_{CC}(Z_i,\rho_i)$; their radii are fixed multiples
of $r$, depending on $\eta$. Every enlargement below is concentric
and is taken in $d_{CC}$.

By interior H\"older continuity, the endpoint balls can be chosen
with fixed structural relative radii so that their averages of $u$
differ by at least $1/4$. On each ball the horizontal Poincar\'e
inequality \cite{Jer86} has the homogeneous scaling
\[
 \int_{B^{CC}}|u-u_{B^{CC}}|^2
 \le C\rho^2\int_{cB^{CC}}|\nabla_Hu|^2,
 \qquad B^{CC}=B_{CC}(Z,\rho).
\]
It applies to horizontal Sobolev functions by density.
Let $B_1^{CC},\ldots,B_N^{CC}$ be the chain, with $N\le N_\eta$ and
neighboring intersections of measure at least $c_\eta r^{\Q}$.
Poincar\'e on these balls and comparison through the intersections give
\[
 |u_{B_i^{CC}}-u_{B_{i+1}^{CC}}|^2
 \le C_\eta r^{2-\Q}
       \int_{cB_i^{CC}\cup cB_{i+1}^{CC}}|\nabla_Hu|^2.
\]
The endpoint-average difference is at least $1/4$. Cauchy--Schwarz
in the finite sum therefore yields
\[
 \frac1{16}
 \le N_\eta\sum_{i=1}^{N-1}|u_{B_i^{CC}}-u_{B_{i+1}^{CC}}|^2
 \le C_\eta r^{2-\Q}\int_{V_Q}|\nabla_Hu|^2.
\]
It follows from \eqref{fw:eq:chainlocation} that
\[
 \int_{V_Q}\delta_\Omega|\nabla_Hu|^2
 \ge c_\eta r\int_{V_Q}|\nabla_Hu|^2
 \ge c'_\eta r^{\Q-1}\asymp_\eta\sigma(Q),
\]
which proves \eqref{fw:eq:cubecost}. Here the weight $\delta_\Omega$,
the containing ball in \eqref{fw:eq:chainlocation}, and the surface
measure $\sigma$ retain their Kor\'anyi definitions;
\eqref{eq:localized-chain-properties} supplies the conversion from
the auxiliary CC chain.

If $X\in V_Q$, then $\ell(Q)\asymp_\eta\delta_\Omega(X)$ and
$d_K(X,x_Q)\le C\ell(Q)$. Only a bounded number of dyadic generations
can satisfy this, with a bound depending on $\eta$. At each such
generation the inner surface balls of the distinct cubes are disjoint,
have comparable radii, and lie in a fixed multiple of a ball of that
radius about a nearest boundary point to $X$. ADR bounds their number.
This proves \eqref{fw:eq:chainoverlap}.
\end{proof}

\begin{lemma}\label{fw:lem:logbound}
For $Q_0,P,\nu$ as above, there are
structural $a_1>0$ and $C$ such that
\begin{equation}\label{fw:eq:logbound}
 \nu(F)\le a\nu(Q_0),\quad 0<a<a_1
 \quad\Longrightarrow\quad
 \frac{\sigma(F)}{\sigma(Q_0)}
       \le\frac{C(1+M)}{\log(1/a)}.
\end{equation}
The estimate holds on every dyadic subcube of $Q_0$, with the same
pole and constants.
\end{lemma}

\begin{proof}
Apply Lemma~\ref{fw:lem:goodcover} to $\nu$ with the fixed
$\epsilon$. It gives
$m-1\ge c\log(1/a)$ when $a<a_1$. Choose the single solution supplied
by that lemma. Every layer covers $F$, so
\[
 (m-1)\sigma(F)
 \le\sum_{j=1}^{m-1}\sum_{Q\in\mathcal F_j}\sigma(Q).
\]
All cubes in this double sum are distinct: repetition would imply
$Q\subset O_{j+1}$ for a cube of $\mathcal F_j$, contradicting
\eqref{fw:eq:coverdecay} and $\nu(Q)>0$.
The sets $V_Q$ lie in $B(x_{Q_0},C\ell(Q_0))$. Consequently, 
\[
 (m-1)\sigma(F)
 \le C\int_{B(x_{Q_0},C\ell(Q_0))\cap\Omega}
                          \delta_\Omega|\nabla_Hu|^2
 \le CM\ell(Q_0)^s\le CM\sigma(Q_0),
\]
with an adjusted structural constant $C$.
This proves \eqref{fw:eq:logbound}. For a subcube, the depth
condition on $P$ still holds, so every preceding constant remains
uniform.
\end{proof}

\subsection{Proof of Theorem~\ref{thm:CME} $\eqref{list-cme-b} \Longrightarrow \eqref{list-cme-a}$}
Fix $Q_0,P,\nu$ as above. Choose
\[
 a_*<\min\{a_1,\exp[-4C(1+M)]\}
\]
using the constant in \eqref{fw:eq:logbound}. For every $Q\subset Q_0$
and Borel $F\subset Q$ we then have
\begin{equation}\label{fw:eq:smallnu}
 \nu(F)\le a_*\nu(Q)\quad\Longrightarrow\quad
                         \sigma(F)\le\tfrac12\sigma(Q).
\end{equation}
Applying its contrapositive to $Q\setminus G$ shows
\begin{equation}\label{fw:eq:smallsigma}
 \sigma(G)\le\tfrac14\sigma(Q)\quad\Longrightarrow\quad
                      \nu(G)\le(1-a_*)\nu(Q).
\end{equation}
We now iterate \eqref{fw:eq:smallsigma} to obtain the desired power
bound in terms of surface measure.

Apply Lemma~\ref{fw:lem:goodcover} to $\mu=\sigma$, with
$\epsilon=1/4$ and fixed $K_\sigma>\max\{2,4D_\sigma\}$.
If $\sigma(G)\le b\sigma(Q_0)$ for small $b>0$, it gives a cover
$G\subset O_k\subset\cdots\subset O_1\subset Q_0$ with
$k=\lfloor\log(1/(4b))/\log K_\sigma\rfloor$.
On each component cube of $O_j$, equation~\eqref{fw:eq:smallsigma}
applies to $O_{j+1}\cap Q$. Summing these disjoint cubes yields
\[
 \nu(O_{j+1})\le(1-a_*)\nu(O_j),\qquad
 \nu(G)\le(1-a_*)^{k-1}\nu(Q_0).
\]
Set $\theta=-\log(1-a_*)/\log K_\sigma$. Since
$k-1\ge\log(1/(4b))/\log K_\sigma-2$, we have $(1-a_*)^{k-1} \le 4^\theta(1-a_*)^{-2}b^\theta$. For $b\ge(4K_\sigma^2)^{-1}$ the right-hand side is at least one,
so the trivial probability bound covers these values as well. Thus
\begin{equation}\label{fw:eq:dyadicpower}
 \frac{\nu(G)}{\nu(Q_0)}
 \le C_*\left(\frac{\sigma(G)}{\sigma(Q_0)}\right)^\theta,
 \qquad
 C_*=4^\theta(1-a_*)^{-2}.
\end{equation}
If $\sigma(G)=0$, use arbitrary positive $b\downarrow0$ in the same
argument to get $\nu(G)=0$. A smaller positive exponent may be used
if necessary to have $\theta<1$.

We finish the passage to surface balls, including the top scales of a
bounded boundary. Fix $\Delta=E\cap B(q,r)$, $r<\operatorname{diam}E$,
and its quantitative corkscrew $P_\Delta$.
Choose a dyadic generation of side length between $c\kappa r$ and
$\kappa r$, where $\kappa>0$ is fixed sufficiently small. Let
$Q_1,\ldots,Q_N$ be its cubes meeting $\Delta$.
Then $N\le C_\kappa$, all $Q_i\subset E\cap B(q,Cr)$, and
$\sigma(Q_i)\asymp_\kappa r^s\asymp_\kappa\sigma(\Delta)$.
The choices ensure that every $Q_i$ lies in the small-scale range of
Lemma~\ref{fw:lem:pole}, even if $r$ is close to $\operatorname{diam}E$.
Also $\delta(P_\Delta)\gtrsim r\gtrsim\ell(Q_i)$, so
\eqref{fw:eq:dyadicpower} applies with the same pole $P_\Delta$ on
each $Q_i$. Nondegeneracy and Harnack give
$\omega^{P_\Delta}(\Delta)\ge c>0$, while
$\omega^{P_\Delta}(Q_i)\le1$. For Borel $G\subset\Delta$, summing
the estimates on $G\cap Q_i$ gives
\[
 \frac{\omega^{P_\Delta}(G)}{\omega^{P_\Delta}(\Delta)}
 \le C\left(\frac{\sigma(G)}{\sigma(\Delta)}\right)^\theta.
\]
This proves $\eqref{list-cme-b} \Longrightarrow \eqref{list-cme-a}$.

\vspace{0.4cm}
\noindent{\bf Declaration of AI use. } 
During the preparation of this manuscript, the author used AI to help perform certain calculations and check proofs. 
The author takes full responsibility for the mathematical arguments and the final content of the manuscript.

\end{document}